\documentclass[reqno,10pt]{amsart}

\usepackage{amsmath,amssymb,bbm,dsfont,url}
\usepackage{mathrsfs}
\usepackage{mdframed} 
\usepackage[margin=1in]{geometry}
\usepackage[english]{babel}
\usepackage{iftex}
\ifPDFTeX
\usepackage[utf8]{inputenc}
\fi
\usepackage{hyperref}
\usepackage{amssymb}
\usepackage{relsize}
\usepackage{mathtools}
\usepackage[title]{appendix}
\usepackage{soul}%
\usepackage[all,cmtip]{xy}
\usepackage[normalem]{ulem} 
\usepackage{enumerate}
\usepackage{tikz-cd}
\usetikzlibrary{matrix,arrows}
\usepackage{multirow}
\usepackage{xcolor}
\usepackage{etoolbox}%
\usepackage{paracol}

\RequirePackage{tikz-cd}
\RequirePackage{amssymb}
\usetikzlibrary{calc}
\usetikzlibrary{decorations.pathmorphing}

\tikzset{curve/.style={settings={#1},to path={(\tikztostart)
    .. controls ($(\tikztostart)!\pv{pos}!(\tikztotarget)!\pv{height}!270:(\tikztotarget)$)
    and ($(\tikztostart)!1-\pv{pos}!(\tikztotarget)!\pv{height}!270:(\tikztotarget)$)
    .. (\tikztotarget)\tikztonodes}},
    settings/.code={\tikzset{quiver/.cd,#1}
        \def\pv##1{\pgfkeysvalueof{/tikz/quiver/##1}}},
    quiver/.cd,pos/.initial=0.35,height/.initial=0}

\tikzset{tail reversed/.code={\pgfsetarrowsstart{tikzcd to}}}
\tikzset{2tail/.code={\pgfsetarrowsstart{Implies[reversed]}}}
\tikzset{2tail reversed/.code={\pgfsetarrowsstart{Implies}}}
\tikzset{no body/.style={/tikz/dash pattern=on 0 off 1mm}}

\usepackage{comment}
\hypersetup{
  colorlinks   = true,
  urlcolor     = blue,
  linkcolor    = blue,
  citecolor   = black
}

\usepackage{amsthm}
\newtheorem{counter}{}[section]
\theoremstyle{definition}
\newtheorem{definition}         [counter]{Definition}

\theoremstyle{plain}
\newtheorem{lemma}              [counter]{Lemma}

\newtheorem{proposition}        [counter]{Proposition}
\newtheorem{theorem}            [counter]{Theorem}
\newtheorem{corollary}          [counter]{Corollary}

\newtheorem*{theorem*}          {Theorem}
\newtheorem{introtheorem}{Theorem}

\theoremstyle{remark}
\newtheorem{remark}             [counter]{Remark}
\newtheorem*{remark*}           {Remark}
\newtheorem{example}            [counter]{Example}

\newtheoremstyle{named}{8pt}{8pt}{\itshape}{}{\bfseries}{.}{.5em}{#1 #3}
\theoremstyle{named}

\numberwithin{equation}{section}

\usepackage{setspace}

\usepackage{graphicx}

\makeatletter
\@namedef{subjclassname@2020}{%
  \textup{2020} Mathematics Subject Classification}
\makeatother

\allowdisplaybreaks

\DeclareMathOperator{\rad}{rad}

\DeclareMathOperator{\End}{End}

\DeclareMathOperator{\Spec}{\mathsf{Spec}}

\newcommand{\cC}{\mathcal{C}}
\newcommand{\cD}{\mathcal{D}}

\newcommand{\cG}{\mathcal{G}}

\newcommand{\cM}{\mathcal{M}}

\newcommand{\cO}{\mathcal{O}}

\newcommand{\cZ}{\mathcal{Z}}

\newcommand{\C}{\cC}
\newcommand{\D}{\cD}

\newcommand{\M}{\cM}

\newcommand{\dD}{\mathds{D}}

\newcommand{\fM}{\mathfrak{M}}

\newcommand{\kk}{\Bbbk}

\newcommand{\id}{\mathrm{id}}
\newcommand{\Rep}{\mathrm{Rep}}
\newcommand{\Aut}{\mathrm{Aut}}

\newcommand{\alg}{\mathrm{alg}}

\newcommand{\Hom}{\mathrm{Hom}}
\newcommand{\Cop}{\mathrm{Cop}}
\newcommand{\scR}{\mathscr{R}}

\newcommand{\tb}{\mathtt{b}}
\newcommand{\tc}{\mathtt{c}}
\newcommand{\tq}{\mathtt{q}}

\newcommand{\tu}{\mathtt{u}}
\newcommand{\tv}{\mathtt{v}}

\newcommand{\bq}{\mathbf{q}}
\newcommand{\bb}{\mathbf{b}}

\newcommand{\Vect}{\mathbf{Vec}}

\newcommand{\Hopf}{{\sf Hopf}}
\newcommand{\Alg}{{\sf Alg}}

\newcommand{\FPdim}{{\sf FPdim}}

\newcommand{\fm}{\mathfrak{m}}

\newcommand{\op}{\mathrm{op}}

\newcommand{\Fun}{\mathrm{Fun}}

\makeatletter
\newcommand{\namedlabel}[2]{%
  \phantomsection
  \def\@currentlabel{#1}%
  \label{#2}%
}
\makeatother

\providecommand{\Mat}{\operatorname{Mat}}

\begin{document}

\begin{abstract}
The Eilenberg--Mac~Lane theorem classifies braided structures on graded
vector spaces over a finite abelian group by quadratic forms. We prove
this theorem for finite commutative group schemes over an algebraically
closed field of characteristic not two: gauge classes of braided structures on the representation category of the coordinate Hopf algebra correspond to its quadratic elements. When this algebra is local and
the characteristic is $p>2$, Dieudonn\'e theory reduces nondegenerate
braided structures, up to braided equivalence, to hermitian and
skew-hermitian forms over division rings; we use this to classify them
on the Frobenius kernels $\ker(F^n:W_n\to W_n)$ of the group scheme $W_n$ of truncated Witt vectors. We then study rank-one modular
tensor categories in characteristic $p>2$. We show that such a category
of Frobenius--Perron dimension $p^n$ is Witt trivial for even $n$ and
Witt equivalent to the unique example of dimension $p$ for odd $n$, a
class with no semisimple representative. Finally, we classify the prime
rank-one modular tensor categories of dimensions $p$, $p^2$ and $p^3$.
\end{abstract}

\title[Quadratic elements and rank-one MTCs]{Quadratic elements and Witt classes of rank-one modular tensor categories}

\author{Harshit Yadav}
\email{harshit11y@gmail.com}
\author{Xingting Wang}
\address{Department of Mathematics, Louisiana State University, Baton Rouge, LA 70803, USA}
\email{xingtingwang@math.lsu.edu}
\author{Qing Zhang}
\address{Department of Mathematics, University of Manitoba, Winnipeg, MB R3T 2N2, Canada}
\email{qing.zhang@umanitoba.ca}


\maketitle

\setcounter{tocdepth}{1}
\tableofcontents

\section{Introduction}

\subsection{Quadratic forms and group schemes}
\label{subsec:general-moduli-problem}

Braided and modular tensor categories are widely used in quantum
topology and mathematical physics. Modular tensor categories are the
input of the Reshetikhin--Turaev construction of $3$-manifold invariants
and topological quantum field theories
\cite{reshetikhin1991invariants,turaev1992modular}, and nonsemisimple
modular categories give such invariants and theories as well
\cite{lyubashenko1995invariants,kerler2001non,de20223}. A basic way to
produce braided categories is to fix a tensor category and vary its
associativity and braiding constraints. In this paper we do this for the
representation categories of finite commutative group schemes, and we
use the results to study rank-one modular tensor categories.

The case of a finite abelian group $\Gamma$ is classical. Joyal and
Street showed that the associativity and braiding constraints on
$\Vect_\Gamma$ are the abelian $3$-cocycles on $\Gamma$ with values in
$\kk^\times$ \cite[\S7]{joyal1986braidedmonoidal}. By the theorem of
Eilenberg and Mac~Lane \cite{eilenberg1953groups}, their classes are
determined by the quadratic form $x\mapsto c(x,x)$, the trace of the
braiding; see \cite[\S7, Theorem~12]{joyal1986braidedmonoidal} and
\cite[Theorem~2.4]{braunling2021quinn}.

We replace $\Gamma$ by a finite commutative group scheme $\cG$ over an
algebraically closed field $\kk$, and $\Vect_\Gamma$ by $\Rep(H)$ for
its coordinate Hopf algebra $H=\cO(\cG)$. In characteristic zero nothing
changes, since $H\cong\Fun(\Gamma,\kk)$ by Cartier's theorem
\cite[Chapter~11, \S11.4]{waterhouse1979affine}. In
characteristic $p>0$, however, $H$ can be nonreduced: for $\alpha_p$,
with $H=\kk[x]/(x^p)$, the group of $\kk$-points is trivial, while
$\Rep(H)$ is nonsemisimple with a single simple object and carries the
nondegenerate braiding of the category $\C_1$ below. So the $\kk$-points
no longer `see' the braided structures, and two questions arise. What
replaces quadratic forms? And which nondegenerate braided categories
occur, in particular which \emph{rank-one modular tensor categories},
nondegenerate ribbon finite tensor categories whose only simple object is
the unit? Apart from $\Vect$ these are all nonsemisimple, and in
characteristic $p$ each is the representation category of a local
quasi-Hopf algebra \cite[Theorem~6.2]{etingof2021finite}.

The main purpose of this paper is to address both questions. For the
first, we prove a group scheme version of the Eilenberg--Mac~Lane
theorem (Theorem~\ref{thm:intro-main-classification}). For the second,
we classify nondegenerate braided structures through Dieudonn\'e modules
(Theorem~\ref{thm:intro-dieudonne}), determine the Witt class of every
rank-one modular tensor category (Theorem~\ref{thm:intro-rank-one-witt}),
and list the prime ones of dimension $p$, $p^2$ and $p^3$
(Theorem~\ref{thm:intro-prime-small}).

\subsection{The Eilenberg--Mac~Lane theorem for group schemes}

From here on, $\kk$ is algebraically closed and $\operatorname{char}\kk\ne2$. Let $H$ be a finite-dimensional
commutative Hopf algebra. We fix the abelian category $\Rep(H)$ with its tensor product and unit given by $\Delta$ and $\varepsilon$, and vary the
associator and braiding. A braiding forces $H$ to be cocommutative; for bicommutative $H$
the braided structures are given by $(\phi,R)$ satisfying the pentagon and
hexagon axioms, and their classes under gauge equivalence (that is,
braided equivalence over the identity functor) form a group
$H^3_{\mathrm{ab}}(H)$. 

A \emph{quadratic element} is a unit $\tq\in H$ with $S(\tq)=\tq$ whose
\emph{polarization}
\begin{equation}\label{eq:intro-polarization}
 \tb_{\tq}:=\Delta(\tq)(\tq^{-1}\otimes\tq^{-1})
\end{equation}
is a Hopf copairing. As a morphism
$\cG=\Spec H\to\mathbb G_m$, such a $\tq$ is a quadratic form on $\cG$, on
points with values in every commutative $\kk$-algebra. The \emph{trace}
of $(\phi,R)$ is $\mu(R)$, where $\mu$ is multiplication; for
$H=\Fun(\Gamma,\kk)$ it is the classical trace. Our first main result is
the following.

\begingroup
\begin{introtheorem}[Eilenberg--Mac~Lane theorem for finite commutative group schemes]
\label{thm:intro-main-classification}
Suppose that char$(\kk)\neq 2$ and let $H$ be a finite-dimensional bicommutative Hopf algebra. The trace map
\[
  \kappa:H^3_{\mathrm{ab}}(H)\longrightarrow Q(H),\qquad
  [(\phi,R)]\longmapsto\mu(R),
\]
is an isomorphism of abelian groups
(Theorem~\ref{thm:main-classification}).
\end{introtheorem}
\par\endgroup

The key identity behind Theorem~\ref{thm:intro-main-classification} is Proposition~\ref{prop:kappa-well-defined} and it says
that the double braiding is the polarization~\eqref{eq:intro-polarization}
of the trace:
\[
 R_{21}R=\tb_{\mu(R)}.
\]
What is new is the case of
characteristic $p>2$, where $\cG$ may be nonreduced and the associator is not assumed trivial. Here injectivity is proved by using the classification of triangular quasi-Hopf algebras in 
\cite[Theorem~3.1]{etingof2021finite}; for surjectivity, the
connected--\'etale decomposition of a commutative group scheme  reduces the problem to the classical case
and to local $H$, where $(1,\sqrt{\tb_{\tq}})$ is an explicit preimage of
$\tq$.

The quadratic element also governs the rest of the braided structure
(\S\ref{subsec:braided-from-quadratic-elements}
and~\S\ref{subsec:nondegeneracy-braided-equivalence}):
\begin{itemize}
\item \emph{Equivalences:} up to arbitrary $\kk$-linear braided
equivalence, braided structures correspond to
$\Aut_{\Hopf}(H)\backslash Q(H)$.
\item \emph{Ribbon structures:} the ribbon elements are $\tq g$ with $g$
grouplike and $g^2=1$.
\item \emph{Nondegeneracy:} the category is nondegenerate exactly when
$\rho_{\tq}:H^*\to H$, $\lambda\mapsto(\id\otimes\lambda)(\tb_{\tq})$, is
bijective.
\item \emph{Local case:} if $H$ is local, every structure with trace
$\tq$ is gauge equivalent to $(1,\sqrt{\tb_{\tq}})$, with trivial
associator (Corollary~\ref{cor:local-symmetric-rmatrices}).
\end{itemize}
Some earlier works treated the two constraints, braiding and associator, separately. See Remark~\ref{rem:prior-hopf-classifications} for details.

\subsection{Dieudonn\'e theory and braided structures}

Let $\operatorname{char}\kk=p>2$ and let $H=\cO(\cG)$ be local. By the
local case above, nondegenerate braided structures on $\Rep(H)$ are
symmetric nondegenerate Hopf copairings up to Hopf automorphisms. This is
a nonlinear problem, since copairings multiply. Fortunately, Dieudonn\'e
theory makes it linear. The Dieudonn\'e functor $\Xi$ is a contravariant equivalence
from finite commutative $p$-group schemes to finite-length modules over
the Dieudonn\'e ring $\dD$, sending Cartier duality to the duality
$M\mapsto M^\vee$ \cite[Chapter~III, \S6]{demazure1972pdivisible}; it
turns copairings into $\dD$-linear maps $M^\vee\to M$ and their products
into sums (Proposition~\ref{prop:rmatrices-dieudonne}). Write
$\overline{H^3_{\mathrm{ab}}}(H)_{\mathrm{nd}}$ for the set of
nondegenerate braided structures on $\Rep(H)$ up to $\kk$-linear braided
equivalence. This allows us to obtain the following result.

\begingroup
\begin{introtheorem}[Dieudonn\'e classification]
\label{thm:intro-dieudonne}
Let $\operatorname{char}\kk=p>2$, let $\cG$ be a finite commutative
$p$-group scheme with local coordinate algebra $H=\cO(\cG)$, and let
$M=\Xi(\cG)$.
\begin{enumerate}[(a)]
\item The set $\overline{H^3_{\mathrm{ab}}}(H)_{\mathrm{nd}}$ is in
bijection with the self-adjoint isomorphisms $s:M^\vee\to M$ up to the congruence action $s\mapsto g\circ s\circ g^\vee$ of $\Aut_{\dD}(M)$. The braided autoequivalence group of the class of $s$, up to monoidal
natural isomorphism, is its stabilizer
(Proposition~\ref{prop:local-dieudonne-orbits}).
\item If such an $s$ exists, fix one, let $E=\End_{\dD}(M)$ with the
involution $z^\dagger=s\circ z^\vee\circ s^{-1}$, and let
$K=E/\rad(E)$. Then
\[
 \overline{H^3_{\mathrm{ab}}}(H)_{\mathrm{nd}}
 \cong E^\times\backslash E^\times_{\mathrm{sym}}
 \cong K^\times\backslash K^\times_{\mathrm{sym}},
\]
the congruence classes $z\mapsto gzg^\dagger$ of self-adjoint units,
and the last set is described by isometry classes of hermitian or
skew-hermitian forms over the division rings of $K$
(Theorem~\ref{thm:general-local-single-orbit} and
Corollary~\ref{cor:dieudonne-hermitian-forms}).
\end{enumerate}
\end{introtheorem}
\par\endgroup

The passage from
$E$ to $K$ in part~(b) is the analogue of the classical reduction of
hermitian forms through a nilpotent radical
\cite[Theorem~2.2 and Corollary~2.3]{quebbemann1979quadratic}.

In Section~\ref{sec:witt-group-scheme-examples}, we illustrate
Theorem~\ref{thm:intro-dieudonne} with two families. For the Frobenius kernels $W_n^n=\ker(F^n:W_n\to W_n)$ of Witt vectors, there is exactly one
nondegenerate braided class for each $n\ge1$, represented by an explicit
Artin--Hasse $R$-matrix (Propositions~\ref{prop:Wnn-singleton}
and~\ref{prop:witt-artin-hasse-coordinate}); their dimensions $p^{n^2}$
give an infinite family of nonsemisimple rank-one modular tensor
categories. For the Frobenius kernels $\cG_L$ of a supersingular
elliptic curve, of order $p^L$, the residue field is $\mathbb F_{p^2}$
for $L\ge2$, and there is one class for even $L$ and there are two for
odd $L\ge3$ (Proposition~\ref{prop:supersingular-dichotomy}). These two have the same tensor category, Witt class, higher indicators and trace semisimplification
(Remark~\ref{rem:supersingular-same-invariants}).

\subsection{Witt classes of rank-one categories}

Let $\C_1=\Rep(\kk[x]/(x^p),1,R_1)$ with $x$ primitive and
$R_1=\sum_{j=0}^{p-1}(x^j\otimes x^j)/j!$. It is the unique rank-one
Modular Tensor Category (MTC) of dimension $p$ up to braided equivalence (Lemma~\ref{lem:rank-one-alpha-p-subcategory}). In characteristic $p>2$, a braided rank-one finite tensor category has a unique ribbon structure (Proposition~\ref{prop:rank-one-spherical-ribbon}), so  modularity is the same as nondegeneracy. We use the nonsemisimple Witt equivalence from \cite{ostrik2026non,shimizu2024commutative,laugwitz2023constructing}, which extends the Witt group of nondegenerate braided fusion categories \cite{davydov2013witt}.

\begin{introtheorem}[Witt classification of rank-one MTCs]
\label{thm:intro-rank-one-witt}
Suppose that char$(\kk)=p>2$, and let
$\C$ be a rank-one modular tensor category over $\kk$.
We have $\FPdim(\C)=p^n$ for some $n\in\mathbb Z_{\geq0}$,
and
\[
 [\C]=
 \begin{cases}
  [\Vect],&n\text{ even},\\
  [\C_1],&n\text{ odd}.
 \end{cases}
\]
The class $[\C_1]$ is nontrivial and has no semisimple
representative. Thus rank-one modular tensor categories represent
exactly these two Witt classes
(Theorem~\ref{thm:rank-one-witt-parity}).
\end{introtheorem}
The proof needs no classification up to braided equivalence. If $\FPdim(\C)\ge p^2$, a nonzero
self-extension of the unit yields a symmetric copy of $\Rep(\alpha_p)$
(Lemma~\ref{lem:rank-one-alpha-p-subcategory}); condensing its regular
algebra divides the dimension by $p^2$ without changing the Witt class.
Iteration ends at $\Vect$ or at $\C_1$, whose only haploid commutative
exact algebra is $\mathbf1$. Ostrik and Utiralova constructed over
$\mathbb C$ a Witt class with no semisimple representative
\cite[Theorem~5.20]{ostrik2026non}; in characteristic $p>2$ such a class
appears already in rank one, and it is the only nontrivial one there. In positive characteristic, D\'ecoppet considers Witt groups of finite braided tensor categories with a prescribed symmetric center and shows that certain mixed Verlinde categories are not relative Drinfeld centers \cite[\S3.16 and Proposition~3.62]{decoppet2024mixed}.
With \cite[Proposition~5.17]{ostrik2026non}, Theorem~\ref{thm:intro-rank-one-witt} also shows that
a rank-one modular tensor category of dimension $p^{2r}$ is the Drinfeld
center of a rank-one category of dimension $p^r$, while one of dimension
$p^{2r+1}$ becomes a center after taking the product with
$\C_1^{\mathrm{rev}}$ (Corollary~\ref{cor:rank-one-center-parity}).

\subsection{Prime categories of small dimension}
\label{subsec:rank-one-structure}

Theorems~\ref{thm:intro-main-classification}
and~\ref{thm:intro-dieudonne} concern bicommutative Hopf algebras, while a
rank-one category comes in general from a quasi-Hopf algebra. In small
dimension the gap closes: a noncommutative local quasi-Hopf algebra with
nondegenerate braided representation category has dimension at least
$p^4$ (Lemma~\ref{lem:small-noncommutative-dimension-bound}), so every
rank-one modular tensor category of dimension at most $p^3$ is
$\Rep(H,1,R_0)$ for a local bicommutative $H$ and a symmetric Hopf
copairing $R_0$ (Proposition~\ref{prop:small-bicommutative-presentation}).
A nontrivial modular category is \emph{prime} if it has no braided Deligne product 
decomposition into two nontrivial nondegenerate factors; under
Dieudonn\'e theory this becomes orthogonal indecomposability of the
paired module (Proposition~\ref{prop:dieudonne-braided-dictionary}).
Classifying such modules of length at most three and applying
Theorem~\ref{thm:intro-dieudonne} gives the following, which is Theorem~\ref{thm:prime-small-classification}.

\begin{introtheorem}[Prime rank-one MTCs of small dimension]
\label{thm:intro-prime-small}
Suppose that $\operatorname{char}\kk=p>2$. Up to equivalence, the prime rank-one modular tensor categories of dimensions $p$, $p^2$ and $p^3$ are those listed in Table~\ref{tab:prime-small-classification}.
\end{introtheorem}

\begin{table}[htbp]
\centering
\begin{tabular}{c|c|c|c}
$\FPdim$ & Group scheme & Prime modular categories & Number\\ \hline
$p$ & $\alpha_p$ & $\C_1$ & $1$\\
$p^2$ & $\mathcal E[p]$ & $\mathcal S_2$ & $1$\\
$p^3$ & $\cG_3$ & $\mathcal S_3^+,\ \mathcal S_3^-$ & $2$
\end{tabular}
\caption{Prime rank-one modular tensor categories through dimension $p^3$,
up to $\kk$-linear braided equivalence
(Theorem~\ref{thm:prime-small-classification}).}
\label{tab:prime-small-classification}
\end{table}

Here $\mathcal E[p]=\cG_2$ and $\cG_3$ are Frobenius kernels of a
supersingular elliptic curve, and $\mathcal S_2$, $\mathcal S_3^\pm$ are
defined in \S\ref{subsec:geometric-examples}; $\mathcal S_2$ is a
Drinfeld center and the other three are not
(Corollary~\ref{cor:rank-one-center-parity}). The underlying Hopf algebras $H$ are truncated polynomial algebras in one variable, and they are connected because 
nondegeneracy gives $H^*\cong H$, which is local; so they appear in the classifications of connected 
Hopf algebras of dimensions $p$, 
$p^2$ and $p^3$ \cite{wang2013connected,nguyen2015connected}; in
dimension $p^3$ one Hopf algebra carries two inequivalent modular
braidings (Remark~\ref{rem:connected-hopf-lists}).

\subsection{Outlook}

It would be interesting to extend Theorem~\ref{thm:intro-prime-small}
beyond dimension $p^3$. In the bicommutative case,
Theorem~\ref{thm:intro-dieudonne} reduces this to Dieudonn\'e modules of
length at least four with a self-adjoint isomorphism $M^\vee\to M$. From
dimension $p^4$ on, while Theorem~\ref{thm:intro-rank-one-witt} still applies, Lemma~\ref{lem:small-noncommutative-dimension-bound}
no longer excludes noncommutative local quasi-Hopf algebras.

\subsection{Organization}

In Section~\ref{sec:preliminaries}, we fix conventions for Hopf and
quasi-Hopf algebras, affine group schemes and abelian cohomology.
In Section~\ref{sec:braided-monoidal-categories}, we treat abelian
$3$-cohomology and local monodromy and prove
Theorem~\ref{thm:intro-rank-one-witt}.
In Section~\ref{sec:classification-quadratic-elements}, we prove
Theorem~\ref{thm:intro-main-classification} and its consequences.
In Section~\ref{sec:witt-group-scheme-examples}, we prove
Theorem~\ref{thm:intro-dieudonne} and treat the two families of examples.
In Section~\ref{sec:prime-small-classification}, we prove
Theorem~\ref{thm:intro-prime-small}. The appendices contain auxiliary
quasi-Hopf proofs and the Dieudonn\'e calculations.

\subsection{Acknowledgements}
This work was carried out as part of the Research in Teams program at the Banff International Research Station. The authors thank BIRS for its hospitality and support. X.W.\ was partly supported by Simons Travel Support for Mathematicians SFI-MPS-TSM-00025285. Q.Z.\ was partly supported by a start-up grant from the University of Manitoba and an NSERC Discovery Grant.  H.Y.\ was partly supported by an NSERC Discovery Grant and thanks MPIM, Bonn for its hospitality. H.Y. thanks Kenichi Shimizu for suggesting the question of classifying rank-one modular tensor categories up to Witt equivalence. 

\subsection{AI use disclosure}
The authors used ChatGPT and Claude to develop and
test ideas, generate and critique proposed proof arguments,
assist with computations and reference checking, and draft and revise
the manuscript. This assistance formed part of the research
and the writing process. The authors take full responsibility for the
contents of the paper.

\section{Preliminaries}\label{sec:preliminaries}
Throughout this paper, $\kk$ is an algebraically closed field of characteristic not two. In
Subsections~\ref{subsec:commutative-quotients}--\ref{subsec:rank-one-centers},
Sections~\ref{sec:witt-group-scheme-examples}--\ref{sec:prime-small-classification},
and Appendix~\ref{app:algebra-dieudonne}, we assume that
$\operatorname{char}\kk=p>2$.
Let $\Alg_{\kk}$ denote the category of commutative $\kk$-algebras.
For our tensor category conventions, see \cite{etingof2016tensor}.

\subsection{Hopf algebras}\label{sssec:hopf-algebra}
For standard Hopf-algebra conventions, see
\cite{radford2011hopf,kassel2012quantum}.
A Hopf algebra is written $(H,\mu,u,\Delta,\varepsilon,S)$, and we use
Sweedler notation $\Delta(h)=h_{(1)}\otimes h_{(2)}$. It is
\emph{bicommutative} if it is commutative and cocommutative; then $S^2=\id$.
We write
\[
  G(H)=\{g\in H:\Delta(g)=g\otimes g,\ \varepsilon(g)=1\},\qquad
  P(H)=\{x\in H:\Delta(x)=x\otimes1+1\otimes x,\ \varepsilon(x)=0\}.
\]
Thus $G(H)$ is the group of grouplike elements and $P(H)$ is the space
of primitive elements. The notation $G(H)$ is unrelated to the group
scheme symbol $\cG$. In characteristic $p>0$, every $x^{p^r}$ with $x\in P(H)$ is
again primitive.

When $H$ is finite-dimensional, its linear dual $H^*$ has convolution product
\[
  (\lambda\lambda')(h)=\lambda(h_{(1)})\lambda'(h_{(2)}),
  \qquad 1_{H^*}=\varepsilon,
\]
with coalgebra structure dual to multiplication and antipode
$S_{H^*}(\lambda)=\lambda\circ S$. Bicommutativity is preserved by duality.
For $A\in\Alg_{\kk}$, the convolution product
$(\alpha*\beta)(h)=\alpha(h_{(1)})\beta(h_{(2)})$ makes
$\Hom_{\alg}(H,A)$ a group with inverse $\alpha\circ S$; it is abelian when
$H$ is cocommutative.

\subsubsection{Hopf copairings}\label{sssec:hopf-copairing}

For Hopf algebras $H,H'$, a \emph{Hopf copairing} between $H$ and $H'$ is an element $\scR\in H\otimes H'$ such that
\begin{align}
(\Delta_H\otimes \id_{H'})(\scR)&=\scR_{13}\scR_{23}, \label{eq:cross-bichar-1}\\
(\id_H\otimes \Delta_{H'})(\scR)&=\scR_{13}\scR_{12}, \label{eq:cross-bichar-2}\\
(\varepsilon_H\otimes \id_{H'})(\scR)&=(\id_H\otimes \varepsilon_{H'})(\scR)=1.
\label{eq:cross-bichar-3}
\end{align}
Subscripts are leg indices: for $\scR=\sum r_i\otimes s_i$, $\scR_{13}=\sum r_i\otimes1\otimes s_i$, and similarly for the other legs. We write $\Cop(H, H')$ for the set of Hopf copairings between $H$ and $H'$.

When $H'$ is finite-dimensional and $\scR\in H\otimes H'$, the formula
\[
  \rho_{\scR}(f):=(\id\otimes f)(\scR)
\]
defines a map $\rho_{\scR}:(H')^*\to H$, which specializes to a map $H^*\to H$
when $H'=H$. Evaluating the copairing identities on functionals shows that
$\scR$ is a Hopf copairing if and only if $\rho_{\scR}$ is a coalgebra map
and an algebra anti-homomorphism; compare \cite[Proposition~12.2.11]{radford2011hopf} when $H=H'$ and $\scR$ is quasitriangular. 

For finite-dimensional $H,H'$, every $\scR\in\Cop(H,H')$ is invertible,
with
\begin{equation}\label{eq:copairing-inverse}
 \scR^{-1}=(S_H\otimes\id_{H'})(\scR)
           =(\id_H\otimes S_{H'}^{-1})(\scR).
\end{equation}
In the bicommutative case used below, $S_{H'}^2=\id$, so the second inverse
can also be written $(\id_H\otimes S_{H'})(\scR)$.
If $H,H'$ are commutative, $\Cop(H,H')$ is a subgroup of
$(H\otimes H')^\times$ under multiplication.

\subsection{Affine group schemes}\label{subsec:affine-group-schemes}
An \emph{affine group scheme} over $\kk$ is a functor
$\cG:\Alg_{\kk}\to\mathrm{Groups}$ whose underlying set-valued functor
is representable. We denote its representing algebra by $\cO(\cG)$,
so that
\[
  \cG(A)\simeq\Hom_{\alg}(\cO(\cG),A)
\]
naturally in $A\in\Alg_{\kk}$. We call $\cG$ \emph{commutative} if
$\cG(A)$ is an abelian group for every $A\in\Alg_{\kk}$.

The coordinate-algebra functor $\cG\mapsto\cO(\cG)$ is an antiequivalence
between affine group schemes over $\kk$ and commutative Hopf algebras; we write
$\Spec$ for a quasi-inverse
\cite{demazure1970groupes,waterhouse1979affine,milne2017algebraic}. Under this
correspondence, finite commutative group schemes correspond to
finite-dimensional bicommutative Hopf algebras. A finite group scheme is
\emph{\'etale} when its coordinate algebra is separable and
\emph{infinitesimal} when its coordinate algebra is local.

Over an algebraically closed field, every finite commutative group scheme has
the canonical connected--\'etale splitting
\[
  \cG\simeq \cG^0\times \cG_{\mathrm{\acute{e}t}},
\]
where $\cG^0$ is the identity component, which is infinitesimal, and
$\cG_{\mathrm{\acute{e}t}}$ is \'etale
\cite[\S6.8]{waterhouse1979affine}. Writing $H=\cO(\cG)$, we obtain
\[
  H\simeq H_{\mathrm{loc}}\otimes H_{\mathrm{et}},\qquad
  H_{\mathrm{loc}}:=\cO(\cG^0),\qquad
  H_{\mathrm{et}}:=\cO(\cG_{\mathrm{\acute{e}t}})\simeq \Fun(\Gamma,\kk)
\]
for a finite abelian group $\Gamma$, where $\Fun(\Gamma,\kk)$ is the
algebra of $\kk$-valued functions on $\Gamma$. For a finite commutative
group scheme, its Cartier dual is $\cG^D:=\Spec(\cO(\cG)^*)$, so
$\cO(\cG^D)=\cO(\cG)^*$.

A unit of $\cO(\cG)$ is a scheme morphism $\cG\to\mathbb G_m$.
For finite commutative $\cG,\cG'$, the copairing equations identify
$\Cop(\cO(\cG),\cO(\cG'))$ with bicharacters
$\cG\times\cG'\to\mathbb G_m$, that is, morphisms multiplicative in
each argument on points over every commutative $\kk$-algebra.

\subsection{Quasitriangular quasi-Hopf algebras}\label{subsec:quasi-hopf-conventions}
We recall the quasi-Hopf conventions used in Section~\ref{sec:braided-monoidal-categories}
to encode braided monoidal structures on $\Rep(H)$. The classical reference is
\cite{drinfeld1989quasi}; see \cite{bulacu2019quasi} for a recent account.

\subsubsection{Quasi-bialgebras}
A \emph{quasi-bialgebra} is a tuple $(H, \mu, u, \Delta, \varepsilon, \phi)$ where $(H,\mu, u)$ is a $\kk$-algebra, $\Delta: H \to H\otimes H$ and $\varepsilon: H \to \kk$ are algebra homomorphisms, and $\phi \in H\otimes H\otimes H$ is an invertible element called the \emph{associator}, such that the following axioms hold:
\begin{align}
(\id\otimes \id\otimes \Delta)(\phi) \, (\Delta\otimes \id\otimes \id)(\phi) & = (1\otimes \phi) \, (\id\otimes \Delta\otimes \id)(\phi) \, (\phi\otimes 1), \label{eq:associator-1} \\
(\varepsilon\otimes \id \otimes \id)(\phi) = (\id \otimes \varepsilon \otimes \id)(\phi) & = (\id \otimes \id \otimes \varepsilon)(\phi) = 1\otimes 1, \label{eq:associator-2} \\
\phi \; (\Delta\otimes \id)\Delta(h) \,\phi^{-1} & = (\id \otimes \Delta)\Delta(h), \quad \forall\, h\in H, \label{eq:associator-3} \\
(\id\otimes \varepsilon) \Delta(h) & = h = (\varepsilon\otimes\id)\Delta(h). \label{eq:associator-4}
\end{align}

We write
\[
  \phi = X^1 \otimes X^2 \otimes X^3,\qquad
  \phi^{-1} = x^1 \otimes x^2 \otimes x^3,
\]
with summation suppressed. Subscripts on two-tensors are leg indices:
$R_{ij}$ places $R^1$ in position $i$ and $R^2$ in position $j$, as in
Subsection~\ref{sssec:hopf-copairing}. Subscripts on $\phi$ instead list
components: $\phi_{ijk}=X^i\otimes X^j\otimes X^k$.
In particular, $\phi_{312}=X^3\otimes X^1\otimes X^2$; for a
three-cycle this differs from placing components in the indicated legs.

\subsubsection{Quasi-Hopf algebras}
A \emph{quasi-Hopf algebra} is a quasi-bialgebra $(H, \mu, u, \Delta, \varepsilon, \phi)$ together with an anti-algebra isomorphism $S: H \to H$ called the antipode, and elements $\alpha, \beta \in H$ such that the following axioms hold:
\begin{align}
  S(h_{(1)}) \alpha h_{(2)} = \varepsilon(h) \alpha, \quad h_{(1)} \beta S(h_{(2)}) = \varepsilon(h) \beta,\quad \forall\, h\in H, \label{eq:antipode-1} \\
 X^1 \beta S(X^2) \alpha X^3 = 1_H, \quad S(x^1) \alpha x^2 \beta S(x^3) = 1_H. \label{eq:antipode-2}
\end{align}
These equations imply $\varepsilon\circ S=\varepsilon$ and
$\varepsilon(\alpha)\varepsilon(\beta)=1$, so $\alpha$ and $\beta$ may be
rescaled to satisfy $\varepsilon(\alpha)=\varepsilon(\beta)=1$
\cite[Remarks~3.16(1)]{bulacu2019quasi}.
A Hopf algebra is a quasi-Hopf algebra with
$\phi=1\otimes1\otimes1$ and $\alpha=\beta=1$.

\subsubsection{Quasitriangular structures}
A \emph{quasitriangular quasi-bialgebra} is a quasi-bialgebra together with an invertible element $R = R^1 \otimes R^2 \in H\otimes H$ called the $R$-matrix, such that the following axioms hold:
\begin{align}
  (\Delta\otimes \id)(R) & = \phi_{231} R_{13} \phi_{132}^{-1} R_{23} \phi_{123}, \label{eq:quasi-triangular-1} \\
  (\id \otimes \Delta)(R) & = \phi_{312}^{-1} R_{13} \phi_{213} R_{12} \phi^{-1}_{123}, \label{eq:quasi-triangular-2} \\
  \Delta^{\mathrm{op}}(h) R & = R \Delta(h), \quad \forall\, h\in H. \label{eq:quasi-triangular-3}
\end{align}
These identities imply
\begin{align}
  (\varepsilon \otimes \id)(R) = (\id \otimes \varepsilon)(R) = 1_H. \label{eq:quasi-triangular-4}
\end{align}

\subsubsection{The braided category $\Rep(H,\phi,R)$}
Given a finite-dimensional quasi-Hopf algebra $H$, the category $\Rep(H)$ of
finite-dimensional left $H$-modules is a finite tensor category. Its tensor
product is the vector-space tensor product with action
\[
  h\cdot(v\otimes w)=h_{(1)}\cdot v\otimes h_{(2)}\cdot w.
\]
The unit object is the trivial $H$-module $\kk$, and the associativity
constraint is given by the action of the associator $\phi$:
\begin{align*}
  a_{V,W,Z}((v\otimes w)\otimes z) = \phi \cdot (v\otimes (w\otimes z))=X^1 \cdot v\otimes (X^2 \cdot w\otimes X^3 \cdot z), \quad v\in V, w\in W, z\in Z.
\end{align*}

If $H$ is quasitriangular, then $\Rep(H)$ is braided, with braiding given by the action of the $R$-matrix $R$: $c_{V,W}(v\otimes w) = R^2\cdot w\otimes R^1\cdot v$, for all $v\in V, w\in W$.

\subsubsection{Pseudotwists}\label{sssec:pseudotwists}
For a quasi-bialgebra $(H,\mu, u, \Delta, \varepsilon, \phi)$, an invertible element $J \in H\otimes H$ is called a \emph{pseudotwist} if it satisfies
\begin{align*}
  (\varepsilon \otimes \id)(J) = (\id \otimes \varepsilon)(J) = 1_H.
\end{align*}
This is often called a \emph{gauge transformation} in the quasi-Hopf literature.
Given a pseudotwist $J$ of $H$, we define a new quasi-bialgebra $H^J$ with the same algebra structure and counit, but with comultiplication and associator
\begin{align}
  \Delta^J(h) &= J \Delta(h) J^{-1},\quad \forall\, h\in H, \notag\\
  \phi^J &= (1\otimes J)(\id \otimes \Delta)(J)\, \phi\, (\Delta \otimes \id)(J^{-1})(J^{-1} \otimes 1). \label{eq:pseudotwisted-bialgebra}
\end{align}

If $H$ is a quasi-Hopf algebra, then so is $H^J$, with the same antipode
and with $\alpha,\beta$ changed accordingly.

Moreover, if $H$ is quasitriangular with $R$-matrix $R$, then $H^J$ is quasitriangular with $R$-matrix
\begin{align}\label{eq:pseudotwisted-R}
R^J = J_{21} R J^{-1}\, .
\end{align}

Two (quasitriangular) quasi-Hopf structures on the same underlying algebra are
\emph{gauge equivalent} if one can be
obtained from the other by this procedure.

\subsubsection{Braided tensor equivalences}\label{sssec:braidedtensorautoequiv}
Let $(H,\phi,R)$ and $(H',\phi',R')$ be finite-dimensional
quasitriangular quasi-Hopf algebras.  Fix a pseudotwist $J$ of $H$
and a quasitriangular quasi-bialgebra isomorphism
$\gamma:(H',\phi',R')\to(H^J,\phi^J,R^J)$.  Restriction of scalars along
$\gamma$ gives a braided tensor equivalence
$(F_\gamma,J):\Rep(H,\phi,R)\to\Rep(H',\phi',R')$.
We write $F_\gamma(V)=\!_\gamma V$ for the module obtained by restriction
of scalars. Its monoidal structure is given by the action of $J$ in the direction
$F_\gamma(V\otimes W)\to F_\gamma(V)\otimes F_\gamma(W)$.
The opposite tensorator direction uses $J^{-1}$.

\begin{sloppypar}
Conversely, by \cite[Theorem~2.2 and its proof]{ng2008central}, every tensor equivalence
$\Rep(H,\phi)\to\Rep(H',\phi')$ is isomorphic to some $(F_\gamma,J)$ for a 
pseudotwist $J$ of $H$ and a quasi-bialgebra isomorphism
$\gamma:(H',\phi')\to(H^J,\phi^J)$.  Such an equivalence is braided precisely
when $\gamma^{\otimes 2}(R')=R^J$, that is, when $\gamma$ is an isomorphism of
quasi\-triangular quasi-bialgebras.
\end{sloppypar}

Finally, the pairs $(\gamma,J)$ and $(\gamma',K)$ determine isomorphic
braided tensor equivalences if and only if there is an invertible element
$a\in H$ satisfying $\varepsilon(a)=1$,
\begin{align*}
\gamma'(h)\,=\,a\gamma(h)a^{-1}\quad \forall\, h\in H' \quad \text{and} \quad K\,=\,(a\otimes a)\, J\,\Delta(a)^{-1}\, ,
\end{align*}
where the natural isomorphism $\eta_a:\!_\gamma V\to\!_{\gamma'} V$ is
given by multiplication by $a$.

For $H'=H$ and $\gamma=\id_H$, these are exactly the braided equivalences
over the identity functor, with tensorator $J$; so gauge equivalence is
braided equivalence over the identity. In the bicommutative setting used
below, $H\otimes H$ is commutative, hence $\Delta^J=\Delta$, and gauge
equivalence is equivalence over the identity functor on $\Rep(H)$ with its
fixed tensor product.

\subsubsection{Nondegeneracy and modularity}\label{sssec:nondegeneracy}
The M\"uger center $\cZ_2(\mathcal C)$ of a braided finite tensor category
consists of the transparent objects $X$, for which
$c_{Y,X}c_{X,Y}=\id_{X\otimes Y}$ for every $Y$.
The category is \emph{nondegenerate} if its M\"uger center consists of
finite direct sums of the tensor unit. A \emph{modular tensor category}
is a finite ribbon tensor category whose braiding is nondegenerate.

A Hopf $R$-matrix is \emph{factorizable} if the map
$f\mapsto(f\otimes\id)(R_{21}R)$ is a bijection $H^*\to H$.
For bicommutative $H$, the monodromy is a symmetric Hopf copairing,
so this is equivalent to bijectivity of $\rho_{R_{21}R}$ in
Subsection~\ref{sssec:hopf-copairing}.

\subsection{Abelian cohomology of abelian groups}\label{subsec:group-cohomology}
We recall classical abelian cohomology, its trace isomorphism and the polar
identity used in the trace theorem and scalar evaluation. 

\subsubsection{Abelian $3$-cocycles}\label{sssec:abelian-3-cocycles}
Throughout this subsection, let $\Gamma$ be a finite abelian group and let
$M$ be an abelian group, written multiplicatively, with trivial
$\Gamma$-action. We use normalized group cochains: a cochain takes the
value $1$ whenever one of its arguments is the identity of $\Gamma$.
An abelian $3$-cocycle on $\Gamma$ with values in $M$ is a pair
$(\omega,c)$ such that $\omega:\Gamma^3\to M$ is a normalized $3$-cocycle,
\[
 \omega(y,z,w)\,\omega(x,yz,w)\,\omega(x,y,z)=\omega(xy,z,w)\,\omega(x,y,zw),
\]
and $c:\Gamma\times\Gamma\to M$ satisfies:
\begin{align}
  c(x,yz) & = c(x,z)\ c(x,y)\ \omega(y,z,x)^{-1}\ \omega(y,x,z)\ \omega(x,y,z)^{-1} , \label{eq:ab3cocycle1} \\
  c(xy,z) & = c(x,z)\ c(y,z)\ \omega(z,x,y)\ \omega(x,z,y)^{-1}\ \omega(x,y,z). \label{eq:ab3cocycle2}
\end{align}
The group of abelian $3$-cocycles is denoted by $Z^3_{\mathrm{ab}}(\Gamma,M)$, with pointwise operation
\[
  (\omega_1,c_1)\cdot(\omega_2,c_2)=(\omega_1\omega_2,c_1c_2).
\]
For a normalized cochain $f:\Gamma^2\to M$, put $f_{21}(x,y)=f(y,x)$.
The differential, indexed by its target degree, is
\[
  \partial^3(f)(x,y,z)
  =f(y,z)f(xy,z)^{-1}f(x,yz)f(x,y)^{-1}.
\]

An abelian $3$-cocycle $(\omega,c)$ is an abelian $3$-coboundary if there
is a normalized cochain $f:\Gamma^2\to M$ with
\[
  \omega = \partial^3(f), \qquad c = f_{21}f^{-1}.
\]
The group of abelian $3$-coboundaries is denoted by $B^3_{\mathrm{ab}}(\Gamma,M)$. The abelian $3$-cohomology group is defined as the quotient $H^3_{\mathrm{ab}}(\Gamma,M) = Z^3_{\mathrm{ab}}(\Gamma,M)/B^3_{\mathrm{ab}}(\Gamma,M)$.

\subsubsection{Quadratic forms}\label{sssec:quadratic-forms}
For a function $\bq:\Gamma\to M$, its \emph{polarization} is the function
$\bb_{\bq}:\Gamma\times \Gamma\to M$ defined by
\[ \bb_{\bq}(x,y) = \bq(xy)\bq(x)^{-1}\bq(y)^{-1}. \]
The function $\bq$ is called a \emph{quadratic form} if $\bq(x) = \bq(x^{-1})$
for all $x\in \Gamma$ and $\bb_{\bq}$ is a bicharacter. The group of quadratic forms from $\Gamma$ to $M$ is denoted by $Q(\Gamma,M)$.

The \emph{Eilenberg--Mac~Lane theorem}, in the trace formulation
of \cite[Theorem~2.4]{braunling2021quinn}, states that the map
\begin{equation}\label{eq:classical-trace}
    \mathrm{Tr} \colon H^3_{\mathrm{ab}}(\Gamma,M) \xrightarrow{\;\sim\;} Q(\Gamma,M),
    \qquad \mathrm{Tr}[(\omega,c)](x) = c(x,x),
\end{equation}
is an isomorphism of groups. For $\bq=\mathrm{Tr}[(\omega,c)]$, its polarization satisfies
\begin{equation*}
  \bb_{\bq}(x,y) = c(x,y) c(y,x), \quad \forall \, x,y\in \Gamma,
\end{equation*}
(see, e.g., the proof of \cite[Lemma 2.3]{galindo2025eilenberg}).
When $M=\kk^\times$, we omit $M$ from the notation and simply write $\mathrm{Tr}: H^3_{\mathrm{ab}}(\Gamma) \cong Q(\Gamma)$. See \cite{galindo2025eilenberg} for a recent proof of the Eilenberg--Mac~Lane theorem by reduction to cyclic groups, with references to earlier proofs.

\section{Braided structures and rank-one categories}
\label{sec:braided-monoidal-categories}

This section has two aims. First, we describe the braided structures on
$\Rep(H)$, for a finite-dimensional bicommutative Hopf algebra $H$, by
abelian $3$-cohomology (\S\ref{subsec:braided-from-comm-hopf}); when $H$
is local, the monodromy $R_{21}R$ alone determines the gauge class
(\S\ref{subsec:local-monodromy}). Second, we compute the Witt class of
every rank-one modular tensor category
(Theorem~\ref{thm:rank-one-witt-parity}).

The two aims meet because a rank-one braided finite tensor category in
characteristic $p>2$ is $\Rep(H)$ for a local quasitriangular quasi-Hopf algebra $H$
\cite[Theorem~6.2]{etingof2021finite} and \cite[Proposition~10.1]{bulacu2019quasi}, and the commutative quotients of
$H$ are bicommutative Hopf algebras (\S\ref{subsec:commutative-quotients}).
From these quotients we obtain a symmetric copy of $\Rep(\alpha_p)$
whenever the dimension is at least $p^2$
(Lemma~\ref{lem:rank-one-alpha-p-subcategory}), and condensing it divides
the dimension by $p^2$. Repeating, we reach either $\Vect$ or a fixed
category $\C_1$ of dimension $p$, so the Witt class is trivial in dimension
$p^{2r}$ and equals $[\C_1]$ in dimension $p^{2r+1}$. Along the way we need
the spherical and ribbon structures of \S\ref{subsec:rank-one-ribbon}, and
at the end we deduce which of these categories are Drinfeld centers
(\S\ref{subsec:rank-one-centers}).
Section~\ref{sec:classification-quadratic-elements} introduces quadratic
elements and extends the braided classification to arbitrary
bicommutative Hopf algebras.

\subsection{Braided structures and abelian cohomology}
\label{subsec:braided-from-comm-hopf}
We work over the standing field of characteristic different from two,
without a locality assumption.
Let $H$ be a finite-dimensional commutative Hopf algebra. We fix the
underlying $\kk$-linear category $\Rep(H)$, the tensor product bifunctor
defined by $\Delta$, the unit object defined by $\varepsilon$, and the
usual unit constraints. We classify associativity and braiding
constraints on these fixed data.

\begin{lemma}\label{lem:braided-commutative-background}
Braided monoidal structures on these fixed data exist if and only if
$H$ is cocommutative, and every such structure is rigid.
\end{lemma}
\begin{proof}
Naturality determines the associator by its value on
$1\otimes1\otimes1$ in the triple regular module, and determines the
braiding followed by the flip by its value on $1\otimes1$.
Thus these constraints give a unique pair of units $(\phi,R)$.
Since $H\otimes H$ is commutative, \eqref{eq:quasi-triangular-3}
forces $\Delta^{\mathrm{op}}=\Delta$. Conversely, a bicommutative Hopf
algebra has its usual symmetric tensor structure.
For every pair satisfying the pentagon, normalization and hexagons,
Lemma~\ref{lem:antipode-from-associator} supplies quasi-Hopf antipode
data, so the resulting category is rigid.
\end{proof}

By \cite[Proposition~3.17]{bulacu2019quasi}, any two choices of quasi-Hopf antipode
data on a fixed quasi-bialgebra are related by a transformation by an
invertible element. The tensor product, associator and braiding of the
module category do not involve these data, so they give no additional
parameters for the braided monoidal structure.

For the rest of this subsection, assume that $H$ is bicommutative.
Let $Z^3_{\mathrm{ab}}(H)$ be the set of pairs of units
$(\phi,R)\in(H^{\otimes3})^\times\times(H\otimes H)^\times$ satisfying
the pentagon \eqref{eq:associator-1}, normalization \eqref{eq:associator-2},
and the hexagons \eqref{eq:quasi-triangular-1} and \eqref{eq:quasi-triangular-2}.
Normalization of $R$ follows from the hexagons, as in
\eqref{eq:quasi-triangular-4}. The remaining quasi-bialgebra and
quasitriangular identities are automatic because $H$ is bicommutative.
Commutativity of all tensor powers of $H$ makes $Z^3_{\mathrm{ab}}(H)$
an abelian group under componentwise multiplication:
\[
 (\phi,R)(\phi',R')=(\phi\phi',RR').
\]

For a pseudotwist $J$, commutativity gives $\Delta^J=\Delta$.
The formulas \eqref{eq:pseudotwisted-bialgebra} and
\eqref{eq:pseudotwisted-R} therefore preserve the fixed tensor data and give
\[
 \phi^J=(\partial^3J)\phi,\qquad R^J=J_{21}J^{-1}R,
 \qquad d_{\mathrm{ab}}(J):=(\partial^3J,J_{21}J^{-1}).
\]
Here $\partial^3J$ is the Hopf form of the normalized differential
in \S\ref{subsec:group-cohomology}:
\begin{equation}\label{eq:sweedler-d2}
  \partial^3(J)\,
  :=\,
  (1\otimes J)(\id\otimes\Delta)(J)(\Delta\otimes\id)(J^{-1})(J^{-1}\otimes 1)
.
\end{equation}
It is the factor multiplying $\phi$ in
\eqref{eq:pseudotwisted-bialgebra}, written in the dual form of Sweedler
cohomology \cite{sweedler1968cohomology}; see
\cite[\S\S2.6.5--2.7]{doi1973cohomologies} for the
coproduct formula and normalization.
The pseudotwists form a group under multiplication,
and $d_{\mathrm{ab}}$ is a homomorphism into $Z^3_{\mathrm{ab}}(H)$: $d_{\mathrm{ab}}(J)$ is the twist of the trivial structure $(1,1\otimes1)$ by $J$ (\S\ref{sssec:pseudotwists}). Define its image to be
$B^3_{\mathrm{ab}}(H)$ and set
\[
 H^3_{\mathrm{ab}}(H):=Z^3_{\mathrm{ab}}(H)/B^3_{\mathrm{ab}}(H).
\]
\begin{lemma}\label{lem:function-algebra-cohomology}
Let $\Gamma$ be a finite abelian group and $H=\Fun(\Gamma,\kk)$.
Evaluation identifies the Hopf-algebraic abelian cocycles and coboundaries
with their classical counterparts, and hence
\[
 H^3_{\mathrm{ab}}(H)\cong H^3_{\mathrm{ab}}(\Gamma,\kk^\times).
\]
If $R$ corresponds to $c:\Gamma^2\to\kk^\times$, then
$\mu(R)(\gamma)=c(\gamma,\gamma)$.
\end{lemma}
\begin{proof}
Elements of $H^{\otimes n}$ are determined by evaluation on $\Gamma^n$.
Lemma~\ref{lem:scalar-cocycle} with $A=\kk$ therefore identifies the
cocycle equations. A normalized pseudotwist $J$ is a normalized cochain
$f:\Gamma^2\to\kk^\times$, and its coboundary is
$(\partial^3f,f_{21}f^{-1})$, as in
\S\ref{subsec:group-cohomology}.
Multiplication $\mu$ restricts functions along the diagonal, giving the
last assertion.
\end{proof}

The group $\Aut_{\mathrm{Hopf}}(H)$ acts by
\[
 \gamma\cdot(\phi,R)
 :=\bigl(\gamma^{\otimes3}(\phi),\gamma^{\otimes2}(R)\bigr).
\]
This action preserves $B^3_{\mathrm{ab}}(H)$ and hence descends to
$H^3_{\mathrm{ab}}(H)$. We write
\[
 \overline{H^3_{\mathrm{ab}}}(H)
 :=\Aut_{\mathrm{Hopf}}(H)\backslash H^3_{\mathrm{ab}}(H).
\]
These orbits account for equivalences whose underlying functor is
restriction along a Hopf automorphism.

\begin{proposition}\label{prop:BrMon-H3ab}
Let $H$ be a finite-dimensional bicommutative Hopf algebra.
With the fixed tensor data above, the following assertions hold.
\begin{enumerate}[(i)]
\item The assignment
\[
 (\phi,R)\longmapsto\Rep(H,\phi,R)
\]
induces a bijection between $H^3_{\mathrm{ab}}(H)$ and braided
monoidal structures on the fixed tensor data, up to gauge equivalence.
\item The same assignment induces a bijection
between $\overline{H^3_{\mathrm{ab}}}(H)$ and these structures up to
arbitrary $\kk$-linear braided tensor equivalence.
\item For $(\phi,R)\in Z^3_{\mathrm{ab}}(H)$, the group of $\kk$-linear
braided tensor autoequivalences of $\Rep(H,\phi,R)$, up to monoidal
natural isomorphism, is isomorphic to the stabilizer of $[(\phi,R)]$ in
$\Aut_{\mathrm{Hopf}}(H)$.
\end{enumerate}
\end{proposition}

\begin{proof}
(i) Braided structures correspond to $Z^3_{\mathrm{ab}}(H)$.
By \S\ref{sssec:braidedtensorautoequiv}, equivalences over the
identity have tensorator $J$, whose effect is multiplication by
$d_{\mathrm{ab}}(J)$. Taking the quotient gives $H^3_{\mathrm{ab}}(H)$.
For the related Hopf $2$-cocycle dictionary, see
\cite[Sections~2.1--2.2]{etingof2020invariant}.

(ii) Classes in the same orbit give equivalent categories: a pseudotwist
gives a braided tensor
equivalence over the identity functor, and a Hopf automorphism
$\gamma\in\Aut_{\mathrm{Hopf}}(H)$ gives restriction of scalars
along $\gamma^{-1}$, sending
$(\phi,R)$ to $\bigl(\gamma^{\otimes 3}(\phi),\gamma^{\otimes 2}(R)\bigr)$. 

Conversely, by \S\ref{sssec:braidedtensorautoequiv}, any braided tensor equivalence
\[
(F_\gamma,J):\Rep(H,\phi,R)\xrightarrow{\sim}\Rep(H,\phi',R')
\]
is given by a quasitriangular quasi-bialgebra isomorphism
\[
  \gamma:(H,\Delta,\varepsilon,\phi',R')
  \longrightarrow
  (H^J,\Delta^J,\varepsilon,\phi^J,R^J)
\]
for some pseudotwist $J$ of $H$.
Since $\Delta^J=\Delta$, $\gamma$ is a bialgebra automorphism, hence a Hopf
automorphism. The quasi-bialgebra isomorphism condition gives
$\gamma^{\otimes 3}(\phi')=\phi^J$, and braided compatibility gives
$\gamma^{\otimes 2}(R')=R^J$.
Putting $\eta=\gamma^{-1}$ and $J'=\eta^{\otimes 2}(J)$, we obtain
\[
  (\phi',R')
  =
  \bigl(\eta^{\otimes 3}(\phi),\eta^{\otimes 2}(R)\bigr)^{J'}.
\]
Thus the two cocycles determine the same element of
$\overline{H^3_{\mathrm{ab}}}(H)$.

(iii) By the proof of (ii), an autoequivalence $(F_\gamma,J)$ satisfies
$\gamma^{\otimes3}(\phi)=\phi^J$ and $\gamma^{\otimes2}(R)=R^J$, so $\gamma$
fixes $[(\phi,R)]$, and every element of the stabilizer arises in this way.
Since $H$ is commutative, the natural-isomorphism criterion of
\S\ref{sssec:braidedtensorautoequiv} identifies two pairs only if
they have the same $\gamma$. If $(\gamma,J)$ and $(\gamma,K)$ are two such
pairs, then $L=KJ^{-1}$ satisfies $\partial^3L=1$ and $L_{21}=L$, so it is a
normalized symmetric $2$-cocycle of $\Spec H$ and hence a coboundary
$L=(a\otimes a)\Delta(a)^{-1}$ with $\varepsilon(a)=1$
\cite[Lemma~1.6.1]{jensen1978picard}. Then
$K=(a\otimes a)J\Delta(a)^{-1}$, and the two pairs are isomorphic. Sending
$\gamma$ to restriction along $\gamma^{-1}$ is therefore a group
isomorphism.
\end{proof}

The same argument compares two bicommutative Hopf algebras $H,H'$:
a braided equivalence between their structures is a gauge transformation
followed by restriction along a Hopf isomorphism. Indeed, the
quasi-bialgebra isomorphism in
\S\ref{sssec:braidedtensorautoequiv} preserves the original
coproducts, because twists leave them unchanged.

\subsection{Local braided structures}\label{subsec:local-monodromy}

For local bicommutative Hopf algebras, monodromy determines the gauge
class. We prove this before introducing quadratic elements.
The square roots below are normalized at the augmentation; their
existence and uniqueness follow from the next lemma, proved in
Appendix~\ref{app:quadratic-verifications}.

\begin{lemma}\label{lem:square-root}
Let $A$ be a finite-dimensional local commutative $\kk$-algebra with
maximal ideal $\mathfrak m$. Every $u\in1+\mathfrak m$ has a unique
square root in $1+\mathfrak m$, called its \emph{normalized square root}.
If $H$ is finite-dimensional, local and bicommutative, taking normalized
square roots in $H\otimes H$ preserves Hopf copairings and symmetric
Hopf copairings.
\end{lemma}

\begin{lemma}\label{lem:grouplike-sfixed}
Let $H$ be a finite-dimensional local bicommutative Hopf algebra over $\kk$. If $u\in G(H)$ satisfies $S(u)=u$, then $u=1$.
\end{lemma}
\begin{proof}
The antipode identity gives $u^2=1$. Both $u$ and $1$ lie in
$1+\rad H$, so uniqueness in Lemma~\ref{lem:square-root} gives $u=1$.
\end{proof}

\begin{lemma}\label{lem:triangular-bicommutative}
Assume $\operatorname{char}\kk=p>2$. Let $H$ be a finite-dimensional
bicommutative Hopf algebra and $(\phi,R)\in Z^3_{\mathrm{ab}}(H)$.
If $R_{21}R=1$, then
\[
 [(\phi,R)]=[(1,R_u)],\qquad
 R_u=\tfrac12(1\otimes1+1\otimes u+u\otimes1-u\otimes u),
\]
for a grouplike $u\in H$ with $u^2=1$. If $H$ is local, the class is trivial.
\end{lemma}
\begin{proof}
All simple $H$-modules are one-dimensional, so tensor products of
semisimple objects are semisimple and the triangular quasi-Hopf
algebra has the Chevalley property. By
\cite[Theorem~3.1]{etingof2021finite}, a pseudotwist takes it to
$(H^J,1,R_u)$ with $u$ grouplike and $u^2=1$.
Commutativity of $H\otimes H$ gives $\Delta^J=\Delta$, so $u$ is
grouplike for the original Hopf structure. This proves the asserted
equality of gauge classes. If $H$ is local,
Lemma~\ref{lem:grouplike-sfixed} gives $u=1$.
\end{proof}

\begin{proposition}\label{prop:local-monodromy-classification}
Let $H$ be a finite-dimensional local bicommutative Hopf algebra.
The map
\[
 H^3_{\mathrm{ab}}(H)\longrightarrow
 \{R_0\in\Cop(H,H): (R_0)_{21}=R_0\},\qquad
 [(\phi,R)]\longmapsto\sqrt{R_{21}R},
\]
is an $\Aut_{\mathrm{Hopf}}(H)$-equivariant group isomorphism, with
inverse $R_0\mapsto[(1,R_0)]$. In particular, $(\phi,R)$ is gauge
equivalent over the identity functor to $(1,\sqrt{R_{21}R})$.
\end{proposition}
\begin{proof}
In characteristic zero, Cartier's theorem gives $H=\kk$
\cite[Chapter~11, \S11.4]{waterhouse1979affine}, so the claim
is immediate. Assume $\operatorname{char}\kk=p>2$.
Put $M=R_{21}R$. The element $(\Delta\otimes\id)(R_{21})$ is obtained
from $(\id\otimes\Delta)(R)$ by cyclically permuting the tensor legs.
Since $H^{\otimes3}$ is commutative, \eqref{eq:quasi-triangular-1} and
\eqref{eq:quasi-triangular-2} therefore give
$(\Delta\otimes\id)(M)=M_{13}M_{23}$: the associator factors contributed
by the two hexagons are mutually inverse. The same computation gives
$(\id\otimes\Delta)(M)=M_{13}M_{12}$, and \eqref{eq:quasi-triangular-4}
gives the counit conditions, so $M$ is a Hopf copairing. It is symmetric because
$H\otimes H$ is commutative, and its normalization puts it in
$1+\rad(H\otimes H)$. Lemma~\ref{lem:square-root} makes
$R_0=\sqrt M$ a symmetric Hopf copairing.
The hexagons with trivial associator are precisely the copairing
identities, so $(1,R_0)$ is a cocycle. The product cocycle
$(\phi,RR_0^{-1})$ has monodromy $MR_0^{-2}=1$ and is gauge trivial
by Lemma~\ref{lem:triangular-bicommutative}. Hence
$[(\phi,R)]=[(1,R_0)]$.

Monodromy is unchanged by a pseudotwist:
\[
 (R^J)_{21}R^J=J(R_{21}R)J^{-1}=R_{21}R.
\]
Thus the map is well defined, and the preceding equality identifies
its inverse. Conversely, the monodromy of $(1,R_0)$ is $R_0^2$,
whose normalized root is $R_0$. Finally, normalized roots commute
with products and Hopf automorphisms, giving the group law and equivariance.
\end{proof}

Arbitrary braided equivalence is obtained by taking Hopf-automorphism
orbits, as in Proposition~\ref{prop:BrMon-H3ab}(ii).

\subsection{Commutative quotients}\label{subsec:commutative-quotients}
From here to the end of this section, assume that $\operatorname{char}\kk=p>2$.
For an algebra $H$, write $H^{\rm ab}=H/I$, where $I$ is the ideal
generated by the commutators $xy-yx$.

Let $H$ be a finite-dimensional quasitriangular quasi-Hopf algebra.
The following lemmas give a single quotient
through which all commutative quotients factor and relate
its monodromy to the center of $H$.

\begin{lemma}\label{lem:projected-monodromy-1}
  The algebra $H^{\rm ab}$ is a quasitriangular quasi-Hopf quotient,
and every commutative quasi-Hopf quotient of $H$ factors through it.
If $H$ is local with radical $\fm$, then $H^{\rm ab}$ is local and
$I\subseteq \fm^2$; in particular the quotient preserves $\fm/\fm^2$.
\end{lemma}
\begin{proof}
The image of $\Delta(I)$ in $H^{\rm ab}\otimes H^{\rm ab}$ vanishes,
because this algebra is commutative. Also $\varepsilon(I)=0$ and
$S(I)=I$, since the anti-algebra isomorphism $S$ preserves commutators. The quotient therefore inherits the quasi-Hopf structure
\cite[Proposition~3.29]{bulacu2019quasi} and the image of $R$.
Every algebra map to a commutative algebra kills $I$, proving the
factorization assertion. If $H=\kk1+\fm$ is local, then
$[H,H]=[\fm,\fm]\subseteq \fm^2$, so $I\subseteq \fm^2$ and the quotient is local.
\end{proof}

\begin{lemma}\label{lem:projected-monodromy-2}
Let $\pi:H\twoheadrightarrow \bar H$ be a quasi-Hopf quotient with $\bar H$
commutative. Then the underlying algebra, coproduct and antipode of $\bar H$
form a bicommutative Hopf algebra. Equip $\bar H^*$ with its ordinary dual
Hopf structure, and put $N=(\pi\otimes\id)(R_{21}R)$. The map
\[
 \theta_\pi:\bar H^*\longrightarrow Z(H),\qquad
 \theta_\pi(f)=(f\otimes\id)(N)
\]
is a unital algebra map satisfying
\[
 \Delta_H\theta_\pi=(\theta_\pi\otimes\theta_\pi)\Delta_{\bar H^*},
 \qquad \varepsilon_H\theta_\pi=\varepsilon_{\bar H^*}.
\]
\end{lemma}
\begin{proof}
Commutativity of $\bar H$ makes its coproduct coassociative, and the
quasitriangular identity makes it cocommutative. Set
$a=\pi(\alpha)$ and $b=\pi(\beta)$. The first identity in
\eqref{eq:antipode-2} gives
$ab\sum X_{\bar H}^1S_{\bar H}(X_{\bar H}^2)X_{\bar H}^3=1$, so $a,b$ are units.
Cancelling them in \eqref{eq:antipode-1} gives the ordinary antipode
identities for $\bar H$.

\emph{Centrality.}
Write $M=R_{21}R$. By \eqref{eq:quasi-triangular-3}, $M$ commutes
with $\Delta(h)$, so $N$ commutes with $(\pi\otimes\id)\Delta(h)$
and with $\bar H\otimes1$.
Commutativity of $\bar H$ makes
\[
 \psi:H^{\otimes3}\longrightarrow \bar H\otimes H,\qquad
 \psi(x\otimes y\otimes z)=\pi(S(x)y)\otimes z
\]
an algebra map. Put $g=\psi(\phi)$, which is invertible.
The ordinary antipode identity in $\bar H$ gives
$\psi((\Delta\otimes\id)\Delta(h))=1\otimes h$.
Applying $\psi$ to \eqref{eq:associator-3} therefore yields
\[
 g(1\otimes h)g^{-1}
 =\sum(\pi S(h_{(1)})\otimes1)(\pi\otimes\id)\Delta(h_{(2)}).
\]
The right side commutes with $N$. Hence $g^{-1}Ng$ commutes with
$1\otimes H$, and also with $\bar H\otimes1$. It is central in $\bar H\otimes H$,
so conjugating it by $g$ leaves it unchanged. Thus $N\in \bar H\otimes Z(H)$.

\emph{The coproduct identities.}
Multiplying the quasi-hexagons
\eqref{eq:quasi-triangular-1} and \eqref{eq:quasi-triangular-2} gives
\[
 \begin{aligned}
 (\Delta\otimes\id)M
 &=\phi_{123}^{-1}R_{32}\phi_{132}M_{13}
      \phi_{132}^{-1}R_{23}\phi_{123},\\
 (\id\otimes\Delta)M
 &=\phi_{123}R_{21}\phi_{213}^{-1}M_{13}
      \phi_{213}R_{12}\phi_{123}^{-1}.
 \end{aligned}
\]
Apply $\pi\otimes\pi\otimes\id$ to the first identity and
$\pi\otimes\id\otimes\id$ to the second. In each projected identity, $M_{13}$ becomes the central element
$N_{13}$. Move it outside the product and use
$R_{32}R_{23}=M_{23}$ in the first identity and
$R_{21}R_{12}=M_{12}$ in the second. The associator factors cancel, giving
\begin{equation}\label{eq:projected-monodromy-copairing}
 (\Delta_{\bar H}\otimes\id)N=N_{13}N_{23},\qquad
 (\id\otimes\Delta_H)N=N_{12}N_{13}.
\end{equation}
Together with
$(\varepsilon_{\bar H}\otimes\id)N=1$ and
$(\id\otimes\varepsilon_H)N=1$, these identities give the asserted
algebra and coproduct properties of $\theta_\pi$.
\end{proof}

\begin{lemma}\label{lem:projected-monodromy-injective}
If $\Rep(H)$ is nondegenerate, then $\theta_\pi$ is injective.
\end{lemma}
\begin{proof}
Suppose $K=\ker\theta_\pi\ne0$. The algebra, counit and coproduct
identities make $K$ a biideal of $\bar H^*$: for the coideal condition, use
$\ker(\theta_\pi\otimes\theta_\pi)=K\otimes \bar H^*+\bar H^*\otimes K$.
Thus its annihilator $B=K^\perp\subseteq \bar H$
is a proper subbialgebra, and $N\in B\otimes H$.
It is a Hopf subalgebra: in the finite-dimensional convolution algebra
$\End_\kk(\bar H)$, the inverse $S_{\bar H}$ of $\id_{\bar H}$ is a polynomial in
$\id_{\bar H}$, and all its convolution powers preserve $B$.
Since $\bar H$ is commutative, $B$ is normal and $\bar HB^+$ is a Hopf ideal, where
$B^+=\ker(\varepsilon|_B)$. Put $\bar H_0=\bar H/\bar HB^+$.
Freeness for the underlying ordinary Hopf algebras $B\subseteq \bar H$
\cite[Theorem~7.79]{bulacu2019quasi} gives
\[
 \dim \bar H_0=\frac{\dim \bar H}{\dim B}>1.
\]
The associator, $R$-matrix and quasi-antipode elements descend to
$\bar H_0$, since $\bar HB^+$ is stable under the antipode. Thus $\bar H_0$ is also
a quasi-Hopf quotient of $H$.
The quotient map restricts to the counit on $B$, so the image of $N$
in $\bar H_0\otimes H$ is $1\otimes1$. Every inflated $\bar H_0$-module is
therefore transparent in $\Rep(H)$. Nondegeneracy makes all such
modules sums of the tensor unit. Applied to the faithful regular
$\bar H_0$-module, this forces $\bar H_0=\kk$, contradicting $\dim \bar H_0>1$.
Hence $\theta_\pi$ is injective.

\end{proof}

\begin{corollary}\label{cor:local-monodromy-primitives}
Let $H$ be a local quasitriangular quasi-Hopf algebra of finite dimension.
Assume $\Rep(H)$ is nondegenerate, and put $\fm=\rad H$ and $\bar H=H^{\rm ab}$.
Then $\bar H^*$ is local, and $\theta_\pi:\bar H^*\hookrightarrow Z(H)$ for
$\pi:H\twoheadrightarrow \bar H$ restricts to an injection
\[
 (\fm/\fm^2)^*\longrightarrow
 \{z\in Z(H):\Delta(z)=z\otimes1+1\otimes z\},\qquad
 \lambda\longmapsto(\lambda\otimes\id)(R_{21}R).
\]
Here $\lambda$ is extended to $H=\kk1\oplus \fm$ by zero on $\kk1+\fm^2$.
\end{corollary}
\begin{proof}
Lemma~\ref{lem:projected-monodromy-injective} makes $\theta_\pi$ an
embedding, and Lemma~\ref{lem:projected-monodromy-1} identifies the
cotangent space of $\bar H$ with $\fm/\fm^2$.
Since $\theta_\pi$ preserves counits, it sends the augmentation ideal
of $\bar H^*$ into the nilpotent ideal $\fm$. Injectivity makes that augmentation
ideal nilpotent, so $\bar H^*$ is local. Its primitive space is $(\fm/\fm^2)^*$,
and the coproduct identity for $\theta_\pi$ gives the stated restriction.
\end{proof}

\begingroup
\subsection{Spherical and ribbon structures in rank one}\label{subsec:rank-one-ribbon}

We first establish the spherical and ribbon structures needed below.
The center assertions use
Shimizu's ribbon classification and modularity theorem
\cite[Theorems~5.4 and~5.11]{shimizu2023ribbon}.
A rank-one finite tensor category $\D$ is unimodular: its distinguished
invertible object is simple, hence isomorphic to $\mathbf1$. Its Radford
isomorphism is therefore a monoidal isomorphism
$\delta:\id_{\D}\to(-)^{****}$. We call a pivotal structure
$j:\id_{\D}\to(-)^{**}$ \emph{spherical} if
$j_X^{**}j_X=\delta_X$, as in
\cite[Section~5.6]{shimizu2023ribbon}.

\begin{proposition}\label{prop:rank-one-spherical-ribbon}
\label{subsec:rank-one-spherical-proof}
Let $\operatorname{char}\kk=p>2$, and let $\D$ 
be a rank-one finite tensor category. Then $\D$ has a unique spherical
pivotal structure, and its Drinfeld center, which need not have rank one,
has a unique ribbon structure
and is modular. If $\D$ is braided, it has a unique ribbon structure;
in particular, a nondegenerate rank-one braided finite tensor category
is modular.
\end{proposition}
\begin{proof}
Write $\D\simeq\Rep(H)$ for a local quasi-Hopf algebra $H$
\cite[Theorem~6.2]{etingof2021finite}, and put
$\fm=\rad H$, $\sigma=S^2$ and $T=(-)^{**}$.
Normalize $\varepsilon(\alpha)=\varepsilon(\beta)=1$.
Under vector-space biduality, $T$ is pullback along $\sigma$ and
leaves underlying linear maps unchanged
\cite[Proposition~3.41 and Theorem~7.18(ii)]{bulacu2019quasi}.

\emph{A spherical pivotal structure.}
For $h\in \fm$, counitality gives
$\Delta(h)-h\otimes1-1\otimes h\in \fm\otimes \fm$.
The quasi-antipode identity modulo $\fm^2$ therefore gives
$S(h)\equiv-h\pmod{\fm^2}$.
Thus $\sigma$ acts trivially on $\operatorname{gr}_{\fm}H$, which is
generated in degree one, so $\sigma-\id$ is nilpotent and
$\sigma$ has $p$-power order.
The tensorator $TX\otimes TY\to T(X\otimes Y)$ is the action of
an invertible element $\zeta\in H\otimes H$: evaluate it on the
regular modules at $1\otimes1$ and use naturality.
Normalize the unit constraint, so
$\zeta\in1+\rad(H\otimes H)$.

Represent the Radford isomorphism
$\delta:\id\to T^2$ by $a\in1+\fm$.
The tensorator of $T^2$ is
$\zeta(\sigma\otimes\sigma)(\zeta)$: first apply the tensorator
at $(TX,TY)$ and then apply $T$ to the tensorator at $(X,Y)$.
Intertwining and monoidality give
\[
 \sigma^2=\operatorname{Ad}(a),\qquad
 \Delta(a)=\zeta(\sigma\otimes\sigma)(\zeta)(a\otimes a).
\]
Choose $m=p^N$ such that $\sigma^m=\id$ and $u^m=1$ for every
$u\in1+\fm$ and every $u\in1+\rad(H\otimes H)$.
Such an $m$ exists by nilpotence. Set $q=(m+1)/2$ and $g=a^q$.
Then $g^2=a$ and
$\operatorname{Ad}(g)=\sigma^{2q}=\sigma$, so $g$ represents a
natural isomorphism $j:\id\to T$.
Substituting $a=g^2$ and $\sigma=\operatorname{Ad}(g)$ into the
Radford identity gives
\[
 \Delta(g)^2=\bigl(\zeta(g\otimes g)\bigr)^2.
\]
Squaring is injective on $1+\rad(H\otimes H)$, since
$u=(u^2)^q$ for every such $u$.
Both square roots lie in this group, so
$\Delta(g)=\zeta(g\otimes g)$.
This is the monoidality of $j$, and $g^2=a$ is precisely
$T(j)j=\delta$.
Any other spherical pivotal structure gives a normalized square root
of $a$; the same argument in $1+\fm$ proves uniqueness.

\smallskip\noindent
\emph{Ribbon structures.}
By \cite[Theorem~5.11]{shimizu2023ribbon}, $\cZ(\D)$ is modular.
The ribbon parametrization
\cite[Lemma~5.2 and Theorem~5.4]{shimizu2023ribbon} identifies its ribbon
structures with square roots of the Radford object. Their underlying
invertible object in $\D$ must be the unit, so these are precisely the
spherical pivotal structures just classified. This proves uniqueness
on the center. If $\D$ is braided,
\cite[Lemma~5.9]{shimizu2023ribbon} identifies the same spherical
condition with the ribbon condition, proving the last assertion.
\end{proof}

\subsection{Witt classes}\label{sec:rank-one-witt}

The main step in the Witt classification is to find a symmetric copy of
$\Rep(\alpha_p)$ whenever the dimension is at least $p^2$. Passing to
local modules over its regular algebra divides the category's dimension
by $p^2$. Repetition reaches $\Vect$ or $\C_1$, defined below.

Put $B_p:=\kk[x]/(x^p)$ with $x$ primitive, and let $\C_1$ be
$\Rep(B_p,1,R_1)$, where
$R_1=\sum_{j=0}^{p-1}(x^j\otimes x^j)/j!$. Its unique ribbon structure
is supplied by Proposition~\ref{prop:rank-one-spherical-ribbon}.
We use the nonsemisimple Witt group $\mathcal W^{\mathrm{ns}}$ of
\cite[Definition~7.2]{shimizu2024commutative} (building on prior works \cite{davydov2013witt}, \cite{laugwitz2023constructing}):
$[\C]=[\D]$ if
$\C\boxtimes\cZ(\mathcal E)\simeq\D\boxtimes\cZ(\mathcal F)$
as braided tensor categories for some finite tensor categories
$\mathcal E,\mathcal F$.

\subsubsection{A symmetric subcategory from a self-extension}

Lemma~\ref{lem:projected-monodromy-1} and
Corollary~\ref{cor:local-monodromy-primitives} give a quotient of
dimension $p$. If the corresponding braided subcategory is
nondegenerate, it splits off; repeating the construction in its
centralizer gives a symmetric copy of $\Rep(\alpha_p)$.

\begin{lemma}\label{lem:rank-one-alpha-p-subcategory}
Let $\C$ be a nontrivial rank-one modular tensor category.
\begin{enumerate}[(i)]
\item If $\FPdim(\C)=p$, then $\C$ is braided equivalent to $\C_1$.
\item If $\FPdim(\C)\ge p^2$, then $\C$ contains a symmetric tensor
full subcategory equivalent to $\Rep(\alpha_p)$.
\end{enumerate}
\end{lemma}
\begin{proof}
By \cite[Theorem~6.2]{etingof2021finite} and \cite[Proposition~10.1]{bulacu2019quasi}, write
$\C\simeq\Rep(H)$, where $H$ is local and quasitriangular,
$\fm=\rad H=\ker\varepsilon$, and $\dim H=\FPdim(\C)=p^n$.

\emph{A quotient of dimension $p$.}
Since $H\ne\kk$, Nakayama's lemma gives $(\fm/\fm^2)^*\ne0$.
Choose $0\ne\lambda\in(\fm/\fm^2)^*$ and put
$\pi:H\twoheadrightarrow \bar H=H^{\rm ab}$.
Lemmas~\ref{lem:projected-monodromy-1} and~\ref{lem:projected-monodromy-2}
make $\bar H$ a local quotient whose underlying structure is bicommutative Hopf,
and Corollary~\ref{cor:local-monodromy-primitives} identifies $\lambda$
with a nonzero primitive of the local algebra $\bar H^*$. Its counit is zero,
so $\lambda$ is nilpotent, and its iterated $p$th powers are primitive. Let $e$ be the last nonzero
one, so $e^p=0$. If its least nilpotency index were $1<r<p$, then
$1,e,\ldots,e^{r-1}$ would be linearly independent, and the coefficient
of $e^{r-1}\otimes e$ in the binomial expansion of $\Delta(e^r)$ would
be $r\ne0$, a contradiction. Thus $\kk[e]\cong B_p$ as Hopf algebras.
Dualizing this inclusion and using the self-duality of
$\alpha_p$ gives
\[
 H\twoheadrightarrow \bar H\twoheadrightarrow B_p.
\]
The associator and $R$-matrix descend along this quotient.
Proposition~\ref{prop:local-monodromy-classification} makes the resulting braided
structure on $B_p$ gauge equivalent to $(1,R_c)$, where
$R_c=\sum_{j=0}^{p-1}c^jx^j\otimes x^j/j!$.
Indeed its Hopf copairings correspond to Hopf maps $B_p^*\to B_p$,
and $P(B_p)=\kk x$.
Inflation and this gauge equivalence give an exact fully faithful
braided embedding
$\mathcal T_c:=\Rep(B_p,1,R_c)\hookrightarrow\C$, with image closed
under finite sums, subquotients, tensor products and duals.
The monodromy is $R_{2c}$. A module $V$ is transparent precisely when
$(\rho_V\otimes\id)(R_{2c})=\id_V\otimes1$, by testing against the
faithful regular module. If $c\ne0$, the coefficient of $x$ in the
second factor gives $2c\rho_V(x)=0$, so $V$ is a sum of trivial modules.
Thus $\mathcal T_c$ is nondegenerate. If $c=0$, the category is symmetric
and nontrivial, so it is degenerate.
If $\FPdim(\C)=p$, the quotient is an isomorphism; nondegeneracy
forces $c\ne0$, and rescaling $x$ gives a braided equivalence with
$\C_1$. This proves (i).

\smallskip\noindent
\emph{A symmetric subcategory.}
Suppose $\FPdim(\C)\ge p^2$. If $c=0$, the image is already symmetric.
Otherwise \cite[Theorems~4.3 and~4.17]{laugwitz2022relative} give
$\C\simeq\mathcal T_c\boxtimes\C'$, where $\C'$ is rank one and
modular, of dimension $\FPdim(\C)/p\ge p$.
Repeating the construction in $\C'$ gives either a symmetric copy or
$\mathcal T_{c'}$ with $c'\ne0$.
In the latter case choose $a\in\kk$ with $c+c'a^2=0$.
Write $x$ and $y$ for the primitive generators of the two factors
$B_p$ underlying $\mathcal T_c\boxtimes\mathcal T_{c'}$, and $t$ for the
primitive generator of the target $B_p$.
The Hopf quotient $B_p\otimes B_p\to B_p$ given by
$x\mapsto t$, $y\mapsto at$ sends the product braiding to
$R_{c+c'a^2}=1$. Its inflation gives the required symmetric
$\Rep(\alpha_p)$, proving (ii).
\end{proof}

\subsubsection{Condensation and Witt classes}

For a commutative algebra $L$ in a ribbon finite tensor category $\C$,
a right module $(M,\rho_M)$ is \emph{local} if
$\rho_M\circ c_{L,M}\circ c_{M,L}=\rho_M$; we write
$\C_L^{\mathrm{loc}}$ for their category.
The algebra $L$ is \emph{haploid} if $\Hom_\C(\mathbf1,L)\cong\kk$,
and \emph{exact} if $P\otimes M$ is projective in $\C_L$ for every
projective $P\in\C$ and every $M\in\C_L$.
A Frobenius algebra $L$ has a morphism $\lambda:L\to\mathbf1$ for which
the multiplication pairing $\lambda\circ\mu_L$ is nondegenerate. For a commutative Frobenius algebra, symmetry is relative
to the inherited ribbon pivotal structure and is equivalent to trivial
twist \cite[Lemma~2.6]{shimizu2024commutative}.

We call $\C$ \emph{completely anisotropic} if its only haploid
commutative exact algebra is $\mathbf1$; for such algebras, haploidity is
equivalent to indecomposability \cite[Lemma~5.8]{shimizu2024commutative}.

\begin{theorem}[Witt classification of rank-one modular tensor categories]\label{thm:rank-one-witt-parity}
Let $\C$ be a rank-one modular tensor category.
\begin{enumerate}[(i)]
\item If $\FPdim(\C)\geq p^2$, let $L$ be the regular algebra of a
symmetric copy of $\Rep(\alpha_p)$ supplied by
Lemma~\ref{lem:rank-one-alpha-p-subcategory}(ii).
Then $L$ is haploid, commutative,
exact and symmetric Frobenius. Moreover, $\C_L^{\mathrm{loc}}$
is rank one and modular, with
$\FPdim(\C_L^{\mathrm{loc}})=\FPdim(\C)/p^2$.
\item We have $\FPdim(\C)=p^r$ for some $r\in\mathbb Z_{\geq0}$,
and
\[
 [\C]=
 \begin{cases}
  [\Vect],&r\text{ even},\\
  [\C_1],&r\text{ odd}.
 \end{cases}
\]
The class $[\C_1]$ is nontrivial and has no semisimple
representative. Thus rank-one modular tensor categories represent
exactly these two Witt classes.
\end{enumerate}
\end{theorem}
\begin{proof}
By \cite[Theorem~6.2]{etingof2021finite}, $\FPdim(\C)=p^r$ for some
$r\ge0$. If $r=0$, then $\C\simeq\Vect$. Suppose first that
$d:=\FPdim(\C)\ge p^2$. Lemma~\ref{lem:rank-one-alpha-p-subcategory}(ii)
gives a symmetric tensor full copy of $\Rep(\alpha_p)$ in $\C$.

\emph{Condensation preserves rank one.}
We verify that the regular algebra of this symmetric subcategory satisfies
the hypotheses for condensation. Write it as
$L=\cO(\alpha_p)=\kk[u]/(u^p)$,
with $x$ acting by differentiation. No proper nonzero ideal $(u^j)$
is stable under this action, since $x\cdot u^j=ju^{j-1}$ for $1\leq j<p$.
Thus $L$ is simple as an algebra object in $\C$, and
$\ker(x|_L)=\kk$ makes it haploid.
The top-coefficient functional is equivariant and its multiplication
pairing is nondegenerate, so $L$ is a Frobenius algebra.
On the symmetric subcategory $\Rep(B_p,1,1)$, the inherited twist
is represented by a central unit $v$. Balancing and compatibility
with duality give $\Delta(v)=v\otimes v$ and $S(v)=v$.
Lemma~\ref{lem:grouplike-sfixed} gives $v=1$, so $L$ is symmetric Frobenius.
By \cite[Corollary~5.23 and its proof]{shimizu2024commutative},
$L$ is exact and $\C_L^{\mathrm{loc}}$ is modular;
its dimension is $d/p^2$ by \cite[Lemma~5.17]{shimizu2024commutative}.
By \cite[Theorem~5.5]{shimizu2024commutative}, $\C_L$ is a finite
tensor category with simple unit $L$.
Let $M$ be a simple $L$-module, and write $U(M)$ for its underlying
object. It has finite length, so it has a simple subobject, necessarily
$\mathbf1$. The inclusion $\mathbf1\hookrightarrow U(M)$ corresponds by free-module
adjunction to a nonzero map $L\to M$. This is an isomorphism, since
both modules are simple. Hence $\C_L$ has rank one.
Locality is preserved by subobjects and quotients, and $L$ is local,
so $\C_L^{\mathrm{loc}}$ also has rank one. This proves (i).

\smallskip\noindent
\emph{The exponent drops by two.}
Condensation preserves the Witt class
\cite[Lemma~7.3(b)]{shimizu2024commutative}.
Iterating (i) divides the dimension by $p^2$ at each step and reaches
$\Vect$ for even $r$ and dimension $p$ for odd $r$.
Lemma~\ref{lem:rank-one-alpha-p-subcategory}(i) identifies the latter
category with $\C_1$.

\smallskip\noindent
\emph{The dimension-$p$ category is completely anisotropic.}
An indecomposable commutative exact algebra $E$ in $\C_1$
is haploid, and $s:=\FPdim(E)\in\mathbb Z_{>0}$ satisfies
$\FPdim((\C_1)_E^{\mathrm{loc}})=p/s^2$
\cite[Lemmas~5.8 and~5.17]{shimizu2024commutative}.
This positive rational algebraic integer lies in $\mathbb Z_{>0}$.
Thus $s^2\mid p$, which forces $s=1$; the unit map is then an isomorphism, and $\C_1$ is completely anisotropic.
By \cite[Proposition~5.18]{ostrik2026non}, each Witt
class has a unique completely anisotropic representative, obtained
by taking local modules over a maximal indecomposable
commutative exact algebra.
For a semisimple category these modules are semisimple, since
exactness makes every module projective. Since $\C_1$ is
nonsemisimple, its class has no semisimple representative. In particular,
$[\C_1]\ne[\Vect]$.
\end{proof}

\subsection{Drinfeld centers}\label{subsec:rank-one-centers}

We now deduce from Theorem~\ref{thm:rank-one-witt-parity} which rank-one
modular tensor categories are Drinfeld centers.

\begin{corollary}\label{cor:rank-one-center-parity}
Let $\C$ be a rank-one modular tensor category over $\kk$.
There is a rank-one finite tensor category $\D$ such that
\[
\begin{array}{ll}
 \C\simeq\cZ(\D),\quad \FPdim(\D)=p^r,
   &\text{if }\FPdim(\C)=p^{2r},\\
 \C\boxtimes\C_1^{\mathrm{rev}}\simeq\cZ(\D),\quad
 \FPdim(\D)=p^{r+1},
   &\text{if }\FPdim(\C)=p^{2r+1}.
\end{array}
\]
In the odd case, $\C$ is the centralizer of the induced nondegenerate
embedding $\C_1^{\mathrm{rev}}\hookrightarrow\cZ(\D)$.
In particular, $\C$ is not a Drinfeld center when
$\FPdim(\C)$ is an odd power of $p$.
\end{corollary}
\begin{proof}
Theorem~\ref{thm:rank-one-witt-parity} and
\cite[Proposition~5.17(1),(2)]{ostrik2026non} give the braided equivalences.
In both cases $\cZ(\D)$ has rank one. The forgetful functor
$\cZ(\D)\to\D$ is exact and is dominant by
\cite[Corollary~7.13.11]{etingof2016tensor}; it sends the only simple
object to the unit. Every object in its image therefore has only the unit as a
composition factor. Every simple object of $\D$ is a subquotient of such an
image, so $\D$ has rank one.
The dimension assertions follow from
$\FPdim(\cZ(\D))=\FPdim(\D)^2$
\cite[Theorem~7.16.6]{etingof2016tensor}.
In the odd case, choose an equivalence
$F:\C\boxtimes\C_1^{\mathrm{rev}}\to\cZ(\D)$ and set
$\iota(Y)=F(\mathbf1\boxtimes Y)$ for $Y\in\C_1^{\mathrm{rev}}$; this
is the induced embedding $\iota:\C_1^{\mathrm{rev}}\hookrightarrow\cZ(\D)$.
Since $\C_1$ is nondegenerate, the centralizer of this marked embedding
is $F(\C\boxtimes\mathbf1)$. Proposition~\ref{prop:rank-one-spherical-ribbon}
supplies the ribbon structure on the center.
For the last assertion, suppose $\C\simeq\cZ(\D')$. The
argument above shows that $\D'$ has rank one, so
$\FPdim(\D')=p^k$ for some $k$ \cite[Theorem~6.2]{etingof2021finite},
and $\FPdim(\C)=\FPdim(\D')^2=p^{2k}$.
\end{proof}

\par\endgroup

\section{Classification using quadratic elements}
\label{sec:classification-quadratic-elements}

In this section $H$ is a finite-dimensional bicommutative Hopf algebra. By \S\ref{subsec:braided-from-comm-hopf}, the braided monoidal structures on
$\Rep(H)$ up to gauge equivalence form the abelian cohomology group
$H^3_{\mathrm{ab}}(H)$, and we identify this group with the group $Q(H)$ of
quadratic elements of $H$ (Definition~\ref{def:QH}). The model is the
Eilenberg--Mac~Lane theorem of \S\ref{sssec:quadratic-forms}: abelian
$3$-cocycles $(\omega,c)$ on a finite abelian group $\Gamma$ with values in
$\kk^\times$ are classified, up to coboundaries, by the quadratic form
$x\mapsto c(x,x)$. Its Hopf-algebraic version is the trace
$[(\phi,R)]\mapsto\mu(R)$, and the main result,
Theorem~\ref{thm:main-classification}, says that the trace is an
isomorphism $H^3_{\mathrm{ab}}(H)\cong Q(H)$. The key identity is
$R_{21}R=\tb_{\mu(R)}$ (Proposition~\ref{prop:kappa-well-defined}): the
double braiding is the polarization of the trace.

Injectivity (Proposition~\ref{prop:kappa-injective}) uses the
classification of triangular quasi-Hopf algebras with the Chevalley
property \cite[Theorem~3.1]{etingof2021finite}. For surjectivity, every
quadratic element $\tq$ of a local $H$ has the explicit preimage
$(1,R_{\tq})$, where $R_{\tq}=\sqrt{\tb_{\tq}}$ is a normalized square root
(Lemma~\ref{lem:local-quadratic-elements}). The connected--\'etale
splitting reduces the general case to a local factor and an \'etale factor
$\Fun(\Gamma,\kk)$, where the theorem is the classical one
(Lemma~\ref{lem:function-algebra-cohomology} and
Example~\ref{ex:QH-classical}). In characteristic $p>0$, the triangular
classification requires $p>2$, and the normalized square roots use that $2$ is
invertible; Remark~\ref{rem:char-two} shows that the assumption cannot be dropped.

The rest of the section applies Theorem~\ref{thm:main-classification}. In
\S\ref{subsec:braided-from-quadratic-elements} we attach to each
$\tq\in Q(H)$ a braided category $\C(H,\tq)$ and classify the braided
structures on $\Rep(H)$ up to equivalence. In
\S\ref{subsec:nondegeneracy-braided-equivalence} we show that $\C(H,\tq)$
is nondegenerate exactly when $\tq$ is
(Proposition~\ref{prop:muger-center-bq},
Corollary~\ref{cor:nondeg-quadratic-classification}); this is what
Sections~\ref{sec:witt-group-scheme-examples}
and~\ref{sec:prime-small-classification} use. Finally,
\S\ref{subsec:local-semisimplification} computes the trace
semisimplification.

\subsection{Quadratic elements}\label{subsec:quadratic-elements}

We first define quadratic elements, the target of the trace map; for
$H=\Fun(\Gamma,\kk)$ they are the quadratic forms on $\Gamma$
(Example~\ref{ex:QH-classical}). Write $\mu:H\otimes H\to H$ for multiplication. For $\tq\in H^\times$,
its \emph{polarization} is
$\tb_{\tq}:=\Delta(\tq)(\tq^{-1}\otimes\tq^{-1})\in(H\otimes H)^\times$.

\begin{definition}[Quadratic elements]\label{def:QH}
A unit $\tq\in H^\times$ is called a \emph{quadratic element} if
$S(\tq)=\tq$ and $\tb_{\tq}\in\Cop(H,H)$. Let $Q(H)\subset H^\times$ be the set of quadratic elements.
\end{definition}

If $\tb_{\tq}$ is a Hopf copairing, its normalization
$(\varepsilon\otimes\id)(\tb_{\tq})=1$ gives $\varepsilon(\tq)=1$, since
$\varepsilon\otimes\id$ is an algebra map and $(\varepsilon\otimes\id)\Delta=\id$.
Since $H$ is commutative, $\mu$ and $\id\otimes S$ are algebra maps and
$S^2=\id$; so the inverse formula \eqref{eq:copairing-inverse} and the
antipode axiom $\mu(\id\otimes S)\Delta(\tq)=\varepsilon(\tq)1=1$ give
\[
 \mu(\tb_{\tq})^{-1}
 =\mu\bigl((\id\otimes S)\tb_{\tq}\bigr)
 =\mu\bigl((\id\otimes S)\Delta(\tq)\bigr)\,\tq^{-1}S(\tq)^{-1}
 =\tq^{-1}S(\tq)^{-1}.
\]
Consequently,
\begin{equation}\label{eq:polar-diagonal}
 \mu(\tb_{\tq})=\tq S(\tq),\qquad
 \mu(\tb_{\tq})=\tq^2\quad\text{if }\tq\in Q(H).
\end{equation}
Since $\varepsilon(\tq)=1$ and $\rad H=\ker\varepsilon$ when $H$ is local,
every quadratic element of a local $H$ lies in $1+\rad H$.

The set $Q(H)$ is a subgroup of $H^\times$: since $H$ and $H\otimes H$ are
commutative, $S$ is an algebra map, $\tq\mapsto\tb_{\tq}$ is a group
homomorphism $H^\times\to(H\otimes H)^\times$, and $\Cop(H,H)$ is a group
(\S\ref{sssec:hopf-copairing}). Hopf maps preserve copairings and
quadratic elements: if $f:H\to K$ and $g:H'\to K'$ are Hopf maps, then
$(f\otimes g)(\Cop(H,H'))\subseteq\Cop(K,K')$, because $f\otimes f\otimes g$
and $f\otimes g\otimes g$ are algebra maps commuting with the coproducts and
counits; and $f(Q(H))\subseteq Q(K)$, because $S_Kf=fS_H$ and
$\tb_{f(\tq)}=(f\otimes f)(\tb_{\tq})$. In particular $f$ restricts to a group
homomorphism $Q(H)\to Q(K)$.

\begin{example}\label{ex:QH-classical}
Let $H=\Fun(\Gamma,\kk)$ for a finite abelian group $\Gamma$. Units of $H$
are functions $\Gamma\to\kk^\times$, the condition $S(\tq)=\tq$ means
$\tq(x^{-1})=\tq(x)$, and
\[
 \tb_{\tq}(x,y)=\tq(xy)\,\tq(x)^{-1}\tq(y)^{-1}
\]
is the polarization of \S\ref{sssec:quadratic-forms}. The copairing
identities hold if and only if it is a bicharacter. Hence
$Q(\Fun(\Gamma,\kk))=Q(\Gamma,\kk^\times)$ as groups.
\end{example}

\subsection{The trace map}

In this subsection we define the \emph{trace}
\[
 \kappa:H^3_{\mathrm{ab}}(H)\to Q(H),\qquad \kappa([(\phi,R)]):=\mu(R).
\]
It depends only on $R$. For $H=\Fun(\Gamma,\kk)$, the multiplication
$\mu$ restricts functions on $\Gamma\times\Gamma$ to the diagonal, so
$\kappa$ is the classical trace $(\omega,c)\mapsto c(x,x)$ of
\S\ref{sssec:quadratic-forms}. The key identity is
$R_{21}R=\tb_{\mu(R)}$ (Proposition~\ref{prop:kappa-well-defined}(b)):
the double braiding is the polarization of the trace. It is proved by
evaluating cocycles at algebra maps $H\to A$ into commutative algebras,
which turns them into abelian $3$-cocycles on the group
$\Hom_{\mathrm{alg}}(H,A)$, and applying the polar identity there
(Lemma~\ref{lem:scalar-cocycle} and Appendix~\ref{app:trace-verification}).
 
\begin{proposition}\label{prop:kappa-well-defined}
Let $(\phi,R)\in Z^3_{\mathrm{ab}}(H)$ and put $\tq:=\mu(R)$.
\begin{enumerate}[(a)]
\item \emph{(Gauge invariance)} $\mu(R^J)=\mu(R)$ for every pseudotwist $J$;
equivalently, $\mu(R)$ depends only on the class $[(\phi,R)]\in H^3_{\mathrm{ab}}(H)$.
\item \emph{(Polar identity)} $\tq$ is invertible, $\tb_{\tq}\in\Cop(H,H)$, and
\begin{equation}\label{eq:double-braiding-trace}
 R_{21}R=\tb_{\tq}.
\end{equation}
\item $\tq\in Q(H)$, and
\[
 \kappa:H^3_{\mathrm{ab}}(H)\to Q(H),\qquad [(\phi,R)]\mapsto\mu(R),
\]
is a well-defined group homomorphism.
\item \emph{(Naturality)} A Hopf map $f:H\to H'$ of finite-dimensional
bicommutative Hopf algebras induces a group homomorphism
\[
 f_*:H^3_{\mathrm{ab}}(H)\to H^3_{\mathrm{ab}}(H'),\qquad
 [(\phi,R)]\mapsto[(f^{\otimes3}(\phi),f^{\otimes2}(R))],
\]
and $\kappa_{H'}\circ f_*=f\circ\kappa_H$, where $f:Q(H)\to Q(H')$ is the
restriction of \S\ref{subsec:quadratic-elements}.
\end{enumerate}
\end{proposition}
No assumption on the characteristic of $\kk$ is needed here.

The proof is given in Appendix~\ref{app:trace-verification}, using
Lemma~\ref{lem:scalar-cocycle}.
Every Hopf copairing $R\in\Cop(H,H)$ gives a cocycle
$(1,R)\in Z^3_{\mathrm{ab}}(H)$: with $\phi=1$ the pentagon and its
normalization hold trivially, the hexagons \eqref{eq:quasi-triangular-1}
and \eqref{eq:quasi-triangular-2} reduce to the copairing identities
\eqref{eq:cross-bichar-1} and \eqref{eq:cross-bichar-2}, and $R$ is
invertible by \eqref{eq:copairing-inverse}. Its trace is $\mu(R)$. These
cocycles are used in Lemma~\ref{lem:local-quadratic-elements} and
Proposition~\ref{prop:kappa-tensor-surj}.

\begin{theorem}\label{thm:main-classification}
Let $\kk$ be an algebraically closed field of characteristic different from
two, and let $H$ be a finite-dimensional bicommutative Hopf algebra over
$\kk$. Then the trace map of Proposition~\ref{prop:kappa-well-defined}(c),
\[
 \kappa:H^3_{\mathrm{ab}}(H)\longrightarrow Q(H),\qquad
 [(\phi,R)]\longmapsto\mu(R),
\]
is an isomorphism of abelian groups.
\end{theorem}
This is Theorem~\ref{thm:intro-main-classification} of the introduction; the
proof is given at the end of the next subsection.

\subsection{Proof of the trace isomorphism}

\begin{proposition}\label{prop:kappa-injective}
The group homomorphism $\kappa:H^3_{\mathrm{ab}}(H)\to Q(H)$ is injective.
\end{proposition}

\begin{proof}
If $\operatorname{char}\kk=0$, Cartier's theorem gives $H\simeq\Fun(\Gamma,\kk)$
for a finite abelian group $\Gamma$ (\S\ref{subsec:affine-group-schemes}),
and Lemma~\ref{lem:function-algebra-cohomology} together with
Example~\ref{ex:QH-classical} identifies $\kappa$ with the Eilenberg--Mac~Lane
isomorphism of \S\ref{sssec:quadratic-forms}; in particular $\kappa$ is
injective. So assume $\operatorname{char}\kk=p>2$.

Let $\kappa([(\phi,R)])=1$, that is, $\mu(R)=1$. Then $\tb_{\mu(R)}=1$, so
Proposition~\ref{prop:kappa-well-defined}(b) gives $R_{21}R=1$. By
Lemma~\ref{lem:triangular-bicommutative}, $[(\phi,R)]=[(1,R_u)]$ for a
grouplike $u$ with $u^2=1$, where
$R_u=\tfrac12(1\otimes1+1\otimes u+u\otimes1-u\otimes u)$. Since $u^2=1$,
$\mu(R_u)=u$; by gauge invariance of the trace,
$u=\kappa([(1,R_u)])=\kappa([(\phi,R)])=1$. Hence $R_u=1\otimes1$ and the
class $[(\phi,R)]$ is trivial.
\end{proof}

\paragraph{Surjectivity.}
For local $H$, Lemma~\ref{lem:local-quadratic-elements} inverts the trace by
normalized square roots. Proposition~\ref{prop:kappa-tensor-surj} then treats
tensor products, and the connected--\'etale splitting reduces the general case
to these two.

\begin{lemma}[Local quadratic elements]\label{lem:local-quadratic-elements}
Suppose that $H$ is local. Write
$\Cop^{\mathrm{sym}}(H):=\{R\in\Cop(H,H):R_{21}=R\}$ for the group of
symmetric Hopf copairings on $H$, and for $\tq\in Q(H)$ let
$R_{\tq}:=\sqrt{\tb_{\tq}}$ be the normalized square root of
Lemma~\ref{lem:square-root}. Then
\[
 Q(H)\longrightarrow\Cop^{\mathrm{sym}}(H),\ \tq\longmapsto R_{\tq},
 \qquad\text{and}\qquad
 \Cop^{\mathrm{sym}}(H)\longrightarrow Q(H),\ R\longmapsto\mu(R),
\]
are mutually inverse isomorphisms of abelian groups, equivariant for
$\Aut_{\mathrm{Hopf}}(H)$. Consequently the polarization
$\tq\mapsto\tb_{\tq}=R_{\tq}^2$ is an equivariant group isomorphism
$Q(H)\to\Cop^{\mathrm{sym}}(H)$ as well.
\end{lemma}
\begin{proof}
Write $\fm=\ker\varepsilon$ for the maximal ideal of $H$. Every Hopf
copairing lies in $1+\rad(H\otimes H)$ by its counit normalization, and
$Q(H)\subset1+\fm$ (\S\ref{subsec:quadratic-elements}), so normalized square roots of such
elements exist and are unique by Lemma~\ref{lem:square-root}. Products and
inverses of symmetric copairings are symmetric, so $\Cop^{\mathrm{sym}}(H)$
is a subgroup of the abelian group $\Cop(H,H)$.

Let $R\in\Cop^{\mathrm{sym}}(H)$. Then $(1,R)\in Z^3_{\mathrm{ab}}(H)$, and
Proposition~\ref{prop:kappa-well-defined}(b),(c) give $\mu(R)\in Q(H)$ and
$\tb_{\mu(R)}=R_{21}R=R^2$. Since $R\in1+\rad(H\otimes H)$, uniqueness of
normalized square roots gives $R_{\mu(R)}=R$.

Conversely, let $\tq\in Q(H)$. The copairing $\tb_{\tq}$ is symmetric
because $H$ is cocommutative, so $R_{\tq}$ is a symmetric Hopf copairing by
Lemma~\ref{lem:square-root}, and as before $\tb_{\mu(R_{\tq})}=R_{\tq}^2=\tb_{\tq}$.
Applying $\mu$ and \eqref{eq:polar-diagonal} to both sides gives
$\mu(R_{\tq})^2=\tq^2$. Both $\mu(R_{\tq})$ and $\tq$ lie in $1+\fm$, since
$\varepsilon\circ\mu=\varepsilon\otimes\varepsilon$ and $R_{\tq}$ is
normalized; uniqueness of normalized square roots in $H$ gives
$\mu(R_{\tq})=\tq$.

Thus $\mu$ and $\tq\mapsto R_{\tq}$ are mutually inverse bijections. The map
$\mu$ is a group homomorphism, and $\mu\circ\gamma^{\otimes2}=\gamma\circ\mu$
for every $\gamma\in\Aut_{\mathrm{Hopf}}(H)$; hence both maps are
equivariant group isomorphisms. Finally, squaring is an automorphism of the
abelian group $\Cop^{\mathrm{sym}}(H)$: it is injective by uniqueness of
normalized square roots and surjective by Lemma~\ref{lem:square-root}. Since
$\tb_{\tq}=R_{\tq}^2$, the last assertion follows.
\end{proof}

In particular $\kappa_H([(1,R_{\tq})])=\tq$, so $\kappa_H$ is surjective for
local $H$. For local $H$ the whole theorem also follows from
\S\ref{subsec:local-monodromy}: for $(\phi,R)\in Z^3_{\mathrm{ab}}(H)$
put $R_0:=\sqrt{R_{21}R}$. Proposition~\ref{prop:local-monodromy-classification}
gives $[(\phi,R)]=[(1,R_0)]$, so by gauge invariance
$\kappa_H([(\phi,R)])=\mu(R_0)$, and $\kappa_H$ is the composite of the two
isomorphisms
\[
 H^3_{\mathrm{ab}}(H)\xrightarrow{\ [(\phi,R)]\mapsto R_0\ }
 \Cop^{\mathrm{sym}}(H)
 \xrightarrow{\ R_0\mapsto\mu(R_0)\ }Q(H)
\]
of Proposition~\ref{prop:local-monodromy-classification} and
Lemma~\ref{lem:local-quadratic-elements}.

\begin{proposition}\label{prop:kappa-tensor-surj}
Let $H,H'$ be finite-dimensional bicommutative Hopf algebras. If $\kappa_H$ and $\kappa_{H'}$ are surjective, then
\[
\kappa_{H\otimes H'}:H^3_{\mathrm{ab}}(H\otimes H')\to
Q(H\otimes H')
\]
is surjective.
\end{proposition}

\begin{proof}
Put $K=H\otimes H'$ and let
$\pi_1=\id_H\otimes\varepsilon_{H'}:K\to H$ and
$\pi_2=\varepsilon_H\otimes\id_{H'}:K\to H'$; these are Hopf maps. Given
$\tu\in Q(K)$, set $\tq=\pi_1(\tu)\in Q(H)$ and $\tq'=\pi_2(\tu)\in Q(H')$
(\S\ref{subsec:quadratic-elements}), and define
\[
 \tc=(\pi_1\otimes\pi_2)(\tb_{\tu})\in H\otimes H',
 \qquad \tb_{\tu}=\Delta_K(\tu)(\tu^{-1}\otimes\tu^{-1}).
\]
Since $\pi_1\otimes\pi_2$ is an algebra map commuting with the coproducts and
counits, applying it to the copairing identities of $\tb_{\tu}$ shows
$\tc\in\Cop(H,H')$. The coproduct of $K$ is
$\Delta_K(h\otimes h')=(h_{(1)}\otimes h'_{(1)})\otimes(h_{(2)}\otimes h'_{(2)})$,
so under the standard identification $H\otimes H'=K$ one has
$(\pi_1\otimes\pi_2)\Delta_K=\id_K$. Therefore
\[
 \tc=\tu\,(\tq^{-1}\otimes(\tq')^{-1}),
 \qquad \tu=\tc\,(\tq\otimes\tq').
\]

Choose classes $\xi\in H^3_{\mathrm{ab}}(H)$ and
$\xi'\in H^3_{\mathrm{ab}}(H')$ with traces $\tq$ and $\tq'$, and let
$\iota:H\to K$, $h\mapsto h\otimes1$, and $\iota':H'\to K$,
$h'\mapsto1\otimes h'$, be the inclusions, again Hopf maps. As above,
$C=(\iota\otimes\iota')(\tc)$ is a Hopf copairing on $K$, so $(1,C)$ is a
cocycle, with trace $\mu_K(C)=\sum(\tc^1\otimes1)(1\otimes\tc^2)=\tc$. By
Proposition~\ref{prop:kappa-well-defined}(c),(d),
$\kappa_K(\iota_*\xi)=\iota(\tq)=\tq\otimes1$ and
$\kappa_K(\iota'_*\xi')=1\otimes\tq'$, hence
\[
 \kappa_K\bigl(\iota_*\xi\cdot\iota'_*\xi'\cdot[(1,C)]\bigr)
 =(\tq\otimes1)(1\otimes\tq')\,\tc=\tu.
\]
This proves surjectivity.
\end{proof}

\begin{proof}[Proof of Theorem~\ref{thm:main-classification}]
By Proposition~\ref{prop:kappa-well-defined}, $\kappa$ is a well-defined
group homomorphism, and by Proposition~\ref{prop:kappa-injective} it is
injective. It remains to prove surjectivity.

Let $\cG=\Spec H$. Since $\kk$ is algebraically closed, the
connected--\'etale splitting of \S\ref{subsec:affine-group-schemes}
gives a Hopf isomorphism $f:H_{\mathrm{loc}}\otimes H_{\mathrm{et}}\to H$,
with $H_{\mathrm{loc}}=\cO(\cG^0)$ local and
$H_{\mathrm{et}}\simeq\Fun(\Gamma,\kk)$ for a finite abelian group $\Gamma$
\cite[\S6.8]{waterhouse1979affine}, \cite[Proposition~11.3]{milne2017algebraic}.
By Proposition~\ref{prop:kappa-well-defined}(d),
$\kappa_H\circ f_*=f\circ\kappa_{H_{\mathrm{loc}}\otimes H_{\mathrm{et}}}$,
and $f:Q(H_{\mathrm{loc}}\otimes H_{\mathrm{et}})\to Q(H)$ is a bijection; so
it suffices to show that $\kappa_{H_{\mathrm{loc}}\otimes H_{\mathrm{et}}}$ is
surjective, and by Proposition~\ref{prop:kappa-tensor-surj} it suffices to
treat the two factors. For the \'etale factor,
Lemma~\ref{lem:function-algebra-cohomology} and Example~\ref{ex:QH-classical}
identify $\kappa_{H_{\mathrm{et}}}$ with the trace map
$H^3_{\mathrm{ab}}(\Gamma,\kk^\times)\to Q(\Gamma,\kk^\times)$, which is the
Eilenberg--Mac~Lane isomorphism of \S\ref{sssec:quadratic-forms}
(valid for every finite abelian group $\Gamma$, also when $p$ divides
$|\Gamma|$). For the local factor, Lemma~\ref{lem:local-quadratic-elements}
gives $\kappa_{H_{\mathrm{loc}}}([(1,R_{\tq})])=\tq$ for every
$\tq\in Q(H_{\mathrm{loc}})$. Hence $\kappa$ is surjective, and so an
isomorphism. (In characteristic zero, $H_{\mathrm{loc}}=\kk$ by Cartier's
theorem, and the same argument applies.)
\end{proof}

\begin{remark}[Failure in characteristic two]\label{rem:char-two}
The assumption $\operatorname{char}\kk\neq 2$ in
Theorem~\ref{thm:main-classification} is essential: in characteristic
two, $\kappa$ is neither injective nor surjective already for
$H=\cO(\alpha_2)=\kk[x]/(x^2)$, with $x$ primitive and $S(x)=x$.

For every $a\in\kk$, the element $R_a=1+a\,x\otimes x$ is a Hopf
copairing; for instance,
\[
(\Delta\otimes\id)(R_a)
 =1+a\,x\otimes1\otimes x+a\,1\otimes x\otimes x
 =(R_a)_{13}(R_a)_{23},
\]
since $x^2=0$. Thus $(1,R_a)$ is an abelian $3$-cocycle. Every
pseudotwist has the form $J=1+c\,x\otimes x$, so $J_{21}=J$ and
$R^J=J_{21}J^{-1}R=R$. Hence $(1,R_1)$ is not gauge equivalent to
$(1,1)$, although $\mu(R_1)=1+x^2=1$; so $\kappa$ is not injective.

Every normalized invertible $R\in H\otimes H$ has the form
$1+a\,x\otimes x$, so $\mu(R)=1$ for every cocycle $(\phi,R)$. On the
other hand, $\tq=1+x$ satisfies $\tq^{-1}=S(\tq)=\tq$ and
$\tb_{\tq}=1+x\otimes x=R_1$, so $\tq\in Q(H)$ is not in the image of
$\kappa$.

This does not contradict the classical Eilenberg--Mac Lane theorem
\cite{eilenberg1953groups} (see \S\ref{sssec:quadratic-forms} and
\cite[Lemma~2.3]{galindo2025eilenberg}), which concerns
$H=\Fun(\Gamma,\kk)$ (Lemma~\ref{lem:function-algebra-cohomology}),
whereas $\alpha_2$ is infinitesimal.
\end{remark}

\subsection{Braided structures from quadratic elements}\label{subsec:braided-from-quadratic-elements}

We now restate the classification of braided structures on $\Rep(H)$ in
terms of quadratic elements, and describe the ribbon structures of the
resulting categories.

\begin{definition}\label{def:CHq}
For $\tq\in Q(H)$, let $\C(H,\tq):=\Rep(H,\phi,R)$, where $(\phi,R)\in Z^3_{\mathrm{ab}}(H)$ is any
abelian $3$-cocycle with $\kappa([(\phi,R)])=\tq$. By Theorem~\ref{thm:main-classification} and
Proposition~\ref{prop:BrMon-H3ab}(i), $\C(H,\tq)$ is well defined up to gauge equivalence.
\end{definition}

\begin{corollary}\label{cor:quadratic-classification}
The braided monoidal structures on the fixed tensor data of $\Rep(H)$
are classified as follows.

\begin{enumerate}[(a)]

\item Up to gauge equivalence, their classes are in bijection with $Q(H)$.
\item Up to arbitrary $\kk$-linear braided tensor equivalence, their
classes are in bijection with
\[
 \Aut_{\mathrm{Hopf}}(H)\backslash Q(H).
\]
\item For a structure $(\phi,R)$ with $\tq=\mu(R)$, the group of
$\kk$-linear braided tensor autoequivalences of $\Rep(H,\phi,R)$, up to
monoidal natural isomorphism, is isomorphic to
\[
 O(H,\tq):=\{\gamma\in\Aut_{\mathrm{Hopf}}(H):\gamma(\tq)=\tq\}.
\]
\end{enumerate}
\end{corollary}

\begin{proof}
(a) is Proposition~\ref{prop:BrMon-H3ab}(i) composed with the bijection $\kappa$ of
Theorem~\ref{thm:main-classification}. For (b), Proposition~\ref{prop:BrMon-H3ab}(ii) identifies the
classes up to arbitrary $\kk$-linear braided tensor equivalence with the orbit set
$\Aut_{\mathrm{Hopf}}(H)\backslash H^3_{\mathrm{ab}}(H)$. By
Proposition~\ref{prop:kappa-well-defined}(d) applied to $\gamma\in\Aut_{\mathrm{Hopf}}(H)$,
$\kappa(\gamma\cdot x)=\gamma(\kappa(x))$, so $\kappa$ induces a bijection
$\Aut_{\mathrm{Hopf}}(H)\backslash H^3_{\mathrm{ab}}(H)\to\Aut_{\mathrm{Hopf}}(H)\backslash Q(H)$.
For (c), put $x=[(\phi,R)]$. By Proposition~\ref{prop:BrMon-H3ab}(iii), the group is isomorphic to
the stabilizer of $x$ in $\Aut_{\mathrm{Hopf}}(H)$. Since $\kappa$ is injective and
$\kappa(\gamma\cdot x)=\gamma(\kappa(x))=\gamma(\tq)$, we have $\gamma\cdot x=x$ if and only if
$\gamma(\tq)=\tq$.
\end{proof}

\begin{corollary}\label{cor:local-symmetric-rmatrices}
If $H$ is local, then $\kappa^{-1}(\tq)=[(1,R_{\tq})]$ for every $\tq\in Q(H)$, with
$R_{\tq}=\sqrt{\tb_{\tq}}$ as in Lemma~\ref{lem:local-quadratic-elements}. Thus every
$(\phi,R)\in Z^3_{\mathrm{ab}}(H)$ with trace $\tq$ is gauge equivalent to $(1,R_{\tq})$, and
$\C(H,\tq)=\Rep(H,1,R_{\tq})$ up to gauge equivalence.
\end{corollary}

\begin{proof}
Since $R_{\tq}$ is a Hopf copairing, $(1,R_{\tq})$ is an abelian $3$-cocycle, with trace
$\mu(R_{\tq})=\tq$ by Lemma~\ref{lem:local-quadratic-elements}; as $\kappa$ is injective,
$\kappa^{-1}(\tq)=[(1,R_{\tq})]$. The second sentence follows from Definition~\ref{def:CHq}.
\end{proof}

\begin{remark}[Relation to prior work]\label{rem:prior-hopf-classifications}
\begin{sloppypar}
After finite duality, Hopf copairings on $H$ become scalar-valued
bicharacters on the cocommutative Hopf algebra $H^*$. When $H$ is local,
$H^*$ is connected as a coalgebra. In positive characteristic,
Bahturin--Kochetov--Montgomery give explicit descriptions for
restricted enveloping algebras and the divided-power algebras $D(N)$ of
their equation~(8) \cite[Theorems~3.4 and~3.9]{bahturin2002polycharacters}.
With scalar coefficients, these descriptions apply to Frobenius kernels
of $\mathbb G_a^d$, in particular $\alpha_p^d$; their explicit formulas do not cover the 
Frobenius kernels $W_n^n$, $n\ge2$, of Witt vectors considered in \S\ref{subsec:witt-hopf-algebras}. For the group algebra of a finite abelian $p$-group, which is local in characteristic $p$, Guillot shows that the only $R$-matrix is $1\otimes1$ \cite[Proposition~6.1]{guillot2015sweedler}.
Gelaki classifies twists and module categories for finite group schemes
\cite[Corollaries~6.3 and~6.9 and Propositions~6.8 and~6.10]{gelaki2015module}.
Etingof--Gelaki classify associators on $\kk G:=\cO(G)^*$, for a finite commutative group
scheme $G$, up to pseudotwists by $H^3(G^D,\mathbb G_m)$
\cite[Lemma~5.13]{etingof2021finite}, computed by truncated
exponentials when $\cO(G)$ is a restricted enveloping algebra
\cite[Theorem~5.4]{etingof2021finite}; in particular, up to pseudotwists
and Hopf automorphisms, $\kk\alpha_p$ carries exactly one nontrivial associator
\cite[Theorem~5.17]{etingof2021finite}.
None of these results treats braidings and associators together, that is,
abelian $3$-cocycles modulo pseudotwists, which is what the trace theorem classifies.
\end{sloppypar}
\end{remark}

The quadratic element also determines the ribbon structures. For $(H,\phi,R)$, a \emph{ribbon
element} is a central invertible element $\tv\in H$ with
\[
  \Delta(\tv)=(\tv\otimes\tv)R_{21}R,\qquad S(\tv)=\tv
\]
\cite[\S2.3]{sommerhauser2010notion}. Such a $\tv$ defines a natural automorphism $\theta$ of
$\id_{\Rep(H)}$ by $\theta_V(x)=\tv\cdot x$. The double braiding $c_{W,V}c_{V,W}$ is the action of
$R_{21}R$ on $V\otimes W$, so the coproduct identity is the balancing condition
\[
  \theta_{V\otimes W}=c_{W,V}c_{V,W}(\theta_V\otimes\theta_W),
\]
and $S(\tv)=\tv$ is compatibility with duals, $\theta_{V^*}=(\theta_V)^*$. By
\cite[Proposition~13.20 and Definition~13.21]{bulacu2019quasi}, $\tv\mapsto\theta$ is a bijection from
ribbon elements to ribbon structures on $\Rep(H,\phi,R)$. Applying $\varepsilon\otimes\varepsilon$ to the
coproduct identity and using the normalization of $R$ gives $\varepsilon(\tv)=1$.

\begin{lemma}\label{lem:ribbon-elements}
Ribbon elements of $(H,\phi,R)$ are in bijection with grouplike elements $g\in G(H)$ satisfying $g^2=1$, via $g\mapsto \tq g$, where $\tq=\kappa([(\phi,R)])$.
\end{lemma}

\begin{proof}
By Proposition~\ref{prop:kappa-well-defined}(b),(c), $\tq=\mu(R)$ is invertible with $S(\tq)=\tq$ and
$R_{21}R=\tb_{\tq}=\Delta(\tq)(\tq^{-1}\otimes\tq^{-1})$, that is,
$\Delta(\tq)=(\tq\otimes\tq)R_{21}R$; and $\tq$ is central, as $H$ is commutative. Hence $\tq$ is a
ribbon element. If $g\in G(H)$ satisfies $g^2=1$, then $\tq g$ is central and invertible, and
\[
 \Delta(\tq g)=(\tq\otimes\tq)R_{21}R\,(g\otimes g)=(\tq g\otimes\tq g)R_{21}R,\qquad
 S(\tq g)=\tq g^{-1}=\tq g,
\]
so $\tq g$ is a ribbon element. Conversely, let $\tv$ be a ribbon element and put
$g:=\tv\tq^{-1}$. Since $H\otimes H$ is commutative,
\[
 \Delta(g)=\Delta(\tv)\Delta(\tq)^{-1}
 =(\tv\otimes\tv)R_{21}R\,(R_{21}R)^{-1}(\tq^{-1}\otimes\tq^{-1})
 =g\otimes g,
\]
and $g$ is invertible, in particular nonzero, so $g$ is grouplike. Since $S(\tv)=\tv$ and $S(\tq)=\tq$,
$S(g)=g$; as $S(g)=g^{-1}$ for a grouplike, $g^2=1$. The two constructions are inverse to each
other, which gives the bijection.
\end{proof}

Thus every involutive grouplike $g\in G(H)$ gives a ribbon finite tensor category $(\C(H,\tq),\tv_g)$, with $\tv_g=\tq g$. If $H$ is local, then Lemma~\ref{lem:grouplike-sfixed} shows that $H$ has no nontrivial involutive grouplike elements. Hence the ribbon structure on $\C(H,\tq)$ is unique.

This family is a group-scheme-theoretic analogue (without semisimplicity) of the family of pre-modular categories $\C(G,q,\chi)$ studied in \cite[\S2.11.6]{drinfeld2010braided}.

\subsection{Nondegeneracy and braided equivalence}\label{subsec:nondegeneracy-braided-equivalence}

We now show that $\C(H,\tq)$ is nondegenerate exactly when $\tq$ is
nondegenerate in the sense of Definition~\ref{def:nondeg-q}
(Proposition~\ref{prop:muger-center-bq}), and restate the classification
for nondegenerate structures.

Let $\tq\in Q(H)$. By Definition~\ref{def:QH} its polarization
$\tb_{\tq}=\Delta(\tq)(\tq^{-1}\otimes\tq^{-1})$ is a Hopf copairing, so, as in
\S\ref{sssec:hopf-copairing}, it defines a linear map
\[
 \rho_{\tq}:=\rho_{\tb_{\tq}}:H^*\to H,\qquad \rho_{\tq}(\lambda)=(\id\otimes\lambda)(\tb_{\tq}).
\]
Since $\tb_{\tq}$ is a Hopf copairing, $\rho_{\tq}$ is a coalgebra map and an algebra
anti-homomorphism; since $H^*$ is commutative, it is a Hopf algebra map. Because $\tb_{\tq}$ is
symmetric, $\rho_{\tq}=\rho_{(\tb_{\tq})_{21}}$, so it does not matter on which tensor leg
$\lambda$ is evaluated.

Geometrically, let $\cG=\Spec H$ and let $\cG^D$ be its Cartier dual, so that $\cO(\cG^D)=H^*$.
Then $\rho_{\tq}$ is the comorphism of a homomorphism of finite commutative group schemes
$\beta_{\tq}:\cG\to\cG^D$, and $\rho_{\tq}$ is an isomorphism if and only if $\beta_{\tq}$ is.
The kernel of $\beta_{\tq}$ is a closed subgroup scheme of $\cG$ with coordinate ring
\[
 \cO(\ker\beta_{\tq})=H\otimes_{H^*}\kk=H\big/H\,\rho_{\tq}\bigl((H^*)^+\bigr),\qquad
 (H^*)^+:=\ker\varepsilon_{H^*}=\{\lambda\in H^*:\lambda(1_H)=0\}
\]
\cite[\S2.1]{waterhouse1979affine}. In particular $H\rho_{\tq}((H^*)^+)$ is a Hopf ideal of $H$.

\begin{definition}\label{def:nondeg-q}
A Hopf copairing $\scR\in\Cop(H,H')$ between finite-dimensional Hopf algebras is
\emph{nondegenerate} if $\rho_{\scR}:(H')^*\to H$ is an isomorphism. A quadratic element
$\tq\in Q(H)$ is \emph{nondegenerate} if its polarization $\tb_{\tq}$ is nondegenerate, that is, if
$\rho_{\tq}:H^*\to H$ is an isomorphism. We write $Q_{\mathrm{nd}}(H)\subset Q(H)$ for the set of
nondegenerate quadratic elements.
\end{definition}
For $\tq\in Q(H)$, nondegeneracy of $\tq$ is the factorizability condition of \S\ref{sssec:nondegeneracy}, since
$R_{21}R=\tb_{\tq}$ for every $(\phi,R)$ with trace $\tq$ (Proposition~\ref{prop:kappa-well-defined}(b)).

\begin{lemma}\label{lem:square-nondeg}
Let $H,H'$ be finite-dimensional bicommutative Hopf algebras, with $H$
local, and let $\scR\in\Cop(H,H')$. Then
\[
 \rho_{\scR^2}=(\mu_H\Delta_H)\circ\rho_{\scR},
\]
and $\mu_H\Delta_H$ is bijective. In particular, $\scR$ is nondegenerate
if and only if $\scR^2$ is nondegenerate.
\end{lemma}

\begin{proof}
Write $\scR=\sum_i r_i\otimes s_i$, so that $\scR^2=\sum_{i,j}r_ir_j\otimes s_is_j$. Since the coproduct
of $(H')^*$ is dual to the product of $H'$, for $f\in(H')^*$ we get
\[
 \rho_{\scR^2}(f)=\sum_{i,j}r_ir_j\,f(s_is_j)=\rho_{\scR}(f_{(1)})\,\rho_{\scR}(f_{(2)}),
\]
and the right-hand side is $\mu_H\Delta_H(\rho_{\scR}(f))$ because $\rho_{\scR}$ is a coalgebra map
(\S\ref{sssec:hopf-copairing}). This is the formula.

For the bijectivity, note first that $\mu_H\Delta_H$ is an algebra endomorphism of $H$, as $H$ is
commutative, and that it preserves $\fm:=\ker\varepsilon_H=\rad H$, as $\varepsilon\mu\Delta=\varepsilon$.
For $h\in\fm$ the counit axioms give $\Delta(h)\in h\otimes1+1\otimes h+\fm\otimes\fm$, hence
$\mu\Delta(h)\in 2h+\fm^2$. So $\mu\Delta$ induces multiplication by $2$ on $\fm/\fm^2$, and therefore
multiplication by $2^j$ on $\fm^j/\fm^{j+1}$, because $\operatorname{gr}_{\fm}H$ is generated in degree
one. As $2^j\neq0$ in $\kk$ and $\fm$ is nilpotent, $\mu_H\Delta_H$ is bijective. The last assertion
follows.
\end{proof}

Shimizu \cite[Theorem~1.1]{shimizu2019non} proved that a braided finite tensor category has trivial
M\"uger center if and only if it is factorizable, and if and only if the canonical Hopf pairing on its
coend is nondegenerate. The next proposition shows that for $\C(H,\tq)$ these conditions hold if and only
if $\tq$ is nondegenerate.

\begin{proposition}\label{prop:muger-center-bq}
Let $(\phi,R)\in Z^3_{\mathrm{ab}}(H)$ with $\kappa([(\phi,R)])=\tq$, and let
$\pi:H\to K:=\cO(\ker\beta_{\tq})=H/H\rho_{\tq}((H^*)^+)$ be the quotient map.
\begin{enumerate}[(a)]
\item An $H$-module is transparent in $\C(H,\tq)$ if and only if it is a $K$-module. Hence the
M\"uger center is
\[
 \cZ_2(\C(H,\tq))=\Rep\bigl(K,\pi^{\otimes3}(\phi),\pi^{\otimes2}(R)\bigr),
\]
a full braided tensor subcategory of $\C(H,\tq)$.
\item $\C(H,\tq)$ is nondegenerate if and only if $\tq$ is nondegenerate, that is, if and only if
$\rho_{\tq}:H^*\to H$ is an isomorphism.
\end{enumerate}
\end{proposition}

\begin{proof}
(a) By Proposition~\ref{prop:kappa-well-defined}(b), $c_{W,V}c_{V,W}$ is the action of
$R_{21}R=\tb_{\tq}$ on $V\otimes W$. Let $\rho_V:H\to\End(V)$ be the action on $V$. Since the regular
action of $H$ is faithful, $V$ is transparent if and only if
\begin{equation}\label{eq:Muger-proof-1}
 (\rho_V\otimes\id)(\tb_{\tq})=\id_V\otimes1\quad\text{in }\End(V)\otimes H:
\end{equation}
take $W=H$ for one direction and apply $\id\otimes\rho_W$ for the other. Contracting with
$\lambda\in H^*$ on the second leg, and using that $H^*$ separates the points of $H$,
\eqref{eq:Muger-proof-1} is equivalent to
\begin{equation}\label{eq:Muger-proof-2}
 \rho_V\bigl(\rho_{\tq}(\lambda)\bigr)=\lambda(1)\,\id_V\qquad\text{for all }\lambda\in H^*.
\end{equation}
Since $\rho_{\tq}(\varepsilon)=1$ by \eqref{eq:cross-bichar-3}, this holds if and only if
$\rho_{\tq}((H^*)^+)$ annihilates $V$, that is, if and only if $V$ is a $K$-module. As $H\rho_{\tq}((H^*)^+)$ is a
Hopf ideal, $\Rep(K)$ is a full subcategory of $\Rep(H)$ closed under tensor products and duals, on which
the associator and braiding act through $\pi^{\otimes3}(\phi)$ and $\pi^{\otimes2}(R)$, an abelian
$3$-cocycle on $K$ by Proposition~\ref{prop:kappa-well-defined}(d). This proves (a).

(b) Let $B:=\rho_{\tq}(H^*)$, a Hopf subalgebra of $H$, and $B^+:=\ker(\varepsilon|_B)$. Since
$\rho_{\tq}$ preserves counits, $\rho_{\tq}((H^*)^+)=B^+$, so $K=H/HB^+$ and $\dim K=\dim H/\dim B$ by
the Nichols--Zoeller theorem \cite[Theorem~7.79]{bulacu2019quasi}. By (a), $\C(H,\tq)$ is
nondegenerate if and only if every $K$-module is a direct sum of trivial modules; for the regular module
this means $x=x\cdot1=\varepsilon(x)1$ for all $x\in K$, that is, $K=\kk$, and conversely $K=\kk$ has
only trivial modules. Hence $\C(H,\tq)$ is nondegenerate if and only if $\dim B=\dim H$, that is, since
$\dim H^*=\dim H$, if and only if $\rho_{\tq}$ is bijective.
\end{proof}

\begin{corollary}\label{cor:nondeg-quadratic-classification}
\begin{enumerate}[(a)]
\item In Corollary~\ref{cor:quadratic-classification}, nondegenerate
structures correspond to $Q_{\mathrm{nd}}(H)$ and its Hopf-automorphism orbits.
\item If $H$ is local, the representatives are $(1,R_{\tq})$, and
$\tq\mapsto R_{\tq}$ identifies $Q_{\mathrm{nd}}(H)$ equivariantly with
nondegenerate symmetric Hopf copairings. Arbitrary braided equivalence
corresponds to Hopf-automorphism orbits of these copairings.
\end{enumerate}
\end{corollary}

\begin{proof}
(a) By Proposition~\ref{prop:muger-center-bq}(b), a structure with trace $\tq$ is nondegenerate if and
only if $\tq\in Q_{\mathrm{nd}}(H)$. Moreover $Q_{\mathrm{nd}}(H)$ is stable under $\Aut_{\mathrm{Hopf}}(H)$:
for $\gamma\in\Aut_{\mathrm{Hopf}}(H)$ we have $\tb_{\gamma(\tq)}=\gamma^{\otimes2}(\tb_{\tq})$, hence
$\rho_{\gamma(\tq)}=\gamma\circ\rho_{\tq}\circ\gamma^*$ with $\gamma^*(\lambda)=\lambda\circ\gamma$. So the
bijections of Corollary~\ref{cor:quadratic-classification} restrict to nondegenerate structures and
$Q_{\mathrm{nd}}(H)$.

(b) Let $H$ be local. By Corollary~\ref{cor:local-symmetric-rmatrices} the class with trace $\tq$ is
$[(1,R_{\tq})]$, and by Lemma~\ref{lem:local-quadratic-elements}, $\tq\mapsto R_{\tq}$ is an
$\Aut_{\mathrm{Hopf}}(H)$-equivariant bijection from $Q(H)$ onto the symmetric Hopf copairings, with
$R_{\tq}^2=\tb_{\tq}$. By Lemma~\ref{lem:square-nondeg}, $R_{\tq}$ is nondegenerate if and only if
$\tb_{\tq}$ is, that is, if and only if $\tq\in Q_{\mathrm{nd}}(H)$. The last assertion follows from (a)
by equivariance.
\end{proof}

\begin{remark}\label{rem:nondeg-classical}
When $H=\Fun(\Gamma,\kk)$ for a finite abelian group $\Gamma$, the condition that $\rho_{\tq}:H^*\to H$ is an isomorphism is exactly the usual condition that the homomorphism
\[
  \Gamma\longrightarrow \widehat{\Gamma},
  \qquad
  a\longmapsto\bigl(x\mapsto \tb_{\tq}(a,x)\bigr)
\]
is an isomorphism. Thus Definition~\ref{def:nondeg-q} recovers the standard nondegeneracy criterion for pointed braided categories attached to a quadratic form.
\end{remark}

\subsection{Trace semisimplification}
\label{subsec:local-semisimplification}

In this subsection we show that, for local $H$, the trace semisimplification does not see the braided
structure (Proposition~\ref{prop:local-braiding-semisimplification}).
Let $\D$ be a tensor category that is spherical in the sense of
\cite[Definition~4.7.14]{etingof2016tensor}, that is, pivotal with coinciding left and right traces \cite[Theorem~4.7.15]{etingof2016tensor}; we call such $\D$ \emph{trace spherical}. 
A morphism $f:X\to Y$ in $\D$ is \emph{negligible} if $\operatorname{Tr}(f\circ g)=0$ for every
$g:Y\to X$. Negligible morphisms form a tensor ideal $\mathcal N$, and $\D/\mathcal N$ is a semisimple
tensor category, braided if $\D$ is \cite[Sections~2.1 and~2.2]{etingof2018semisimplification}; we call it
the \emph{trace semisimplification} of $\D$. For a bicommutative Hopf algebra $H$ one has $S^2=\id$, so
the identity of the underlying vector spaces is a pivotal structure on $\Rep(H)$ whose left and right
traces are the ordinary linear trace; thus $\Rep(H)$, with any braiding, is trace spherical, and its
trace semisimplification is taken with respect to the ordinary trace unless said otherwise.

\begin{proposition}\label{prop:local-braiding-semisimplification}
Assume $\operatorname{char}\kk=p>2$. Let $H$ be a finite-dimensional
local bicommutative Hopf algebra and $(\phi,R)\in Z^3_{\mathrm{ab}}(H)$.
Equip $\Rep(H,\phi,R)$ with its unique ribbon structure. Then its trace
semisimplification is braided equivalent to that of $\C(H,1)$, the
category $\Rep(H)$ with the flip braiding. In particular, it is
symmetric and does not depend on $(\phi,R)$.
\end{proposition}

\begin{proof}
Put $\tq=\kappa([(\phi,R)])$. By Corollary~\ref{cor:local-symmetric-rmatrices}, $\Rep(H,\phi,R)$ is
braided equivalent to $\Rep(H,1,R_{\tq})$. Since ribbon structures are
unique (Proposition~\ref{prop:rank-one-spherical-ribbon}), this braided equivalence is a ribbon
equivalence; it therefore preserves the induced pivotal
structures, traces and negligible morphisms, and induces a braided equivalence of trace
semisimplifications. We may thus assume $\phi=1$ and $R=R_{\tq}$, a symmetric Hopf copairing with
$R^2=\tb_{\tq}$ and $\mu(R)=\tq$ (Lemma~\ref{lem:local-quadratic-elements}).

The pivotal structure induced by the ribbon structure is the identity map $X\to X^{**}$, which is
$H$-linear because $S^2=\id$; its left and right traces are the ordinary linear trace. Indeed, by
\cite[Lemma~5.2 and (5.3)]{shimizu2023ribbon}, the pivotal structure induced by a twist $\theta$ is
$u\circ\theta$, where $u$ is the Drinfeld isomorphism. For the quasitriangular Hopf algebra $(H,R)$,
$u$ is the action of the Drinfeld element \cite[Definition~12.2.9]{radford2011hopf}
$\mu\bigl((S\otimes\id)(R_{21})\bigr)=\mu(R^{-1})=\tq^{-1}$, by symmetry of $R$,
\eqref{eq:copairing-inverse} and commutativity of $H$; and $\theta$ is the action of the ribbon element $\tq$
(Lemma~\ref{lem:ribbon-elements}). Hence $u\circ\theta$ is the action of $\tq^{-1}\tq=1$.
Consequently $\mathcal N$ is the ideal of negligible morphisms for the ordinary trace and
depends only on the tensor category $\Rep(H)$. The same holds for $\C(H,1)$, where $R=1$ and $\tq=1$.

Applying $\varepsilon\otimes\varepsilon$ to $\tb_{\tq}=\Delta(\tq)(\tq^{-1}\otimes\tq^{-1})$ gives
$\varepsilon(\tq)^{-1}=1$, so $\tq-1\in\rad H$. For an $H$-module $X$, the endomorphism $\tq_X-\id_X$
is therefore nilpotent, and it commutes with every $a\in\End_H(X)$. Hence $(\tq_X-\id_X)a$ is nilpotent
and has trace zero, so $\tq_X-\id_X\in\mathcal N$. The same holds for
$\tq_X^{-1}-\id_X=-\tq_X^{-1}(\tq_X-\id_X)$.

Since $H\otimes H$ is commutative, the action $R_{X,Y}$ of $R$ on $X\otimes Y$ is an endomorphism in
$\Rep(H)$. As $\Delta(\tq)$ acts by $\tq_{X\otimes Y}$, the identity $R^2=\tb_{\tq}$ gives
\[
 R_{X,Y}^2-\id=(\tq_{X\otimes Y}-\id)(\tq_X^{-1}\otimes\tq_Y^{-1})
 +(\tq_X^{-1}-\id_X)\otimes\tq_Y^{-1}+\id_X\otimes(\tq_Y^{-1}-\id_Y),
\]
and each term lies in the tensor ideal $\mathcal N$. Normalization of $R$ and locality of $H\otimes H$
give $R\in1+\rad(H\otimes H)$, so $R_{X,Y}+\id$ is $2\,\id$ plus a nilpotent
endomorphism, hence invertible since $2\in\kk^\times$.
Therefore
\[
 R_{X,Y}-\id=(R_{X,Y}^2-\id)(R_{X,Y}+\id)^{-1}\in\mathcal N.
\]
The braiding $c_{X,Y}=\tau\circ R_{X,Y}$ thus agrees with the flip $\tau$ modulo $\mathcal N$. The
identity functor of $\Rep(H)$ induces the required braided equivalence with the trace
semisimplification of $\C(H,1)$, which is symmetric because $\tau^2=\id$.
\end{proof}

\section{Dieudonn\'e classification and examples}\label{sec:witt-group-scheme-examples}

Set $\operatorname{char}\kk=p>2$ in this section. Let $\cG$ be a finite commutative $p$-group scheme with local coordinate Hopf algebra $H=\cO(\cG)$. We present a way to determine the nondegenerate braided structures on $\Rep(H)$, up to $\kk$-linear braided tensor equivalence, using the theory of Dieudonn\'e modules. The Dieudonn\'e functor $\Xi$ is a contravariant equivalence from finite commutative $p$-group schemes to modules of finite length over the Dieudonn\'e ring $\dD$ \cite[III,~\S6]{demazure1972pdivisible}, and it sends Cartier duality $\cG\mapsto\cG^D$ to the module dual $M\mapsto M^\vee$, where $M=\Xi(\cG)$. This makes the problem linear: a Hopf copairing of $H$ becomes a $\dD$-linear map $M^\vee\to M$, and multiplication of copairings becomes addition of maps (Proposition~\ref{prop:rmatrices-dieudonne}). Combining $\Xi$ with results of the previous sections, we obtain the following bijections, explained in \S\ref{subsec:dieudonne-rmatrices}:
\begin{equation}\label{eq:D-square}
\begin{tikzcd}[column sep=7em, row sep=4em]
\begin{array}{c}\text{nondegenerate braided structures} \\\text{on }\Rep(H)\text{ up to equivalence}\end{array}
  \arrow[r, leftrightarrow, "{\sqrt{R_{21}R}}", "{\text{Prop.~\ref{prop:local-monodromy-classification}}}"']
  \arrow[d, leftrightarrow, dashed, "{\text{Prop.~\ref{prop:local-dieudonne-orbits}(a)}}"']
&
\begin{array}{c}\text{symmetric nondegenerate }\\\text{copairings }R_0\text{ up to }\Aut_{\mathrm{Hopf}}(H)\end{array}
  \arrow[d, leftrightarrow, "{R_0\mapsto\lambda_{R_0}}", "{\text{\S\ref{subsec:affine-group-schemes}, Def.~\ref{def:nondeg-q}}}"']
\\
\begin{array}{c}\text{self-adjoint isomorphisms}\\M^\vee\xrightarrow{\sim}M\\\text{up to }\Aut_{\dD}(M)\end{array}
&
\begin{array}{c}\text{symmetric self-dualities}\\\cG\xrightarrow{\sim}\cG^D\\\text{up to }\Aut(\cG)\end{array}
  \arrow[l, leftrightarrow, "{\Xi}"', "{\text{\cite[III,~\S6]{demazure1972pdivisible}}}"]
\end{tikzcd}
\end{equation}
If $\cG$ has no symmetric self-duality (for instance, $\cG=\alpha_{p^2}=\ker(F^2:\mathbb G_a\to\mathbb G_a)$; see Remark~\ref{rem:connected-dim-p2}) there are no nondegenerate braided structures. Otherwise we fix one self-adjoint isomorphism $s:M^\vee\to M$ as a reference, and the problem reduces to classifying self-adjoint units in $E=\End_{\dD}(M)$ up to congruence $z\mapsto gzg^\dagger$, where $\dagger$ is the adjoint involution defined by $s$. In \S\ref{subsec:local-orbit-criterion} we reduce this further to the semisimple quotient $K=E/\rad(E)$, where it becomes a classification of hermitian forms over division rings. We then treat the Frobenius kernels $W_n^n$ of Witt vectors (\S\ref{subsec:witt-hopf-algebras}), where $K\cong\kk$ and the braided class is unique, and the Frobenius kernels $\cG_L$ of a supersingular elliptic curve (\S\ref{subsec:geometric-examples}), where $K\cong\mathbb F_{p^2}$ for $L\ge2$ and the number of classes depends on the parity of $L$.

\subsection{Symmetric self-dualities and change of variables}\label{subsec:dieudonne-rmatrices}\label{subsec:copairings-dieudonne}\label{subsec:local-dieudonne-orbits}

In this subsection we explain the bijections in the square at the start of
the section. We first translate copairings into maps of Dieudonn\'e
modules (Proposition~\ref{prop:rmatrices-dieudonne}), and then describe how
Hopf automorphisms act on both sides
(Proposition~\ref{prop:local-dieudonne-orbits}). The first step works for
any finite commutative $p$-group scheme $\cG$, with $H=\cO(\cG)$; we assume
that $H$ is local only for the second step.

We begin by recalling the Dieudonn\'e ring. Let $W(\kk)$ be the ring of
$p$-typical Witt vectors of $\kk$. Since $\kk$ is perfect, $W(\kk)$ is a
complete discrete valuation ring with maximal ideal $pW(\kk)$ and residue
field $\kk$ \cite[Chapter~III]{demazure1972pdivisible}; for
instance, $W(\mathbb F_p)=\mathbb Z_p$. Let $\sigma$ be the Frobenius
automorphism of $W(\kk)$, which lifts $x\mapsto x^p$ on $\kk$. The
Dieudonn\'e ring is
\[
  \dD=\dD_{\kk}
  =W(\kk)\langle F,V\rangle/
  (FV=VF=p,\;Fc=\sigma(c)F,\;cV=V\sigma(c)),
  \qquad c\in W(\kk).
\]
Thus a left $\dD$-module is a $W(\kk)$-module $M$ with additive operators
$F$ and $V$ such that $FV=VF=p$, where $F$ is $\sigma$-semilinear,
$F(cm)=\sigma(c)Fm$, and $V$ is $\sigma^{-1}$-semilinear,
$V(cm)=\sigma^{-1}(c)Vm$ (Appendix~\ref{app:dieudonne-conventions}). We say
that $M$ has \emph{finite length} if it has finite length as a
$W(\kk)$-module; for example, $W(\kk)/p^nW(\kk)$ has length $n$.
The contravariant Dieudonn\'e functor
\[
  \Xi:
  \left\{\begin{array}{c}\text{finite commutative $p$-power}\\
  \text{group schemes over $\kk$}\end{array}\right\}^{\op}
  \longrightarrow
  \left\{\begin{array}{c}\text{left $\dD$-modules of finite length}\\
  \text{as $W(\kk)$-modules}\end{array}\right\}
\]
is an equivalence of categories
\cite[Chapter~III, \S6, Theorem, part~(a)]{demazure1972pdivisible}.
We call $M:=\Xi(\cG)$ the \emph{Dieudonn\'e module} of $\cG$.

Under $\Xi$, Cartier duality becomes duality of modules. Put
$M^\vee:=\Xi(\cG^D)$. Then $M^\vee$ is identified with the $W(\kk)$-linear
dual $\Hom_{W(\kk)}(M,W_\infty)$, where
$W_\infty=\operatorname{Frac}W(\kk)/W(\kk)$, with
$(F\ell)(m)=\sigma(\ell(Vm))$ and $(V\ell)(m)=\sigma^{-1}(\ell(Fm))$ for
$\ell\in M^\vee$ and $m\in M$
\cite[Chapter~III, \S6, Theorem, part~(e)]{demazure1972pdivisible};
see Appendix~\ref{app:dieudonne-conventions} for the duality conventions.

Now fix a copairing $\scR\in\Cop(H,H)$. It gives one map at each level:
\[
 \begin{aligned}
  \rho_{\scR}:H^*&\longrightarrow H,
  &\rho_{\scR}(\xi)&=(\id\otimes\xi)(\scR),\\
  \lambda_{\scR}:\cG&\longrightarrow\cG^D,
  &\lambda_{\scR}&=\Spec(\rho_{\scR}),\\
  f_{\scR}:M^\vee&\longrightarrow M,
  &f_{\scR}&=\Xi(\lambda_{\scR}).
 \end{aligned}
\]
Here $H^*=\cO(\cG^D)$, and $\rho_{\scR}$ is a Hopf map because $H$ is
cocommutative, so that $(H^*)^{\rm op}=H^*$. Each assignment is a bijection:
the first by \S\ref{sssec:hopf-copairing}, the second because
$\Spec$ is an antiequivalence (\S\ref{subsec:affine-group-schemes}),
and the third because $\Xi$ is one. We record this as the chain
\begin{equation}\label{eq:D-chain}
 \Cop(H,H)
 \xrightarrow[{\text{\S\ref{sssec:hopf-copairing}}}]{\ \scR\mapsto\rho_{\scR}\ }
 \Hom_{\mathrm{Hopf}}(H^*,H)
 \xrightarrow[{\text{\S\ref{subsec:affine-group-schemes}}}]{\ \Spec\ }
 \Hom(\cG,\cG^D)
 \xrightarrow[{\text{\cite[III,~\S6]{demazure1972pdivisible}}}]{\ \Xi\ }
 \Hom_{\dD}(M^\vee,M).
\end{equation}
The step $\scR\mapsto\lambda_{\scR}$ is the right arrow of \eqref{eq:D-square}. By
\S\ref{subsec:affine-group-schemes}, a homomorphism
$\lambda:\cG\to\cG^D$ is the same as a bicharacter
$\cG\times\cG\to\mathbb G_m$, and $\lambda_{\scR}$ is an isomorphism
exactly when $\scR$ is nondegenerate in the sense of
Definition~\ref{def:nondeg-q}. An isomorphism $\cG\to\cG^D$ is called a
\emph{self-duality} of $\cG$; under $\Xi$ it becomes an isomorphism
$M^\vee\simeq M$. Proposition~\ref{prop:rmatrices-dieudonne} below shows that
the bijections in \eqref{eq:D-chain} are group isomorphisms, for multiplication of
copairings, convolution, pointwise multiplication and addition
respectively.

To compare symmetry conditions we use transposes. A copairing $\scR$ is
\emph{symmetric} if $\scR_{21}=\scR$, where $\scR_{21}$ is obtained by
exchanging the two tensor factors. Let $\iota:\cG\xrightarrow{\sim}\cG^{DD}$
be the canonical isomorphism. The \emph{Cartier transpose} of
$\lambda:\cG\to\cG^D$ is $\lambda^t:=\lambda^D\circ\iota$, and the
\emph{transpose} of $f:M^\vee\to M$ is $f^t:=\Xi(\iota)\circ f^\vee$, the
dual map followed by the identification $M^{\vee\vee}\cong M$. We call $\lambda$
\emph{symmetric} if $\lambda=\lambda^t$, and $f$ \emph{self-adjoint} if
$f=f^t$.

\begin{proposition}
\label{prop:rmatrices-dieudonne}
The assignment $\scR\mapsto f_{\scR}$ is a group isomorphism
\[
 (\Cop(H,H),\cdot)\xrightarrow{\sim}
 (\Hom_{\dD}(M^\vee,M),+),\qquad f_{\scR_{21}}=f_{\scR}^t.
\]
The copairing $\scR$ is nondegenerate if and only if $f_{\scR}$ is an
isomorphism, and symmetric if and only if $f_{\scR}=f_{\scR}^t$.
\end{proposition}
\begin{proof}
By the chain \eqref{eq:D-chain}, $\scR\mapsto f_{\scR}$ is bijective. Since $\Spec$
and $\Xi$ are antiequivalences, $\rho_{\scR}$ is bijective if and only if
$f_{\scR}$ is an isomorphism.

\emph{Products.} Write $\scR=\sum r_i\otimes s_i$ and $\scR'=\sum r'_j\otimes
s'_j$. For $\xi\in H^*$, with $\xi(ab)=\xi_{(1)}(a)\xi_{(2)}(b)$
the coproduct of $H^*$,
\[
  \rho_{\scR\scR'}(\xi)
  =\sum r_i r'_j\,\xi(s_i s'_j)
  =\sum r_i\xi_{(1)}(s_i)\,r'_j\xi_{(2)}(s'_j)
  =(\rho_{\scR}*\rho_{\scR'})(\xi),
\]
where $*$ is convolution in $\Hom_{\kk}(H^*,H)$. Convolution of Hopf maps
into the commutative Hopf algebra $H$ is the group law of $\Hom(\cG,\cG^D)$,
namely the pointwise product of morphisms into the commutative group scheme
$\cG^D$, and $\Xi$ is additive. Hence $f_{\scR\scR'}=f_{\scR}+f_{\scR'}$.

\emph{Transpose.} For $\xi,\eta\in H^*$,
\[
  \eta\bigl(\rho_{\scR_{21}}(\xi)\bigr)=(\xi\otimes\eta)(\scR)
  =\xi\bigl(\rho_{\scR}(\eta)\bigr),
\]
so $\rho_{\scR_{21}}$ is the dual linear map of $\rho_{\scR}$ composed with
$H^{**}\cong H$. Under $\Spec$, the dual of a Hopf map is its Cartier
dual; thus
$\lambda_{\scR_{21}}=\lambda_{\scR}^D\circ\iota=\lambda_{\scR}^t$. Applying
$\Xi$ gives $f_{\scR_{21}}=\Xi(\lambda_{\scR}^t)=f_{\scR}^t$.

Lastly, the symmetry assertion follows from the transpose identity and injectivity of the
correspondence, and the nondegeneracy assertion follows from the bijectivity
criterion established at the start of the proof.
\end{proof}

We now return to braided structures and assume that $H$ is local. By
Proposition~\ref{prop:local-monodromy-classification}, every braided
structure on the fixed tensor data of $\Rep(H)$ is gauge equivalent to
$(H,1,R_0)$ for a unique
symmetric copairing $R_0$. By Proposition~\ref{prop:muger-center-bq} and
Lemma~\ref{lem:square-nondeg}, the braided category $\Rep(H,1,R_0)$ is
nondegenerate exactly when $R_0$ is nondegenerate. Hence
Proposition~\ref{prop:rmatrices-dieudonne} identifies the gauge classes of
nondegenerate braided structures with self-adjoint isomorphisms
$M^\vee\to M$. We write $H^3_{\mathrm{ab}}(H)_{\mathrm{nd}}$ for the set of
these gauge classes.

It remains to account for change of variables. Hopf automorphisms act on
$H^3_{\mathrm{ab}}(H)_{\mathrm{nd}}$, and through
Proposition~\ref{prop:local-monodromy-classification} on symmetric
copairings by $R_0\mapsto\gamma^{\otimes2}(R_0)$. By
Proposition~\ref{prop:BrMon-H3ab}(ii), the orbits are the classes of
nondegenerate braided structures up to $\kk$-linear braided tensor
equivalence, so we put
\[
  \overline{H^3_{\mathrm{ab}}}(H)_{\mathrm{nd}}
  :=\Aut_{\mathrm{Hopf}}(H)\backslash H^3_{\mathrm{ab}}(H)_{\mathrm{nd}}.
\]
The stabilizers are the braided autoequivalence groups. We describe both the 
orbits and the stabilizers next. To transport the action,
let $\gamma\in\Aut_{\mathrm{Hopf}}(H)$ correspond to $c:\cG\to\cG$, and put
$g:=\Xi(c)\in\Aut_{\dD}(M)$ and $g^\vee:=\Xi(c^D)\in\Aut_{\dD}(M^\vee)$.
Finally, we write
\[
  \operatorname{Iso}_{\dD}^{\mathrm{sym}}(M^\vee,M)
  :=
  \{s:M^\vee\xrightarrow{\sim}M\mid s=s^t\}
\]
for the set of self-adjoint isomorphisms.

\begin{proposition}\label{prop:local-dieudonne-orbits}
Let $H=\cO(\cG)$ be local bicommutative, and set $M=\Xi(\cG)$,
$M^\vee=\Xi(\cG^D)$.
\begin{enumerate}[(a)]
\item Change of variables by Hopf automorphisms becomes the congruence
action $s\longmapsto g\circ s\circ g^\vee$ of $\Aut_{\dD}(M)$, and
\[
  \overline{H^3_{\mathrm{ab}}}(H)_{\mathrm{nd}}
  \cong
  \Aut_{\dD}(M)\backslash
  \operatorname{Iso}_{\dD}^{\mathrm{sym}}(M^\vee,M).
\]
\item Let $R_0$ be a nondegenerate symmetric Hopf $R$-matrix and
$s=f_{R_0}$. The group of $\kk$-linear braided tensor autoequivalences
of $\Rep(H,1,R_0)$, up to monoidal natural isomorphism, is isomorphic to
\[
  \{u\in\Aut_{\dD}(M):u\circ s\circ u^\vee=s\}.
\]
\end{enumerate}
\end{proposition}
\begin{proof}
Both $\Spec$ and $\Xi$ reverse composition, so
$\gamma\mapsto\Xi(\Spec\gamma)$ is a group isomorphism from Hopf
automorphisms to Dieudonn\'e automorphisms.

(a) As noted before the proposition, the nondegenerate gauge
classes correspond to self-adjoint isomorphisms $M^\vee\to M$.
If $\scR$ corresponds to
$\lambda_{\scR}:\cG\to\cG^D$, then $\gamma^{\otimes2}(\scR)$ corresponds to
\[
  \lambda_{\gamma^{\otimes 2}(\scR)}
  =
  c^D\circ \lambda_{\scR}\circ c.
\]
Applying the contravariant functor $\Xi$ gives precisely
\[
  s\longmapsto g\circ s\circ g^\vee.
\]
The identity $(gsg^\vee)^t=gs^tg^\vee$ shows that this action preserves
self-adjoint isomorphisms.

(b) By Corollaries~\ref{cor:quadratic-classification}(c)
and~\ref{cor:local-symmetric-rmatrices}, the group is the stabilizer of
$R_0$ in $\Aut_{\mathrm{Hopf}}(H)$. By (a), $\gamma$ fixes $R_0$ exactly
when $u=\Xi(\Spec\gamma)$ satisfies $u\circ s\circ u^\vee=s$.
\end{proof}

\subsection{Comparison with a reference pairing}\label{subsec:local-orbit-criterion}

We now compute the orbit set
$\overline{H^3_{\mathrm{ab}}}(H)_{\mathrm{nd}}$ described in
Proposition~\ref{prop:local-dieudonne-orbits}(a). The idea is to compare
every self-adjoint isomorphism $M^\vee\to M$ with a fixed one. Let $H$ be
local, and assume that it admits a nondegenerate symmetric Hopf
copairing. Fix one, and let $s:M^\vee\xrightarrow{\sim}M$ be the
corresponding self-adjoint isomorphism, which we call the
\emph{reference}. Every isomorphism $M^\vee\to M$ can be written uniquely
as $z\circ s$, where $z$ is a unit of the endomorphism ring
$E:=\End_{\dD}(M)$. The facts about $E$ used below are proved in
Appendix~\ref{app:algebra-dieudonne}; we cite them precisely in the
proofs.

The reference turns duality into an operation on $E$. For $z\in E$, put
\[
  z^\dagger:=s\circ z^\vee\circ s^{-1},
\]
where $z^\vee$ is the dual map. Then $\dagger$ is an involutive
anti-automorphism of $E$; we call it the
\emph{adjoint involution} defined by $s$. In these terms, $z\circ s$ is
self-adjoint exactly when $z^\dagger=z$, and the congruence action of
Proposition~\ref{prop:local-dieudonne-orbits}(a) becomes
$z\mapsto gzg^\dagger$ for $g\in E^\times=\Aut_{\dD}(M)$. Thus we must
classify
the self-adjoint units
\[
 E^\times_{\mathrm{sym}}:=\{z\in E^\times:z^\dagger=z\}
\]
up to this action. For $z\in E^\times_{\mathrm{sym}}$, its stabilizer
$U(E,z):=\{g\in E^\times:gzg^\dagger=z\}$ is the \emph{unitary group}
of $z$.

To compute these orbits we pass to a semisimple ring. Let $\rad(E)$ be
the Jacobson radical of $E$ and put $K:=E/\rad(E)$. 
The radical $\rad(E)$ is nilpotent, and $K$ is semisimple artinian, that is, a finite product of matrix rings over
division rings. Since $W(\kk)$ is not central in $\dD$, the ring $E$ is only a
$\mathbb Z_p$-algebra, so these division rings need not be $\kk$;
for the supersingular kernels of \S\ref{subsec:geometric-examples}
the residue field is $\mathbb F_{p^2}$. The involution $\dagger$ preserves $\rad(E)$, so it
descends to $K$; we write $K^\times_{\mathrm{sym}}$ and $U(K,\bar z)$ for
the analogues of $E^\times_{\mathrm{sym}}$ and $U(E,z)$. Reduction modulo
$\rad(E)$ gives a
bijection between congruence orbits of self-adjoint units in $E$ and in
$K$, as in the classical reduction of hermitian forms through a nilpotent
radical \cite[Theorem~2.2 and Corollary~2.3]{quebbemann1979quadratic}.
Over the semisimple ring $K$, these orbits are classes of hermitian
forms (Corollary~\ref{cor:dieudonne-hermitian-forms} below).

\begin{theorem}[Classification for symmetrically self-dual local Hopf algebras]
\label{thm:general-local-single-orbit}
Let $H$, $s$, $E$ and $K$ be as above. Then
\[
 \overline{H^3_{\mathrm{ab}}}(H)_{\mathrm{nd}}
 \cong E^\times\backslash E^\times_{\mathrm{sym}}
 \cong K^\times\backslash K^\times_{\mathrm{sym}},
\]
where both quotients denote congruence orbits.
For the class represented by $z$, its group of braided tensor
autoequivalences is $U(E,z)$, and
reduction gives a surjection
\[
 U(E,z)\twoheadrightarrow U(K,\bar z)
\]
with nilpotent kernel $U(E,z)\cap(1+\rad(E))$.
\end{theorem}
\begin{proof}
By Proposition~\ref{prop:local-dieudonne-orbits} and
Lemma~\ref{lem:reference-self-duality-dictionary}(b,c), the classes are
the congruence orbits in $E^\times_{\mathrm{sym}}$, and the
autoequivalence group of the class of $z$ is $U(E,z)$. By
Lemma~\ref{lem:reference-self-duality-dictionary}(a), $\dagger$ is an
involutive anti-automorphism, and by Lemma~\ref{lem:endo-semiprimary}(b)
the radical is nilpotent, and $2\in E^\times$ by part~(c); so Lemma~\ref{lem:general-lifting} gives
reduction of both orbits and stabilizers. Finally,
$[1+\rad(E)^i,1+\rad(E)^j]\subseteq1+\rad(E)^{i+j}$,
so $1+\rad(E)$ and its unitary subgroup are nilpotent.
\end{proof}

If $\cG$ has no symmetric self-duality, then $H$ has no nondegenerate
symmetric copairing, and $\overline{H^3_{\mathrm{ab}}}(H)_{\mathrm{nd}}$ is
empty. Otherwise the semisimple quotient makes the classification
explicit. Since $\dagger$ is an anti-automorphism of $K$, it permutes the
simple factors $\Mat_{n_\ell}(D_\ell)$ of $K$. We call a factor
\emph{$\dagger$-stable} if $\dagger$ maps it to itself; the remaining
factors are exchanged in pairs. On a stable factor there are an
involution $\theta_\ell$ of $D_\ell$ and a sign $\delta_\ell\in\{\pm1\}$
such that $\dagger$ is the adjoint involution of a nonsingular
$\delta_\ell$-hermitian form over $D_\ell$
\cite[Chapter~0, \S1, statement~IV]{jacobson1969lectures}, that is,
a sesquilinear form
$h$ with $h(xa,yb)=\theta_\ell(a)h(x,y)b$ and
$h(y,x)=\delta_\ell\theta_\ell(h(x,y))$.

\begin{corollary}[Description by hermitian forms]\label{cor:dieudonne-hermitian-forms}
In Theorem~\ref{thm:general-local-single-orbit}, write
$K=\prod_\ell\Mat_{n_\ell}(D_\ell)$, and for each $\dagger$-stable factor
let $\theta_\ell$ and $\delta_\ell$ be as above. Then
$\overline{H^3_{\mathrm{ab}}}(H)_{\mathrm{nd}}$ is in bijection with the
product, over the $\dagger$-stable factors, of the sets of isometry
classes of nondegenerate $\delta_\ell$-hermitian forms of rank $n_\ell$
over $(D_\ell,\theta_\ell)$. Each pair of exchanged factors contributes a
single point.
\end{corollary}
\begin{proof}
By Theorem~\ref{thm:general-local-single-orbit}, the classes are the
congruence orbits of self-adjoint units in $K$. The problem splits over
the $\dagger$-orbits of simple factors, and an exchanged pair contributes
a single point. On a stable factor, twisting by $z$ a reference form
whose adjoint involution is $\dagger$ turns congruence into isometry of
$\delta_\ell$-hermitian forms. Proposition~\ref{prop:semisimple-transitivity}
gives the details.
\end{proof}

When $M$ is indecomposable, $E$ is local and $K$ is a division ring. If
$K$ is moreover commutative, the next corollary makes the count
explicit; both families of examples below are of this kind.

\begin{corollary}[The residue-field case]\label{cor:residue-field-orbits}
In Theorem~\ref{thm:general-local-single-orbit}, suppose $M$ is indecomposable and $K$ is commutative.
Then $K$ is a field, its induced involution $\theta$ satisfies $\theta^2=1$, and
\[
 \overline{H^3_{\mathrm{ab}}}(H)_{\mathrm{nd}}
 \cong (K^\theta)^\times/\{a\theta(a):a\in K^\times\}.
\]
If $K\cong\kk$, this set is a singleton.
\end{corollary}
\begin{proof}
By Lemma~\ref{lem:fitting-local}(a), the endomorphism ring of an
indecomposable finite-length module is local, so $K$ is a field. Its self-adjoint
units are $(K^\theta)^\times$, and congruence multiplies them by
$a\theta(a)$, proving the formula.

In the last assertion, $K\cong\kk$ is only an isomorphism of rings:
$W(\kk)$ is not central in $\dD$, so $\theta$ need not be $\kk$-linear.
Nevertheless every involution of an algebraically closed field $\kk$ of
characteristic $p>2$ is trivial. Indeed, its restriction to $\mathbb F_{p^4}\subseteq\kk$
has order at most two, so it fixes $\mathbb F_{p^2}$ and an element
$i$ with $i^2=-1$. If $\theta\ne1$, choose $a=x-\theta(x)\ne0$ and
$b$ with $b^2=a$. Then $\theta(b)=\pm ib$, giving $\theta^2(b)=-b$,
a contradiction. Hence when $K\cong\kk$, the quotient is
$\kk^\times/(\kk^\times)^2=1$.
\end{proof}

\subsection{Frobenius kernels of Witt vectors}\label{subsec:witt-hopf-algebras}

Our first family of examples consists of Frobenius kernels of Witt
vectors. We describe their Hopf algebras and Dieudonn\'e modules, and
then use the Artin--Hasse pairing to write down an explicit $R$-matrix.
For the kernels $W_n^n$ defined below, this $R$-matrix represents the only
class of nondegenerate braided structures up to $\kk$-linear braided
tensor equivalence (Proposition~\ref{prop:Wnn-singleton}). 
For background on Witt vectors and their group schemes we refer to
\cite[Chapter~III]{demazure1972pdivisible} and
\cite{serre1979local}; see \cite{hazewinkel2009witt} for a survey.

For $m\geq1$, let $W_m$ be the group scheme of $p$-typical Witt vectors
of length $m$, and let $F$ be its Frobenius,
$(a_0,\dots,a_{m-1})\mapsto(a_0^p,\dots,a_{m-1}^p)$. For $n\geq1$, put
\[
  W_m^n:=\ker(F^n:W_m\longrightarrow W_m).
\]
Thus $m$ is the Witt length and $n$ is the Frobenius power;
$W_m^n$ is written ${}_nW_m$ in
\cite[Chapter~III, \S4]{demazure1972pdivisible}. As a scheme, $W_m$ is
affine space with coordinates $x_0,\dots,x_{m-1}$, so the coordinate ring
of $W_m^n$ is $\kk[x_0,\dots,x_{m-1}]/(x_i^{p^n})$, of dimension
$p^{mn}$. The group law is Witt addition, so $\Delta(x_i)$ is the $i$th
Witt addition polynomial in $x\otimes1$ and $1\otimes x$. For odd $p$ 
the antipode is $S(x_i)=-x_i$.

\begin{example}
For $W_1^1=\alpha_p$ we recover $\kk[x]/(x^p)$ with $x$ primitive. The
next square case is $W_2^2$, whose Hopf algebra is
\[
  A_2=\kk[x_0,x_1]/(x_0^{p^2},x_1^{p^2}),\qquad
  \Delta(x_0)=x_0\otimes1+1\otimes x_0,
\]
\[
  \Delta(x_1)=x_1\otimes1+1\otimes x_1
  -\sum_{k=1}^{p-1}\tfrac1p\tbinom pk\,x_0^k\otimes x_0^{p-k}.
\]
It is a local Hopf algebra of dimension $p^4$; the sum in $\Delta(x_1)$
comes from the second Witt addition polynomial
$a_1+b_1+\tfrac1p\bigl(a_0^p+b_0^p-(a_0+b_0)^p\bigr)$.    

The primitive elements of $A_2$ are spanned by $x_0$ and $x_0^p$, so unlike
$\cO(\alpha_p)$ the algebra $A_2$ is not generated by primitive elements;
they generate only $\kk[x_0]/(x_0^{p^2})$. There are no other primitives:
read as functionals on $A_2^*\cong A_2$
(Proposition~\ref{prop:witt-artin-hasse-coordinate}), they are the
$\varepsilon$-derivations, which form a space of dimension $\dim I/I^2=2$
for the augmentation ideal $I=(x_0,x_1)$.
\end{example}

On the Dieudonn\'e side, these group schemes correspond to cyclic
modules:
\[
  \Xi(W_m^n)\cong
  \dD/(\dD F^n+\dD V^m)
\]
\cite[Chapter~III, \S6, Proposition]{demazure1972pdivisible}. We
concentrate on the square case $m=n$, in which the Artin--Hasse pairing
below is a self-pairing, and write
\[
  {M_n^{\mathrm W}}:=\Xi(W_n^n),
  \qquad
  A_n:=\cO(W_n^n).
\]
By the square \eqref{eq:D-square}, nondegenerate braided
structures on $\Rep(A_n)$ come from symmetric nondegenerate Hopf
copairings of $A_n$, that is, from symmetric bicharacters
$W_n^n\times W_n^n \to \mathbb G_m$ that identify $W_n^n$ with its Cartier dual
(\S\ref{subsec:affine-group-schemes}). Witt multiplication
supplies one. The Artin--Hasse construction gives a perfect pairing
$\langle-,-\rangle_{\mathrm{AH}}:W_m^n\times W_n^m\to\mathbb G_m$, built
from Witt multiplication
\cite[Chapter~III, \S4, Theorem]{demazure1972pdivisible};
here \emph{perfect} means that it identifies $W_n^m$ with the Cartier
dual of $W_m^n$. For $m=n$ it is symmetric because Witt multiplication is
commutative.

\begin{example}
For $n=2$, the module ${M_2^{\mathrm W}}$ is generated over $W(\kk)$ by
$u,Fu,Vu$, where $u$ is the class of $1$, with
\[
  pu=FVu,\qquad p^2u=0,\qquad pFu=pVu=0.
\]
As a $W(\kk)$-module, ${M_2^{\mathrm W}}\cong W_2(\kk)\oplus\kk\oplus\kk$
\cite[Chapter~III, \S6]{demazure1972pdivisible}, so its length is
$4=\log_p\dim A_2$.
\end{example}

We use Demazure's sign convention for the Artin--Hasse series:
\[
  \mathcal A_p(T)
  :=\exp\!\left(-\sum_{r\geq0}\frac{T^{p^r}}{p^r}\right)
  \in\mathbb Z_{(p)}[[T]]
\]
\cite[Chapter~III, \S1, formulas~(3)--(5)]{demazure1972pdivisible}.
Its coefficients are $p$-integral, so $\mathcal A_p$ can be reduced
modulo $p$ and evaluated on nilpotent elements of any $\kk$-algebra. In
Witt coordinates the pairing is a product of such series; we check this
by comparing logarithms in Appendix~\ref{app:algebra-dieudonne}.

\begin{proposition}\label{prop:witt-artin-hasse-coordinate}
Let $P_{m,n}\in\cO(W_m^n)\otimes\cO(W_n^m)$ be the tensor representing
$\langle-,-\rangle_{\mathrm{AH}}$. Writing $X=(x_0,\ldots,x_{m-1})$ and
$Y=(y_0,\ldots,y_{n-1})$ for the two Witt-coordinate factors, one has
\[
  P_{m,n}(X,Y)=
  \prod_{0\leq i<m,\ 0\leq j<n}
  \mathcal A_p\!\left(x_i^{p^j}y_j^{p^i}\right).
\]
For $m=n$, put $P_n:=P_{n,n}$. Then $P_n$ is a symmetric nondegenerate Hopf copairing.
\end{proposition}

Since $A_n$ is bicommutative, a Hopf copairing is the same as an
$R$-matrix for the trivial associator: for $\phi=1$, the hexagon axioms
\eqref{eq:quasi-triangular-1} and \eqref{eq:quasi-triangular-2} become
the copairing identities \eqref{eq:cross-bichar-1} and
\eqref{eq:cross-bichar-2}. Thus $(A_n,1,P_n)$ is quasitriangular, and
the braiding of $\Rep(A_n,1,P_n)$ is
$c_{V,W}(v\otimes w)=P_n^2\cdot w\otimes P_n^1\cdot v$. 
The quadratic element corresponding to $(A_n,1,P_n)$ is the trace
$\tq_n=\mu(P_n)$. As a function on $W_n^n$ it is
$x\mapsto\langle x,x\rangle_{\mathrm{AH}}$, the Artin--Hasse exponential
of Witt squaring. Outside the square case, the Artin--Hasse pairing is not a self-pairing,
since it pairs $W_m^n$ with its Cartier dual $W_n^m$; and a self-duality
need not exist at all. 

\begin{example}
For $n=1,2$ the formula simplifies. If $T^p=0$, then
$\mathcal A_p(T)=\sum_{k<p}(-T)^k/k!$, which we write $\exp(-T)$. Hence
\[
  P_1=\exp(-x\otimes x),\qquad
  P_2=\mathcal A_p(x_0\otimes x_0)\,\exp(-x_0^p\otimes x_1)\,
      \exp(-x_1\otimes x_0^p)\,\exp(-x_1^p\otimes x_1^p).
\]
In $P_2$ only the first factor needs the full Artin--Hasse series: the
other three arguments have zero $p$th power, while
$(x_0\otimes x_0)^p\neq0$. The substitution $x\mapsto ix$ with $i^2=-1$
is a Hopf automorphism of $\cO(\alpha_p)$ carrying $P_1$ to the
$R$-matrix $R_1$ defining $\C_1$ in the introduction. For $n=2$,
\[
  \tq_2=\mathcal A_p(x_0^2)\,\exp(-2x_0^px_1)\,\exp(-x_1^{2p}).
\]
\end{example}

We return to the kernels $W_n^n$. Let
$s_0=f_{P_n}:{M_n^{\mathrm W}}^\vee\xrightarrow{\sim}{M_n^{\mathrm W}}$.
Since $P_n$ is symmetric and nondegenerate,
Proposition~\ref{prop:rmatrices-dieudonne} shows that $s_0$ is a
self-adjoint isomorphism. We use it as the reference in
Theorem~\ref{thm:general-local-single-orbit} and put
$E_n:=\End_\dD({M_n^{\mathrm W}})$.

\begin{proposition}\label{prop:Wnn-singleton}
For every $n\geq1$:
\begin{enumerate}[(a)]
\item the orbit set
$\overline{H^3_{\mathrm{ab}}}(A_n)_{\mathrm{nd}}$
is a singleton;
\item consequently all nondegenerate braided structures on $\Rep(A_n)$
form one class up to $\kk$-linear braided equivalence, and this
class has a unique ribbon structure, so it determines one modular tensor
category up to $\kk$-linear braided ribbon equivalence;
\item these categories have Frobenius--Perron dimensions $p^{n^2}$. They are
nonsemisimple and pairwise inequivalent as tensor categories as $n$ varies.
\end{enumerate}
\end{proposition}

\begin{proof}
(a) By Lemma~\ref{lem:witt-endomorphism-ring}(a), the ring $E_n$ is
local with residue field $\kk$; in particular ${M_n^{\mathrm W}}$ is
indecomposable. Apply Corollary~\ref{cor:residue-field-orbits} with
$K\cong\kk$.

(b) By Proposition~\ref{prop:BrMon-H3ab}(ii), the orbit set in (a) is
the set of classes of nondegenerate braided structures up to
$\kk$-linear braided tensor equivalence.
Proposition~\ref{prop:rank-one-spherical-ribbon} supplies the unique
ribbon structure.

(c) The dimensions $\dim A_n=p^{n^2}$ distinguish the tensor categories.
Their algebras are local of dimension greater than one, hence not
semisimple.
\end{proof}

The unique class is represented by $(A_n,1,P_n)$, which corresponds to
$z=1$ for the reference $s_0$. By
Theorem~\ref{thm:general-local-single-orbit}, its group of braided tensor
autoequivalences, up to monoidal natural isomorphism, is the unitary
group $U(E_n,1)=\{u\in E_n^\times:uu^\dagger=1\}$. The adjoint involution
is explicit: under $E_n\cong(\dD/(\dD F^n+\dD V^n))^{\mathrm{op}}$ it
exchanges right multiplication by $F$ and by $V$, and fixes right
multiplication by every Witt scalar
(Lemma~\ref{lem:witt-endomorphism-ring}).

The same method applies to products of the kernels $W_n^n$, and to the mixed
products $W_m^n\times W_n^m$ with $m\neq n$, which are self-dual. In both
cases the nondegenerate braided structures again form a single class up
to $\kk$-linear braided tensor equivalence
(Corollaries~\ref{cor:witt-product-single-orbit}
and~\ref{cor:mixed-witt} in Appendix~\ref{app:algebra-dieudonne}).

\subsection{Frobenius kernels of a supersingular elliptic curve}\label{subsec:geometric-examples}

Our second family comes from a supersingular elliptic curve. Its
Frobenius kernels are symmetrically self-dual, like the groups $W_n^n$, but from the second kernel on, the residue field of the
endomorphism ring is $\mathbb F_{p^2}$ instead of $\kk$. As a result,
the number of braided classes depends on parity: there is one class for
even kernels and there are two for odd kernels other than $\alpha_p$
(Proposition~\ref{prop:supersingular-dichotomy}).
For supersingular elliptic curves and their formal groups we refer to
\cite{silverman2009arithmetic}; Frobenius kernels of formal groups are
treated in \cite[Chapter~II, \S5 and \S7]{demazure1972pdivisible},
and the Dieudonn\'e module of a supersingular formal group in
\cite[Chapter~IV, \S3 and Chapter~V, \S3]{demazure1972pdivisible}.

We first recall the objects involved. An \emph{elliptic curve}
$\mathcal E$ over $\kk$ is a smooth projective curve of genus one with a
chosen point $O$. Its points form a commutative group with neutral
element $O$, and this group law makes $\mathcal E$ a commutative group
scheme \cite{silverman2009arithmetic}. Since $\mathcal E$ is projective,
its only global functions are constants, so $\mathcal E$ itself has no
coordinate Hopf algebra. Its structure near $O$ does: after choosing a
local coordinate $x$ at $O$, the group law near $O$ becomes a power series
\[
  \Phi(x,y)=x+y+(\text{terms of degree at least }2)\in\kk[[x,y]],
\]
the \emph{formal group law} of $\mathcal E$. It is associative and
commutative, and $\Phi(x,0)=x$. Equivalently, the power series ring
$\kk[[x]]$ with
\[
  \Delta(x)=\Phi(x\otimes1,1\otimes x)\in\kk[[x]]\,\widehat\otimes\,\kk[[x]]=\kk[[x,y]]
\]
is a complete bicommutative Hopf algebra, the \emph{formal group}
$\widehat{\mathcal E}$ of $\mathcal E$
\cite[Chapter~11, \S11.8]{waterhouse1979affine}; another
choice of coordinate gives an isomorphic formal group law. We call
$\mathcal E$ \emph{supersingular} if it has no $\kk$-point of order $p$,
and assume this from now on.

In characteristic $p$ we have $\Phi(x,y)^p=\Phi^{(p)}(x^p,y^p)$, where
$\Phi^{(p)}$ is obtained by raising the coefficients of $\Phi$ to the
$p$th power. Hence $x\mapsto x^p$ defines a homomorphism of formal groups
$F:\widehat{\mathcal E}\to\widehat{\mathcal E}^{(p)}$, the \emph{relative
Frobenius}, where $\widehat{\mathcal E}^{(p)}$ is the formal group with
law $\Phi^{(p)}$. When $\mathcal E$ and $x$ are defined over
$\mathbb F_p$, we have $\Phi^{(p)}=\Phi$ and $F$ is an endomorphism, as
for the Witt vectors in \S\ref{subsec:witt-hopf-algebras}. Its $L$-fold
iterate $F^L$ is $x\mapsto x^{p^L}$. For $L\ge1$, put
\[
 \cG_L:=\ker(F^L:\widehat{\mathcal E}\to\widehat{\mathcal E}^{(p^L)}),
 \qquad |\cG_L|=p^L.
\]
Since $F^L$ pulls the coordinate of $\widehat{\mathcal E}^{(p^L)}$ back to
$x^{p^L}$, the group scheme $\cG_L$ is finite and commutative, with
coordinate Hopf algebra
\[
  A_{\cG_L}:=\cO(\cG_L)\cong\kk[x]/(x^{p^L}),\qquad
  \Delta(x)=\Phi(x\otimes1,1\otimes x),
\]
a finite sum because $x\otimes1$ and $1\otimes x$ are nilpotent. In particular
$|\cG_L|=\dim A_{\cG_L}$, and $\Rep(A_{\cG_L})$ is a rank-one finite
tensor category of Frobenius--Perron dimension $p^L$. The first kernel is
$\cG_1=\alpha_p$, and the even kernels are the $p$-power torsion
subgroups, $\cG_{2n}=\mathcal E[p^n]:=\ker(p^n:\mathcal E\to\mathcal E)$. 
See also \cite[Proposition~5.1]{gouthier2026infinitesimal}, where $\cG_L$ is identified with the kernel of $F-V$ on the Frobenius kernel $W_L^L$ of \S\ref{subsec:witt-hopf-algebras}, $V$ being the Verschiebung.
Write $M_L=\Xi(\cG_L)$. The facts about $\cG_L$ and $M_L$ used below are
proved in Appendix~\ref{app:supersingular-calculations}; we cite them
precisely in the proofs.

\begin{remark}\label{rem:connected-dim-p2}
As an algebra, $A_{\cG_L}$ is the same as $\cO(\alpha_{p^L})=\cO(W_1^L)$;
only the coproduct, given by $\Phi$, differs. For $L\ge2$ the two Hopf
algebras are not isomorphic: $\alpha_{p^L}$ is not self-dual, since its
dual $W_L^1$ has coordinate ring $\kk[x_0,\dots,x_{L-1}]/(x_i^p)$, while
$\cG_L$ is self-dual, as we see below. For $L=2$ both Hopf algebras appear
in the classification of connected Hopf algebras of dimension $p^2$
\cite[Theorem~7.4]{wang2013connected}:
$\cO(\alpha_{p^2})$ is item~(3) and $A_{\cG_2}$ is item~(7), the other
entry whose algebra is $\kk[x]/(x^{p^2})$; item~(6) is $\cO(W_2^1)$, up
to the sign of the correction term in the coproduct.    
\end{remark}

The Dieudonn\'e module of $\cG_L$ is cyclic
(Lemma~\ref{lem:supersingular-presentation}):
\[
  M_L\cong\dD/\bigl(\dD(F-V)+\dD F^L\bigr),
\]
where $F$ and $V$ are the operators of $\dD$ from
\S\ref{subsec:dieudonne-rmatrices}. This comes from Demazure's
description of the $p$-divisible group of a supersingular elliptic curve
\cite[Chapter~IV, \S3, and Chapter~V, \S3]{demazure1972pdivisible}.
Let $e$ be the class of $1$ and put $m_i:=F^ie$. Since $Fe=Ve$, we get
$F^2e=FVe=pe$, and hence
\[
  m_i=V^ie,\qquad m_{i+2}=pm_i,\qquad m_L=0.
\]
Thus $F$ and $V$ both move one step along
\[
\begin{tikzcd}[column sep=small]
  m_0 \arrow[r] & m_1 \arrow[r] & m_2=pm_0 \arrow[r]
  & m_3=pm_1 \arrow[r] & \cdots \arrow[r] & m_{L-1} \arrow[r] & 0.
\end{tikzcd}
\]
They differ on scalar multiples, since $F$ is $\sigma$-semilinear and $V$
is $\sigma^{-1}$-semilinear:
\[
  F(cm_i)=\sigma(c)m_{i+1},\qquad V(cm_i)=\sigma^{-1}(c)m_{i+1},
  \qquad c\in W(\kk).
\]
This difference is what makes the residue field below $\mathbb F_{p^2}$
instead of $\kk$. As a $W(\kk)$-module, the even terms $m_{2j}=p^jm_0$
and the odd terms $m_{2j+1}=p^jm_1$ give
\[
  M_L\cong
  \bigl(W(\kk)/p^{\lceil L/2\rceil}W(\kk)\bigr)m_0
  \oplus
  \bigl(W(\kk)/p^{\lfloor L/2\rfloor}W(\kk)\bigr)m_1,
\]
of length $L=\log_p\dim A_{\cG_L}$. For example, $M_2=\kk m_0\oplus\kk m_1$
with $Fm_0=Vm_0=m_1$ and $Fm_1=Vm_1=0$, while in $M_3$ the generator
$m_0$ has order $p^2$, $m_1$ has order $p$, and $m_2=pm_0$.

As in the Witt case, we fix a reference self-adjoint isomorphism
$s_L:M_L^\vee\xrightarrow{\sim}M_L$. We give it through a symmetric
perfect pairing $\beta_L:M_L\times M_L\to W_\infty$ with
\[
  \beta_L(Fm,m')=\sigma\bigl(\beta_L(m,Vm')\bigr),
\]
so that $F$ and $V$ are adjoint up to $\sigma$; then $s_L$ is the
inverse of $Y\mapsto\beta_L(-,Y)$
(Lemma~\ref{lem:supersingular-reference}). The value of $\beta_L$ on
$(m_i,m_j)$ depends only on $i+j$:
\[
  \beta_L(m_i,m_j)=c_{i+j},\qquad c_{j+2}=pc_j,\qquad
  (c_0,c_1)=
  \begin{cases}
    (p^{-(k+1)},0),&L=2k+1,\\
    (0,p^{-k}),&L=2k,
  \end{cases}
\]
where $p^{-r}$ stands for its class in $W_\infty$. Hence the Gram matrix
on the summands generated by $m_0$ and $m_1$ is
\[
  \begin{pmatrix}p^{-(k+1)}&0\\0&p^{-k}\end{pmatrix}\quad(L=2k+1),
  \qquad
  \begin{pmatrix}0&p^{-k}\\p^{-k}&0\end{pmatrix}\quad(L=2k).
\]
The parity of $L$ is already visible here: for odd $L$ the pairing is
diagonal, and for even $L$ it pairs $m_0$ with $m_1$, a hyperbolic plane.

Now let $L\ge2$ and $E_L:=\End_\dD(M_L)$. An endomorphism $f$ is
determined by $f(e)=am_0+bm_1$, and it must respect $Fe=Ve$. By the
semilinearity rules above, this forces $\sigma(a)\equiv\sigma^{-1}(a)$
modulo $p$, that is, $\bar a^{\,p^2}=\bar a$ for the residue
$\bar a\in\kk$. The map $f\mapsto\bar a$ is onto $\mathbb F_{p^2}$ with
nilpotent kernel (Lemma~\ref{lem:supersingular-residue}), so $E_L$ is
local, $M_L$ is indecomposable, and
\[
  D_L:=E_L/\rad(E_L)\cong\mathbb F_{p^2}.
\]
This is the ring $K$ of Theorem~\ref{thm:general-local-single-orbit}.
The adjoint involution defined by $s_L$ induces the involution
\[
  \theta(\bar a)=\bar a\quad(L\text{ odd}),\qquad
  \theta(\bar a)=\bar a^{\,p}\quad(L\text{ even})
\]
of $D_L$ (Lemma~\ref{lem:supersingular-adjoint}). For odd $L$ the adjoint
of $f$ is read off from $\beta_L(m_0,m_0)$, which involves no $\sigma$;
for even $L$ it is read off from $\beta_L(m_0,m_1)$, and $m_1=Fe$ brings
in one $\sigma$. By Corollary~\ref{cor:residue-field-orbits}, congruence
multiplies a self-adjoint unit of $D_L$ by $a\theta(a)$: by squares $a^2$
for odd $L$, and by norms $a^{p+1}$ for even $L$.

\begin{proposition}\label{prop:supersingular-dichotomy}
Let $L\ge2$ and $A_{\cG_L}=\cO(\cG_L)$; the case $L=1$ is
$\alpha_p=W_1^1$, covered by Proposition~\ref{prop:Wnn-singleton}.
\begin{enumerate}[(a)]
\item If $L$ is even, then $\dagger$ acts on $D_L\cong\mathbb F_{p^2}$
as the nontrivial automorphism, and
$\overline{H^3_{\mathrm{ab}}}(A_{\cG_L})_{\mathrm{nd}}$ is a singleton.
\item If $L$ is odd, then $\dagger$ acts trivially on $D_L$, and
$\overline{H^3_{\mathrm{ab}}}(A_{\cG_L})_{\mathrm{nd}}
  \ \cong\ \mathbb F_{p^2}^\times/(\mathbb F_{p^2}^\times)^2$,
a set of order $2$, distinguished by the square class of $\bar z$
relative to the reference pairing $\beta_L$ of
Lemma~\ref{lem:supersingular-reference}. Both classes are rank-one
nonsemisimple modular tensor categories on the same tensor category
$\Rep(\cO(\cG_L))$.
\end{enumerate}
\end{proposition}

\begin{proof}
By Lemma~\ref{lem:supersingular-reference} and
Proposition~\ref{prop:rmatrices-dieudonne}, the reference $s_L$ comes from
a nondegenerate symmetric Hopf copairing of $A_{\cG_L}$, so
Theorem~\ref{thm:general-local-single-orbit} applies. By
Lemma~\ref{lem:supersingular-residue}, $M_L$ is indecomposable with
residue field $D_L\cong\mathbb F_{p^2}$, and
Lemma~\ref{lem:supersingular-adjoint} gives the stated involutions.
Corollary~\ref{cor:residue-field-orbits} gives one orbit for even $L$,
since the norm $\mathbb F_{p^2}^\times\to\mathbb F_p^\times$ is onto,
and two for odd $L$, where the quotient is by squares.
Proposition~\ref{prop:rank-one-spherical-ribbon} gives the unique ribbon
structure on each nondegenerate class. The underlying algebra is local
of dimension greater than one, so the categories are nonsemisimple.
\end{proof}

Write $\mathcal S_2$ for the unique modular braided class on
$\Rep(\cO(\cG_2))$, where $\cG_2=\mathcal E[p]$, and
$\mathcal S_3^+,\mathcal S_3^-$ for the two classes on
$\Rep(\cO(\cG_3))$; Proposition~\ref{prop:supersingular-dichotomy} gives
their existence and number. The signs label the two square classes in
$\mathbb F_{p^2}^{\times}$. They are not the literal representatives $1$
and $-1$, which are both squares in $\mathbb F_{p^2}$.

The smallest odd case covered by the proposition is $\cG_3$, of order
$p^3$. It shows that a symmetric self-duality alone does not force a
single braided class: here the residue field is $\mathbb F_{p^2}$
rather than $\kk$, and the quotient in
Corollary~\ref{cor:residue-field-orbits} has two elements.

By Theorem~\ref{thm:rank-one-witt-parity}(ii), a rank-one modular tensor
category of Frobenius--Perron dimension $p^r$ has Witt class $[\Vect]$
for even $r$ and $[\C_1]$ for odd $r$. Since $\dim A_n=p^{n^2}$ and
$n^2\equiv n\pmod2$, the categories from $W_n^n$ have Witt class
$[\Vect]$ for even $n$ and $[\C_1]$ for odd $n$. Since $|\cG_L|=p^L$,
the classes from $\cG_L$ have Witt class $[\Vect]$ for even $L$ and
$[\C_1]$ for odd $L$; in particular, both braided classes from an odd
supersingular kernel have Witt class $[\C_1]$.

\begin{remark}\label{rem:supersingular-same-invariants}
For odd $L\ge3$, the two braided classes of
Proposition~\ref{prop:supersingular-dichotomy}(b) live on the same tensor
category $\Rep(\cO(\cG_L))$. They therefore have the same Green ring and
the same higher indicators, since these depend only on the tensor
category. In fact the higher indicators
$\nu_r(H)=\operatorname{Tr}(S\circ P_H^{(r-1)})$, where $P_H^{(a)}$ is
the $a$-th convolution power of $\id_H$, are the same for every
nontrivial local bicommutative Hopf algebra $H$: since
$\rad H=\ker\varepsilon$ is a Hopf ideal with quotient $\kk$, $H$ has
the connected Chevalley property
\cite[Definition~3.1(i)]{wang2017indicators}, and
\cite[Theorem~3.6]{wang2017indicators} gives $\nu_r(H)=1$ for $p\nmid r$
and $\nu_r(H)=0$ for $p\mid r$. By Proposition~\ref{prop:local-braiding-semisimplification},
they also have equivalent trace semisimplifications. Both have Witt
class $[\C_1]$, so none of these invariants recovers the braiding.    
\end{remark}

\section{Prime rank-one modular categories in small dimensions}
\label{sec:prime-small-classification}

In this section $\operatorname{char}\kk=p>2$. We classify, up to braided
equivalence, the prime rank-one modular tensor categories of dimension at
most $p^3$: there is one in each of the dimensions $p$ and $p^2$, and
there are two in dimension $p^3$
(Theorem~\ref{thm:prime-small-classification}). Here a nontrivial nondegenerate
braided category is prime if it has no braided Deligne decomposition into
two nontrivial nondegenerate factors.

The proof has three steps. First, we express the braided categories
coming from local bicommutative Hopf algebras by Dieudonn\'e modules with
a symmetric perfect pairing; primeness becomes orthogonal
indecomposability (Proposition~\ref{prop:dieudonne-braided-dictionary}).
Second, we show that every rank-one modular tensor category of dimension
at most $p^3$ comes from a local bicommutative Hopf algebra
(Proposition~\ref{prop:small-bicommutative-presentation}): a
noncommutative local quasi-Hopf algebra with nondegenerate representation
category has dimension at least $p^4$
(Lemma~\ref{lem:small-noncommutative-dimension-bound}). Third, the only
orthogonally indecomposable modules of length at most three are the
Dieudonn\'e modules $M_1$, $M_2$, $M_3$ of the supersingular kernels of
\S\ref{subsec:geometric-examples}
(Lemma~\ref{lem:short-symmetric-dieudonne-modules}), and
Section~\ref{sec:witt-group-scheme-examples} counts their symmetric
perfect pairings.

\subsection{Paired Dieudonn\'e modules}\label{subsec:paired-dieudonne-modules}

In Section~\ref{sec:witt-group-scheme-examples} the Hopf algebra was fixed.
We now allow the group scheme to vary. Put
$W_\infty=\operatorname{Frac}(W(\kk))/W(\kk)$.
For a symmetric nondegenerate $R_0$, set $s_{R_0}=f_{R_0}$ (Proposition~\ref{prop:rmatrices-dieudonne}) and
\[
 B_{R_0}(x,y):=(s_{R_0}^{-1}y)(x)\in W_\infty.
\]
This is the pairing convention $\langle x,y\rangle_s$ used in
Appendix~\ref{app:algebra-dieudonne}.
We use $B_{R_0}$ throughout this section.

A Dieudonn\'e module $M\ne0$ with a symmetric perfect pairing $B$ is \emph{orthogonally
indecomposable} if $M$ is not the direct sum of two nonzero Dieudonn\'e submodules $M',M''$ with
$B(M',M'')=0$.

\begin{proposition}\label{prop:dieudonne-braided-dictionary}
Assume $\operatorname{char}\kk=p>2$. The assignment $\Rep(\cO(\cG),1,R_0)\mapsto(\Xi(\cG),B_{R_0})$ gives a
bijection between braided equivalence classes of nondegenerate categories
arising from local bicommutative Hopf algebras and isometry classes of
finite-length Dieudonn\'e modules with nilpotent $F,V$ and a symmetric
perfect pairing. Deligne products correspond to orthogonal sums.
In particular, a nontrivial category in this correspondence is prime
if and only if its paired module is orthogonally indecomposable.
\end{proposition}
\begin{proof}
The copairing $R_0$ identifies $H^*$ with $H$, so the group scheme
and its Cartier dual are connected. This corresponds to nilpotence of
$F,V$; see Lemma~\ref{lem:local-local-composition-factors}.
Dieudonn\'e duality and Proposition~\ref{prop:local-dieudonne-orbits}(a)
give the correspondence for each fixed $H$.
For different $H$, \S\ref{sssec:braidedtensorautoequiv}
expresses a braided equivalence as a gauge transformation and a
quasi-bialgebra isomorphism. Commutativity makes the twist leave the
coproduct unchanged, so this is a Hopf isomorphism $\gamma:H'\to H$.
If $R_0'$ is the copairing on $H'$, invariance of monodromy gives
$\gamma^{\otimes2}((R_0')^2)=R_0^2$. Uniqueness of normalized square
roots then gives $\gamma^{\otimes2}(R_0')=R_0$.
Under the Dieudonn\'e antiequivalence this is exactly isometry of the
pairings $B_{R_0}$. Conversely, every module and pairing in the statement
gives a connected group scheme with connected dual and a symmetric
perfect copairing, used directly as the $R$-matrix of the braided category
by Proposition~\ref{prop:local-monodromy-classification}.

Products of group schemes correspond to direct sums of modules, and
the symmetric $R$-matrix of a Deligne product is the product copairing, with trivial
mixed pairings. Hence its paired module is an orthogonal sum.
Conversely, an orthogonal splitting has perfect restrictions on its
summands. Dieudonn\'e theory gives the corresponding product of group
schemes, and their product copairing gives a braided Deligne decomposition.

It remains to allow Deligne factors not initially assumed to belong to
this class. Suppose $\C\simeq\mathcal D_1\boxtimes\mathcal D_2$ with
both factors nondegenerate. Both have rank one. Write
$\mathcal D_i\simeq\Rep(A_i,\phi_i,R_i)$ as braided categories,
with $A_i$ local and $(A_i,\phi_i,R_i)$ quasitriangular quasi-Hopf
\cite[Theorem~6.2]{etingof2021finite}, \cite[Proposition~10.1]{bulacu2019quasi}. If $P_i$ is the projective cover
of the unit, then $A_i\cong\End(P_i)^{\rm op}$. The projective cover
of the unit in the product is $P_1\boxtimes P_2$, so
\[
 H\cong\End(P_1\boxtimes P_2)^{\rm op}\cong A_1\otimes A_2.
\]
Since $H$ is commutative and each $A_i$ embeds into this tensor product,
both $A_i$ are commutative. Lemma~\ref{lem:projected-monodromy-2} and
Proposition~\ref{prop:local-monodromy-classification} put each factor
back in the local bicommutative Hopf case. Thus the preceding
correspondence covers every nondegenerate Deligne decomposition,
proving the primeness assertion.
\end{proof}

\subsection{The dimension bound}

We now show that every rank-one modular tensor category of dimension at
most $p^3$ comes from a local bicommutative Hopf algebra
(Proposition~\ref{prop:small-bicommutative-presentation}). The main input
is a lower bound on the dimension of a noncommutative local quasi-Hopf
algebra with nondegenerate representation category
(Lemma~\ref{lem:small-noncommutative-dimension-bound}).

Let $H\ne\kk$ be a finite-dimensional local quasi-Hopf algebra. By
\cite[Theorem~6.1(2)]{etingof2021finite}, $\dim H$ is a power of $p$. Assume
moreover that $H$ is quasitriangular with $\Rep(H)$ nondegenerate, and put
$\fm=\rad H=\ker\varepsilon$.

\begin{lemma}\label{lem:small-noncommutative-dimension-bound}
Let $\dim H=p^n$ and $m=\dim \fm/\fm^2$. If $H$ is noncommutative, then
$n\ge m+2\ge4$.
\end{lemma}

\begin{proof}
Let $C_H\subseteq Z(H)$ be the space of central primitive elements,
and let $t$ be the dimension of its image in $\fm/\fm^2$.
If $t\ge m-1$, choose a basis of $\fm/\fm^2$ whose first $m-1$ vectors are images of elements of $C_H$,
and lift the last vector to an element of $\fm$. These $m$ elements generate $H$, since $\fm$ is
nilpotent, and
an algebra generated by central elements and one other element is
commutative. Thus noncommutativity forces $t\le m-2$ and $m\ge2$.

The radical associated graded algebra $\bar H=\operatorname{gr}_{\fm}H$ is a
connected cocommutative Hopf algebra by
\cite[Theorem~6.1]{etingof2021finite}, applied to the local quasi-Hopf
algebra $H$. It is generated by its degree-one part $\fm/\fm^2$, and that
part is primitive because the grading is connected. Restricted PBW gives
$\bar H=u(P(\bar H))$ and $\dim P(\bar H)=n$
\cite[Proposition~2.2(5)--(6)]{wang2013connected}.
The associated graded of $C_H$ injects into $P(\bar H)$. Its degree-one
part has dimension $t$, and its higher-degree parts have total dimension
at most $n-m$. Corollary~\ref{cor:local-monodromy-primitives} therefore gives
\[
 m\le\dim C_H\le t+n-m,\qquad 2m\le n+t.
\]
For noncommutative $H$, substituting $t\le m-2$ yields $n\ge m+2\ge4$.
\end{proof}

\begin{proposition}\label{prop:small-bicommutative-presentation}
Every rank-one modular tensor category of Frobenius--Perron dimension
at most $p^3$ is braided equivalent to $\Rep(H,1,R_0)$ for a local
bicommutative Hopf algebra $H$ and a symmetric Hopf copairing $R_0$
with $R_0$ nondegenerate.
\end{proposition}

\begin{proof}
The case of $\Vect$ is immediate. Otherwise, by
\cite[Theorem~6.2]{etingof2021finite} and \cite[Proposition~10.1]{bulacu2019quasi}, write the category as
$\Rep(H)$
for a local quasitriangular quasi-Hopf algebra $H$ with nondegenerate
$\Rep(H)$ and $\dim H=p^n$ and $1 \le n \le 3$.
Lemma~\ref{lem:small-noncommutative-dimension-bound} makes $H$ commutative.
Apply Lemma~\ref{lem:projected-monodromy-2} with $\pi=\id$ to
obtain the underlying bicommutative Hopf structure.
Proposition~\ref{prop:local-monodromy-classification} removes the
associator by a gauge transformation and gives a symmetric representative
$R_0$. For $\tq=\mu(R_0)$ we have $\tb_{\tq}=R_0^2$, which is nondegenerate by
Proposition~\ref{prop:muger-center-bq}(b), so $R_0$ is nondegenerate by
Lemma~\ref{lem:square-nondeg}.
\end{proof}

\subsection{Symmetric Dieudonn\'e modules of length at most three}

By Propositions~\ref{prop:small-bicommutative-presentation} and
\ref{prop:dieudonne-braided-dictionary}, to classify the prime rank-one modular tensor
categories of dimension at most $p^3$ it suffices to classify
orthogonally indecomposable symmetric perfect Dieudonn\'e pairings
on modules of length at most three. Indeed,
\[
 \FPdim(\C)=|\cG|
 =p^{\operatorname{length}_{W(\kk)}\Xi(\cG)}
\]
by \cite[Chapter~III, \S6, Theorem~(c)]{demazure1972pdivisible}.
Write $W=W(\kk)$ and denote the pairing by $B:M\times M\to W_\infty$,
with the convention of \S\ref{subsec:paired-dieudonne-modules}.
We use the duality conventions of
Appendix~\ref{app:dieudonne-conventions} and the modules
$M_L=\Xi(\cG_L)$ from \S\ref{subsec:geometric-examples}.
Lemma~\ref{lem:short-symmetric-dieudonne-modules} determines the modules that carry such a pairing.

\begin{lemma}\label{lem:short-symmetric-dieudonne-modules}
Let $M\ne0$ be a finite-length Dieudonn\'e module on which $F$ and $V$
are nilpotent, equipped with a symmetric perfect Dieudonn\'e pairing $B$.
If $\operatorname{length}_W M\le3$ and $(M,B)$ is orthogonally
indecomposable, then the underlying Dieudonn\'e module is
$M\cong M_\ell$, where $\ell=\operatorname{length}_W M$.
\end{lemma}

\begin{proof}
By the structure theorem for modules over a discrete valuation ring, $M$ is a direct sum of
cyclic modules $W/p^rW$, and the length bound leaves the types
$\kk,\kk^2,\kk^3$ (killed by $p$), $W/p^2W$, $W/p^3W$ (cyclic of length at least two) and
$(W/p^2W)\oplus\kk$.

\smallskip\noindent
\emph{Modules killed by $p$.}
Suppose $pM=0$. Then $B$ takes values in $W_\infty[p]=p^{-1}W/W\cong\kk$,
on which $\sigma$ acts as $x\mapsto x^p$, and perfectness says that $B$ is
a nondegenerate symmetric bilinear form on the $\kk$-vector space $M$, of
dimension at most three. Put $U=\operatorname{im}F$ and
$U'=\operatorname{im}V$. By $B(Fx,y)=\sigma B(x,Vy)$, an element $x$ lies
in $\ker F$ if and only if $x\perp U'$; similarly for $V$. Hence
\[
 \ker F=(U')^\perp,\qquad \ker V=U^\perp,\qquad \dim U=\dim U'.
\]
Since $FV=VF=p=0$ on $M$, we have $U'\subseteq\ker F=(U')^\perp$ and
$U\subseteq\ker V=U^\perp$: both images are totally isotropic, so their
common dimension is at most one.

If $\dim U=0$, then $F=V=0$, and since $p\ne2$ the module is an orthogonal sum of lines; so
orthogonal indecomposability forces $M\cong M_1$.

If $\dim U=1$, then $\dim M\ge2$, since a nilpotent operator on a line is
zero. The restriction of $F$ to the line $U$ is zero or bijective, and
nilpotence excludes the latter; so $F^2=0$, and likewise $V^2=0$. Then
$B(Fx,Vy)=\sigma B(x,V^2y)=0$ gives $U\perp U'$, so $U+U'$ is totally
isotropic, and $U=U'$ because the Witt index is at most one.

Suppose $\dim M=3$. Then $U^\perp=\ker F=\ker V$ has dimension two and
contains $U$, and the radical of $B|_{U^\perp}$ is $U^\perp\cap U=U$. Thus
$B|_{U^\perp}$ is nonzero, and since $p\ne2$ there is a vector
$v\in U^\perp$ with $B(v,v)\ne0$. The line $\kk v$ is a Dieudonn\'e submodule ($Fv=Vv=0$) on which $B$
is perfect, and $(\kk v)^\perp$ is stable under $F$ and $V$ by
adjointness. So $M=\kk v\oplus(\kk v)^\perp$ is an orthogonal
decomposition, contradicting orthogonal indecomposability.

Suppose $\dim M=2$. Since $U=\kk e$ is isotropic and $p\ne2$, there is a
hyperbolic basis $e,f$: $B(e,e)=B(f,f)=0$, $B(e,f)=1$. We have $Fe=0$ and
$Ff=ae$ with $a\ne0$. Replacing $(e,f)$ by $(te,t^{-1}f)$, which is again
hyperbolic, changes $a$ to $at^{-(p+1)}$, so a $(p+1)$-st root $t$ of $a$
normalizes $a=1$. Now $Vf\in U'=U=\kk e$ and
$B(Vf,f)=\sigma^{-1}B(f,Ff)=\sigma^{-1}B(f,e)=1$, so $Vf=e$; and $Ve=0$
since $e\in\operatorname{im}V$ and $V^2=0$. Thus $Ff=Vf=e$ and
$F^2f=0$. The $\dD$-linear map $\dD\to M$, $1\mapsto f$, is onto and kills
$\dD(F-V)+\dD F^2$, hence factors through
$M_2=\dD/(\dD(F-V)+\dD F^2)$ (Lemma~\ref{lem:supersingular-presentation});
both modules have length two, so $M\cong M_2$.

\smallskip\noindent
\emph{Cyclic modules of length at least two.}
Let $M=W/p^rW$ with $r\ge2$, and write $F(1)=c$, $V(1)=d$. If $c$ were a
unit, then $F(x)=\sigma(x)c$ would be bijective, since $\sigma$ is
bijective on $W$; nilpotence therefore gives $c\in pM$, and likewise
$d\in pM$. Then $FV(1)=\sigma(d)c\in p^2M$, whereas $FV(1)=p\notin p^2M$ because $r\ge2$.
So the cyclic types do not occur; the pairing is not used here.

\smallskip\noindent
\emph{The module $(W/p^2W)\oplus\kk$.}
Lemma~\ref{lem:mixed-length-three-module} identifies this module with
$M_3$. Its proof in Appendix~\ref{app:supersingular-calculations}
normalizes the pairing and constructs a cyclic generator $u$ with
$Fu=Vu$ and $F^3u=0$.
\end{proof}

\subsection{The prime classification}

Combining Proposition~\ref{prop:small-bicommutative-presentation},
Lemma~\ref{lem:short-symmetric-dieudonne-modules} and the counts of
Section~\ref{sec:witt-group-scheme-examples}, we obtain the prime
categories of dimension at most $p^3$.

\begin{theorem}\label{thm:prime-small-classification}
Up to $\kk$-linear braided tensor equivalence, the prime rank-one
modular tensor categories of dimensions $p$, $p^2$ and $p^3$ are,
respectively,
\[
 \C_1;\qquad \mathcal S_2;\qquad
 \mathcal S_3^+,\ \mathcal S_3^-.
\]
Here $\mathcal S_2,\mathcal S_3^\pm$ are as in
\S\ref{subsec:geometric-examples}. Each has a unique ribbon
structure. The category $\mathcal S_2$ is a Drinfeld center and has Witt
class $[\Vect]$; the other three have Witt class $[\C_1]$ and are not
Drinfeld centers.
\end{theorem}

\begin{proof}
By Propositions~\ref{prop:small-bicommutative-presentation} and
\ref{prop:dieudonne-braided-dictionary}, a prime category of dimension
$p^\ell$, $1\le\ell\le3$, determines an orthogonally indecomposable
symmetric perfect pairing. Lemma~\ref{lem:short-symmetric-dieudonne-modules}
identifies its underlying module with $M_\ell$.
Lemma~\ref{lem:rank-one-alpha-p-subcategory}(i) gives the unique
dimension-$p$ category $\C_1$, which is prime since a length-one module
has no nontrivial direct sum decomposition.
For $M_2$ and $M_3$, Proposition~\ref{prop:supersingular-dichotomy}
gives one and two braided equivalence classes, respectively.

Conversely, $M_2$ and $M_3$ are indecomposable by
Lemma~\ref{lem:supersingular-residue}, so their symmetric perfect
pairings are orthogonally indecomposable.
Proposition~\ref{prop:dieudonne-braided-dictionary} makes all
listed categories prime and identifies braided equivalence with
isometry, so the listed classes are distinct.

Ribbon uniqueness follows from Proposition~\ref{prop:rank-one-spherical-ribbon}.
The Witt classes follow from Theorem~\ref{thm:rank-one-witt-parity},
and $\mathcal S_2$ is a center by Corollary~\ref{cor:rank-one-center-parity}.
By the same corollary, the categories of dimensions $p$ and $p^3$
are not centers.
\end{proof}

\begin{remark}[The underlying connected Hopf algebras]\label{rem:connected-hopf-lists}
The categories $\C_1$, $\mathcal S_2$ and $\mathcal S_3^\pm$ of
Theorem~\ref{thm:prime-small-classification} are nondegenerate braidings
on $\Rep(H)$ for $H=\cO(\cG)$ with $\cG=\alpha_p$, $\cG_2$, $\cG_3$.
Nondegeneracy makes $\rho_{\tq}:H^*\to H$ an isomorphism
(Definition~\ref{def:nondeg-q}), so $H^*$ is local and $H$ is connected.
Since $H^*\cong H$ is a truncated polynomial ring in one variable, the
proof of Corollary~\ref{cor:local-monodromy-primitives} gives
$\dim P(H)=1$. Hence these Hopf algebras appear in the known
classifications:
\begin{enumerate}[(i)]
\item dimension $p$: $\cO(\alpha_p)=\kk[x]/(x^p)$, $x$ primitive, is one
of the two connected Hopf algebras of \cite[Theorem~7.1]{wang2013connected};
the other, $\kk[x]/(x^p-x)$, is not local; and $\Rep(\cO(\alpha_p))$ is one of the three rank-one tensor categories of Frobenius--Perron dimension $p$ classified in \cite[Theorem~6.3 and Corollary~6.4]{etingof2021finite};
\item dimension $p^2$: $\cO(\cG_2)$ is item~(7) of
\cite[Theorem~7.4]{wang2013connected}, among items (6)--(8) with
$\dim P(H)=1$ (Remark~\ref{rem:connected-dim-p2});
\item dimension $p^3$: among types (A1)--(A5) of
\cite[Theorem~1.1]{nguyen2015connected}, those with $\dim P(H)=1$, only
(A2), $\kk[x,y,z]/(x^p,\ y^p-x,\ z^p-y)\cong\kk[z]/(z^{p^3})$, is a
truncated polynomial ring in one variable, so $\cO(\cG_3)$ is (A2).
\end{enumerate}
In particular, $\mathcal S_3^+$ and $\mathcal S_3^-$ are two inequivalent
modular braidings on the same Hopf algebra.
\end{remark}

\bibliographystyle{alpha}
\bibliography{main}

\appendix

\section{Technical categorical and quasi-Hopf proofs}\label{app:technical-proofs}

We retain the conventions and hypotheses of the statements in the main text.

\subsection{Rigidity}\label{app:cohomological-proofs}
We prove the rigidity assertion of
Lemma~\ref{lem:braided-commutative-background}.
We write $\mu^{(n)}$ for iterated multiplication in an algebra.

\begin{lemma}\label{lem:antipode-from-associator}
Let $H$ be a finite-dimensional commutative Hopf algebra with antipode $S$.
Suppose that $\phi\in H^{\otimes 3}$ is an invertible element satisfying
\eqref{eq:associator-1} and \eqref{eq:associator-2}. Then the quasi-bialgebra
$(H,\mu,u,\Delta,\varepsilon,\phi)$, equipped with $S$, $\alpha=1$, and
\[
  \beta=S(X^1)X^2S(X^3),
\]
is a quasi-Hopf algebra. Moreover, if $H$ is bicommutative and $R\in H\otimes H$ is an invertible element satisfying \eqref{eq:quasi-triangular-1} and \eqref{eq:quasi-triangular-2}, then $(H,\phi,R)$ is a quasitriangular quasi-Hopf algebra.
\end{lemma}

\begin{proof}[Proof of Lemma~\ref{lem:antipode-from-associator}]
Since $\Delta$ is coassociative and $H^{\otimes 3}$ is commutative, the
element $\phi$ is central and \eqref{eq:associator-3} holds automatically.
The remaining identity \eqref{eq:associator-4} is the Hopf counit
axiom, so the quasi-bialgebra axioms hold.

We first use the pentagon to express $\beta$ as an inverse. Define
\[
  \ell(a\otimes b\otimes d)=aS(b)d,
  \qquad
  \ell'(a\otimes b\otimes d)=S(a)bS(d).
\]
Since $H$ is commutative, these maps and
$T:=\mu^{(4)}(S\otimes\id\otimes S\otimes\id):H^{\otimes4}\to H$
are algebra homomorphisms. Apply $T$ to the pentagon
\eqref{eq:associator-1}. The Hopf antipode identities and normalization
\eqref{eq:associator-2} send both factors on the left to $1$ and the
three factors on the right to $\ell(\phi)$, $1$, and $\ell'(\phi)$,
respectively. Hence
\[
  \ell(\phi)\ell'(\phi)=1,
\]
so $\beta=\ell'(\phi)=\ell(\phi)^{-1}$.

With this expression for $\beta$, we verify the antipode identities
\eqref{eq:antipode-1} and \eqref{eq:antipode-2}. The first identity in
\eqref{eq:antipode-1} is the Hopf
antipode identity. For the second one,
\[
  h_{(1)}\beta S(h_{(2)})
  =
  \beta h_{(1)}S(h_{(2)})
  =
  \varepsilon(h)\beta,
\]
because $H$ is commutative. Finally, $X^1\beta S(X^2)X^3=\beta\ell(\phi)=1$, and
\[
  S(x^1)x^2\beta S(x^3)=\beta\ell'(\phi^{-1})=\beta\ell(\phi)=1.
\]

If $H$ is bicommutative, the relation \eqref{eq:quasi-triangular-3} holds
automatically, and the two assumed hexagon identities complete the
quasitriangular axioms.
\end{proof}

\subsection{Scalar evaluation and polarization}

Throughout this subsection and the next, $H$ is a finite-dimensional
bicommutative Hopf algebra over $\kk$, and $(\phi,R)\in Z^3_{\mathrm{ab}}(H)$
is an abelian $3$-cocycle (Subsection~\ref{subsec:braided-from-comm-hopf}):
$\phi\in(H^{\otimes3})^\times$ and $R\in(H\otimes H)^\times$ satisfy the
pentagon~\eqref{eq:associator-1}, the normalization~\eqref{eq:associator-2}
and the hexagons~\eqref{eq:quasi-triangular-1} and
\eqref{eq:quasi-triangular-2}. No assumption on the characteristic of $\kk$
is needed here.

For a commutative algebra $A\in\Alg_\kk$, the set $\cG(A)=\Hom_{\alg}(H,A)$
of $A$-points of $\cG=\Spec H$ is a group under convolution,
$(\chi\psi)(h)=\chi(h_{(1)})\psi(h_{(2)})$, with unit $\eta_A\varepsilon$ and
inverse $\chi\circ S$ (Subsection~\ref{sssec:hopf-algebra}); it is abelian
because $H$ is cocommutative. For algebra maps $\chi_1,\dots,\chi_n:H\to A$,
the composite $\mu_A^{(n)}\circ(\chi_1\otimes\cdots\otimes\chi_n):H^{\otimes n}\to A$
is an algebra map, because $A$ is commutative. Evaluating $\phi$ and $R$ at
points therefore gives units
\begin{align*}
\omega_A(\chi,\psi,\xi)
&:=\mu_A^{(3)}\!\big((\chi\otimes\psi\otimes\xi)(\phi)\big)\in A^\times,\\
c_A(\chi,\psi)
&:=\mu_A\!\big((\chi\otimes\psi)(R)\big)\in A^\times.
\end{align*}
Lemma~\ref{lem:scalar-cocycle} shows that $(\omega_A,c_A)$ is an abelian
$3$-cocycle on the abelian group $\cG(A)$, so that the identities of
Subsection~\ref{subsec:group-cohomology} apply to it. Write $\tq:=\mu(R)$.
The \emph{diagonal} of $c_A$ is
\[
 \bq_A(\chi):=c_A(\chi,\chi)=\chi(\tq),
\]
since $\chi$ is multiplicative, and its \emph{polarization} is
\[
 \bb_A(\chi,\psi):=\bq_A(\chi\psi)\,\bq_A(\chi)^{-1}\bq_A(\psi)^{-1}
 =\mu_A\!\big((\chi\otimes\psi)(\tb_{\tq})\big),
\]
the polarization $\tb_{\tq}$ of Definition~\ref{def:QH}, evaluated at the
point $(\chi,\psi)$.

\begin{lemma}\label{lem:scalar-cocycle}
Let $A$ be a commutative $\kk$-algebra. Then $(\omega_A,c_A)$ is an abelian
$3$-cocycle on the abelian group $\cG(A)$ with values in $A^\times$
(Subsection~\ref{sssec:abelian-3-cocycles}). Its diagonal $\bq_A$ is a quadratic form on $\cG(A)$
in the sense of Subsection~\ref{sssec:quadratic-forms}: $\bq_A(\chi^{-1})=\bq_A(\chi)$,
the polarization $\bb_A$ is a bicharacter, and
\begin{equation*}
\bb_A(\chi,\psi)=c_A(\chi,\psi)\,c_A(\psi,\chi)\qquad\text{for all }\chi,\psi\in\cG(A).
\end{equation*}
\end{lemma}

\begin{proof}[Proof of Lemma~\ref{lem:scalar-cocycle}]
Fix $\chi,\psi,\xi\in\cG(A)$. Since $A$ is commutative,
$\mu_A^{(3)}\circ(\chi\otimes\psi\otimes\xi):H^{\otimes3}\to A$ is an algebra
map. It sends $(\Delta\otimes\id)(R)$ to $c_A(\chi\psi,\xi)$, $R_{13}$ to
$c_A(\chi,\xi)$, $R_{23}$ to $c_A(\psi,\xi)$, and
$\phi_{231}=X^2\otimes X^3\otimes X^1$ to
$\chi(X^2)\psi(X^3)\xi(X^1)=\omega_A(\xi,\chi,\psi)$; the other permutations
of $\phi$ are evaluated in the same way. Applied to the hexagon
\eqref{eq:quasi-triangular-1} it therefore gives
\begin{align*}
c_A(\chi\psi,\xi)
&= \omega_A(\xi,\chi,\psi)\,\omega_A(\chi,\xi,\psi)^{-1}\,\omega_A(\chi,\psi,\xi)
\;c_A(\chi,\xi)\,c_A(\psi,\xi),
\end{align*}
which is the abelian hexagon \eqref{eq:ab3cocycle2} for $(\omega_A,c_A)$,
and applied to \eqref{eq:quasi-triangular-2} it gives
\begin{align*}
c_A(\chi,\psi\xi)
&= \omega_A(\psi,\xi,\chi)^{-1}\,\omega_A(\psi,\chi,\xi)\,\omega_A(\chi,\psi,\xi)^{-1}
\;c_A(\chi,\psi)\,c_A(\chi,\xi),
\end{align*}
which is \eqref{eq:ab3cocycle1}. Applying
$\mu_A^{(4)}\circ(\chi\otimes\psi\otimes\xi\otimes\zeta)$ to the pentagon
\eqref{eq:associator-1} gives
\[
\omega_A(\chi,\psi,\xi\zeta)\,\omega_A(\chi\psi,\xi,\zeta)
=\omega_A(\psi,\xi,\zeta)\,\omega_A(\chi,\psi\xi,\zeta)\,\omega_A(\chi,\psi,\xi),
\]
the $3$-cocycle condition for $\omega_A$. The unit of $\cG(A)$ is
$\eta_A\varepsilon$, so \eqref{eq:associator-2} and
\eqref{eq:quasi-triangular-4} say that $\omega_A$ and $c_A$ are normalized.
Hence $(\omega_A,c_A)$ is an abelian $3$-cocycle on $\cG(A)$ with values in
$A^\times$.

The remaining assertions hold for every abelian $3$-cocycle $(\omega,c)$ on
an abelian group $\Gamma$ with values in an abelian group $M$, with
$\bq(x)=c(x,x)$: by \cite[Lemma~2.3 and its proof]{galindo2025eilenberg},
$\bq$ is a quadratic form, and its polarization is
$\bb_{\bq}(x,y)=c(x,y)\,c(y,x)$; the argument uses the two hexagons, the
$3$-cocycle condition for $\omega$ and the commutativity of $\Gamma$. Applied to $\Gamma=\cG(A)$ and
$M=A^\times$, this proves the lemma.
\end{proof}

\Needspace{6\baselineskip}
\subsection{The trace and its polar copairing}\label{app:trace-verification}

\begin{proof}[Proof of Proposition~\ref{prop:kappa-well-defined}]
Throughout, $\mu:H\otimes H\to H$ is an algebra map and $\mu\circ\tau=\mu$,
where $\tau$ is the flip, because $H$ is commutative.

(a) If $(\phi',R')=(\phi^J,R^J)$, then $R'=J_{21}J^{-1}R$, hence
\[
\mu(R')=\mu(J_{21})\,\mu(J)^{-1}\,\mu(R)=\mu(R),
\]
since $\mu(J_{21})=\mu(\tau J)=\mu(J)$.

(b) Since $R$ is a unit and $\mu$ is an algebra map, $\tq=\mu(R)$ is a
unit. Let $A$ be a commutative algebra and $\chi,\psi\in\cG(A)$. Because
$A$ is commutative, $c_A(\psi,\chi)=\psi(R^1)\chi(R^2)
=\mu_A\big((\chi\otimes\psi)(R_{21})\big)$, and
$\mu_A\circ(\chi\otimes\psi)$ is an algebra map. Lemma~\ref{lem:scalar-cocycle}
and $\bq_A(\chi)=\chi(\tq)$ therefore give
\[
 \bb_A(\chi,\psi)
 =c_A(\chi,\psi)\,c_A(\psi,\chi)
 =\mu_A\big((\chi\otimes\psi)(R_{21}R)\big)
 =(\chi\psi)(\tq)\,\chi(\tq)^{-1}\psi(\tq)^{-1}.
\]
Take $A=H\otimes H$ and $\iota_1(h)=h\otimes1$, $\iota_2(h)=1\otimes h$.
Their convolution is $\Delta$, and
$\mu_A(\iota_1\otimes\iota_2)=\id_{H\otimes H}$, so the display yields
\[
 R_{21}R=\Delta(\tq)(\tq^{-1}\otimes\tq^{-1})=\tb_{\tq},
\]
which is \eqref{eq:double-braiding-trace}. In particular
$\bb_A(\chi,\psi)=\mu_A\big((\chi\otimes\psi)(\tb_{\tq})\big)$ for every
$A$ and $\chi,\psi$. Now take $A=H^{\otimes3}$ and let $\iota_j:H\to A$
insert $h$ in the $j$th factor and units in the other two. Then
$(\iota_1\iota_2)(h)=\Delta(h)\otimes1$, so the bimultiplicativity
$\bb_A(\iota_1\iota_2,\iota_3)=\bb_A(\iota_1,\iota_3)\,\bb_A(\iota_2,\iota_3)$
of Lemma~\ref{lem:scalar-cocycle} reads
\[
 (\Delta\otimes\id)(\tb_{\tq})=(\tb_{\tq})_{13}(\tb_{\tq})_{23},
\]
and $\bb_A(\iota_1,\iota_2\iota_3)=\bb_A(\iota_1,\iota_2)\,\bb_A(\iota_1,\iota_3)$
gives the other copairing identity. Finally, $\varepsilon\otimes\id$ is an
algebra map and $(\varepsilon\otimes\id)(R_{21})=(\id\otimes\varepsilon)(R)=1$
by \eqref{eq:quasi-triangular-4}, so $\tb_{\tq}=R_{21}R$ satisfies the
counit identities \eqref{eq:cross-bichar-3}. Thus $\tb_{\tq}\in\Cop(H,H)$.

(c) Since $\mu\circ\tau=\mu$, $\mu(R_{21}R)=\mu(R)^2=\tq^2$; by (b) and
\eqref{eq:polar-diagonal}, $\tq S(\tq)=\mu(\tb_{\tq})=\tq^2$, hence
$S(\tq)=\tq$. Together with $\tb_{\tq}\in\Cop(H,H)$ this says
$\tq\in Q(H)$ (Definition~\ref{def:QH}). Two cocycles in the same class of
$H^3_{\mathrm{ab}}(H)$ differ by some $d_{\mathrm{ab}}(J)=(\partial^3J,J_{21}J^{-1})$,
and $(\phi,R)\,d_{\mathrm{ab}}(J)=(\phi^J,R^J)$; so by (a) the trace
$\kappa[(\phi,R)]:=\mu(R)$ is well defined on $H^3_{\mathrm{ab}}(H)$. It is
a homomorphism because the product in $Z^3_{\mathrm{ab}}(H)$ is
componentwise and $\mu(RR')=\mu(R)\mu(R')$.

(d) For a Hopf map $f:H\to H'$, each $f^{\otimes n}$ is an algebra map
commuting with $\Delta$, $\varepsilon$ and the permutations of tensor legs.
Hence $(\phi,R)\mapsto(f^{\otimes3}(\phi),f^{\otimes2}(R))$ preserves the
identities defining $Z^3_{\mathrm{ab}}$, sends a normalized pseudotwist $J$
to the normalized pseudotwist $f^{\otimes2}(J)$ with
$f^{\otimes3}(\partial^3J)=\partial^3(f^{\otimes2}J)$ and
$f^{\otimes2}(J_{21}J^{-1})=(f^{\otimes2}J)_{21}(f^{\otimes2}J)^{-1}$, and is
multiplicative; so it induces a homomorphism
$f_*:H^3_{\mathrm{ab}}(H)\to H^3_{\mathrm{ab}}(H')$. By Subsection~\ref{subsec:quadratic-elements},
$f(Q(H))\subseteq Q(H')$, and $\mu_{H'}\circ(f\otimes f)=f\circ\mu_H$ gives
$\kappa_{H'}f_*=f\kappa_H$.
\end{proof}

\subsection{Normalized square roots}\label{app:quadratic-verifications}

\begin{proof}[Proof of Lemma~\ref{lem:square-root}]
For a nilpotent ideal $I$ in a finite-dimensional commutative algebra, the truncated
binomial polynomial $(1+x)^{1/2}$ gives a square root in $1+I$; its
coefficients lie in $\mathbb Z[1/2]$. If two elements $r,s\in1+I$ have the
same square, then $r+s\in2+I$ is a unit and $(r-s)(r+s)=0$, so $r=s$.
This works when $\operatorname{char}\kk\ne2$; see also
\cite[Lemma~2.1(2)]{etingof2021finite}.

Write $\fm=\ker\varepsilon$ and, for $n=2,3$, set
\[
  \fM_n:=\sum_{i=1}^n H^{\otimes(i-1)}\otimes\fm\otimes
  H^{\otimes(n-i)}.
\]
Since $H$ is local, the ideal $\fM_n$ is nilpotent and the quotient
$H^{\otimes n}/\fM_n$ is $\kk$, so it is the maximal ideal. In particular,
$\fM_2=\rad(H\otimes H)$. If $\scR$ is a Hopf copairing, its
normalization places it in $1+\fM_2$, where the preceding argument gives
a unique root $R$.
The counit images of $R$ lie in $1+\fm$ and square to $1$;
uniqueness of the normalized root therefore gives
$(\varepsilon\otimes\id)(R)=(\id\otimes\varepsilon)(R)=1$.

It remains to check the two copairing identities. Since
$\Delta(\fm)\subset\fm\otimes H+H\otimes\fm$, both
$(\Delta\otimes\id)(R)$ and $R_{13}R_{23}$ lie in $1+\fM_3$. Their squares
are equal:
\[
  ((\Delta\otimes\id)(R))^2
  =(\Delta\otimes\id)(\scR)
  =\scR_{13}\scR_{23}
  =(R_{13}R_{23})^2.
\]
The last equality uses commutativity of $H^{\otimes3}$. Uniqueness of the
root in $1+\fM_3$ gives $(\Delta\otimes\id)(R)=R_{13}R_{23}$. The same
argument, applied to $(\id\otimes\Delta)(R)$ and $R_{13}R_{12}$, gives the
second copairing identity. Thus $R\in\Cop(H,H)$.

If $\scR_{21}=\scR$, then $R_{21}\in1+\fM_2$ is another square root of
$\scR$. Uniqueness gives $R_{21}=R$.
\end{proof}

\section{Algebra and Dieudonn\'e calculations}\label{app:algebra-dieudonne}

Throughout this appendix, $\operatorname{char}\kk=p>2$, and $\dD$ is the Dieudonn\'e ring of 
Section~\ref{subsec:dieudonne-rmatrices}. As there, finite length for a
Dieudonn\'e module means finite length as a $W(\kk)$-module; such a
module also has finite length over $\dD$. We use the modules and
reference self-dualities specified in the main text.

\subsection{Dieudonn\'e conventions and hypotheses}\label{app:dieudonne-conventions}
For $c\in W(\kk)$, the Dieudonn\'e relations also give $Vc=\sigma^{-1}(c)V$. Thus, on a left $\dD$-module, $F$ is $\sigma$-semilinear and $V$ is $\sigma^{-1}$-semilinear, with $FV=VF=p$. A $\dD$-module homomorphism is a $W(\kk)$-linear map that commutes with $F$ and $V$.

For a finite-length module $M$, the module duality used in
Section~\ref{subsec:dieudonne-rmatrices} is realized as
\[
 W_\infty:=\operatorname{Frac}W(\kk)/W(\kk),\qquad
 M^\vee=\operatorname{Hom}_{W(\kk)}(M,W_\infty).
\]
The Frobenius $\sigma$ acts on $W_\infty$, and the Dieudonn\'e action on
the dual is
\[
 (F\lambda)(m)=\sigma\bigl(\lambda(Vm)\bigr),\qquad
 (V\lambda)(m)=\sigma^{-1}\bigl(\lambda(Fm)\bigr).
\]
These are the module-duality conventions corresponding to Cartier duality
\cite[Chapter~III, \S6]{demazure1972pdivisible}.

A \emph{Dieudonn\'e pairing} $B:M\times M\to W_\infty$ is
$W(\kk)$-bilinear and satisfies
\[
 B(Fx,y)=\sigma\bigl(B(x,Vy)\bigr),\qquad
 B(Vx,y)=\sigma^{-1}\bigl(B(x,Fy)\bigr).
\]
It is perfect when $y\mapsto B(-,y)$ is an isomorphism $M\to M^\vee$.

Let $\iota:\cG\xrightarrow{\sim}\cG^{DD}$ be the canonical isomorphism. The Cartier transpose of $\lambda:\cG\to\cG^D$ is $\lambda^t:=\lambda^D\circ\iota$. For $f:M^\vee\to M$, define
\[
  f^t:=\Xi(\iota)\circ f^\vee:
  M^\vee\longrightarrow M^{\vee\vee}
  \xrightarrow{\ \Xi(\iota)\ }M,
\]
where $f^\vee$ is the dual map. Since $\Xi$ carries Cartier duality to
module duality \cite[Chapter~III, \S6, Theorem, part~(e)]{demazure1972pdivisible},
$\Xi(\lambda^t)=\Xi(\lambda)^t$. The comparison respects biduality without a sign. Indeed, Demazure's
map $(**)$ is constructed by composing the Cartier dual of a map
$\cG^D\to W_n^n$ with the symmetric Artin--Hasse self-duality of $W_n^n$,
then applying the projection to $W_n(\kk)\subset W_\infty$
\cite[Chapter~III, \S6, construction~$(**)$ and Theorem]{demazure1972pdivisible}.
Transposing interchanges the two arguments of this symmetric pairing.
Thus the comparison takes Cartier biduality to module evaluation on
$W_n^n$ and their finite products; naturality and the embeddings into
such products used in the same proof give the assertion when both
$F$ and $V$ are nilpotent. For the \'etale and multiplicative parts,
Demazure defines the comparison by ordinary module duality; his product
decomposition then gives the assertion for every finite commutative
$p$-power group scheme
\cite[Chapter~III, \S6, Theorem~(e)]{demazure1972pdivisible}.
In particular,
\[
 \Xi(\iota)^{-1}(m)(\lambda)=\lambda(m).
\]
This is the transpose used in
Subsection~\ref{subsec:copairings-dieudonne}. By definition,
\[
  (z\circ f)^t=f^t\circ z^\vee,
\]
for $z\in\End_{\dD}(M)$ and $f:M^\vee\to M$.
The transpose is involutive because $(\lambda^t)^t=\lambda$: naturality
of the bidual identification and
$\iota_{\cG}^D\circ\iota_{\cG^D}=\id_{\cG^D}$ give this identity,
where $\iota=\iota_{\cG}$.
These rules fix the order of the factors in the congruence action of
\S\ref{subsec:local-dieudonne-orbits}.

\begin{lemma}\label{lem:local-local-composition-factors}
Suppose both $\cG$ and $\cG^D$ are connected (for instance, $\cG$
connected and self-dual). Then both $F$ and $V$ act nilpotently on $M=\Xi(\cG)$,
and every composition factor of $M$ is isomorphic to the unique simple
$\dD$-module annihilated by $F$ and $V$, namely
\[
  S:=\dD/(\dD F+\dD V+p\dD)\ \cong\ \Xi(\alpha_p),
\]
a one-dimensional $\kk$-vector space on which $F$ and $V$ act as zero.
Consequently $\End_\dD(S)\cong\kk$.
\end{lemma}

\begin{proof}
$\cG$ connected gives $F$ nilpotent on $M$
\cite[Chapter~III, \S6, Theorem~(b)]{demazure1972pdivisible}. Since $\cG^D$ is connected, $F$
is nilpotent on $\Xi(\cG^D)=M^\vee$; under Cartier duality this is
equivalent to $V$ nilpotent on $M$. Let $T$ be a simple subquotient. Since $p$ acts nilpotently,
its image $pT$ is a proper submodule, so $pT=0$.
Nilpotence of $F$ makes $\ker F$ nonzero. Semilinearity makes it
$W(\kk)$-stable, and $FV=p$ makes it $V$-stable, so it is a
Dieudonn\'e submodule. Simplicity gives $F=0$ on $T$.
The same argument gives $V=0$. Thus $T$ is a simple module over
$\dD/(\dD F+\dD V)\cong\kk$, hence isomorphic to $S$.
Its endomorphism ring is therefore $\kk$.
\end{proof}

\subsection{Endomorphism rings}

\begin{lemma}[Endomorphism rings of finite-length modules]\label{lem:fitting-local}\label{lem:endo-semiprimary}
Let $M$ be a $\dD$-module of finite length and $E=\End_\dD(M)$.
\begin{enumerate}[(a)]
\item If $M$ is indecomposable, then $E$ is a local ring: every element
is either a unit or nilpotent, and the nilpotent elements form the unique
maximal two-sided ideal.
\item $\rad(E)$ is nilpotent and $K:=E/\rad(E)$ is semisimple artinian.
\item $2\in E^\times$, since $E$ is a $\mathbb Z_p$-algebra and $p>2$.
\end{enumerate}
Consequently Lemma~\ref{lem:general-lifting} applies to $E$ with any
anti-automorphism $\dagger$ satisfying $\dagger^2=\mathrm{id}$.
\end{lemma}

\begin{proof}
(a) This is Fitting's lemma. For $f\in E$, finite length of $M$ gives
$M=\ker f^n\oplus\operatorname{im}f^n$ for $n\gg0$. Indecomposability
forces $\ker f^n=0$, so $f$ is an automorphism by finite length, or
$\operatorname{im}f^n=0$, so $f$ is nilpotent. Thus every element of $E$
is a unit or nilpotent. For any nonunit $f$, nilpotence of $f$ makes
$1-f$ a unit, which proves locality.

(b) Since $M$ has finite length it has a Krull--Schmidt decomposition
$M=\bigoplus_{i=1}^rM_i$ into indecomposables, and $\End_\dD(M_i)$ is local
by (a). Writing endomorphisms as matrices
$(f_{ij})$ with $f_{ij}\in\Hom_\dD(M_j,M_i)$, the radical of $E$ consists of
those matrices whose diagonal entries lie in $\rad\End_\dD(M_i)$ and whose
off-diagonal entries are non-isomorphisms; hence $E/\rad(E)$ is the product
$\prod\Mat(D_i)$ over the isomorphism classes occurring, with
$D_i=\End_\dD(M_i)/\rad$ a division ring. Each matrix size is the
multiplicity of that isomorphism class, so the quotient is semisimple
artinian. Nilpotence of $\rad(E)$ follows from the Harada--Sai lemma: a
composite of more than $2^{N}-1$ non-isomorphisms between indecomposables of
length at most $N=\operatorname{length}(M)$ vanishes
\cite[Chapter~VI, Lemma~1.2 and Corollary~1.3]{auslander1995representation}.
The cited proof uses only finite length and indecomposability, so applies
verbatim to finite-length $\dD$-modules.
\end{proof}

\begin{lemma}[Residue field of a cyclic module]\label{lem:cyclic-residue-field}
Suppose $N\cong\dD/I$ is nonzero, $F$ and $V$ act
nilpotently on $N$, and $I$ is a two-sided ideal of $\dD$. Then
$\End_\dD(N)$ is local with residue field
$D:=\End_\dD(N)/\rad(\End_\dD(N))\cong\kk$.
\end{lemma}

\begin{proof}
Since $I$ is two-sided, right multiplication identifies
$\End_\dD(N)\cong(\dD/I)^{\mathrm{op}}$, so it suffices to prove that
$R:=\dD/I$ is local with residue field $\kk$. Write $\bar F,\bar V$
for the images of $F,V$ in $R$. Nilpotence on the cyclic module $N=R$ gives
positive integers $a,b$ with $\bar F^{\,a}=\bar V^{\,b}=0$. Let
$J=(\bar F,\bar V)$ be the two-sided ideal they generate; the image of
$p$ also lies in $J$, since $p=FV$.

The relations $F\xi=\sigma(\xi)F$ and
$V\xi=\sigma^{-1}(\xi)V$ move coefficients in $W(\kk)$ past $F,V$,
and $FV=VF$. Hence every element of $J^{a+b-1}$ is a sum of terms
$c\bar F^{\,i}\bar V^{\,j}$ with $i+j\ge a+b-1$.
Either $i\ge a$ or $j\ge b$, so every term is zero. Thus $J^{a+b-1}=0$.

The quotient $R/J$ is a quotient of
$\dD/(\dD F+\dD V)\cong W(\kk)/pW(\kk)\cong\kk$. It is
nonzero: otherwise $1\in J$, contradicting nilpotence of $J$ in the
nonzero ring $R$. Hence $R/J\cong\kk$. A nilpotent ideal with field
quotient is the Jacobson radical, so $R$ is local with residue field
$\kk$. The same holds for $R^{\mathrm{op}}\cong\End_\dD(N)$.
\end{proof}

\subsection{Reduction to hermitian forms over the endomorphism ring}\label{subsec:dieudonne-map-criteria}

Let $s:M^\vee\xrightarrow{\sim}M$ be a reference self-adjoint isomorphism,
and let $E=\End_{\dD}(M)$ and $z^\dagger=s\circ z^\vee\circ s^{-1}$ be as in
Subsection~\ref{subsec:local-orbit-criterion}. By
Proposition~\ref{prop:rmatrices-dieudonne}, such an $s$ exists exactly
when $H$ admits a nondegenerate symmetric Hopf copairing, as assumed in
Theorem~\ref{thm:general-local-single-orbit}. For $W_n^n$, we use the
Artin--Hasse pairing of \S\ref{subsec:witt-hopf-algebras}. If
$z=\Xi(a)$, then $z^\vee=\Xi(a^D)$, as for automorphisms in
\S\ref{subsec:local-dieudonne-orbits}. The transpose rule in Appendix~\ref{app:dieudonne-conventions} gives
\[
  (z\circ s)^t=s^t\circ z^\vee=z^\dagger\circ s.
\]
Equivalently, the symmetric perfect pairing defined by $s$ is
\[
  \langle X,Y\rangle_s:=(s^{-1}Y)(X),\qquad X,Y\in M,
\]
and its adjoint satisfies
\[
  \langle zX,Y\rangle_s=\langle X,z^\dagger Y\rangle_s.
\]
We use this identity to compute adjoints in the examples.

\begin{lemma}[Adjoint involution and congruence]\label{lem:dagger-involution}\label{lem:reference-self-duality-dictionary}
Let $s$ and $E$ be as above.
\begin{enumerate}[(a)]
\item The adjoint $\dagger$ is an involutive anti-automorphism of $E$.
\item For $z\in E$, the map $zs:M^\vee\to M$ is self-adjoint if and only
if $z=z^\dagger$, and is an isomorphism if and only if $z\in E^\times$.
\item Under this identification, the Hopf-automorphism action becomes the
congruence $z\mapsto gzg^\dagger$, $g\in E^\times$.
\end{enumerate}
\end{lemma}
\begin{proof}
(a) Duality is additive and reverses composition, so
$(zw)^\dagger=w^\dagger z^\dagger$. Symmetry of the pairing gives
\[
  \langle z^\dagger X,Y\rangle_s
  =\langle Y,z^\dagger X\rangle_s
  =\langle zY,X\rangle_s
  =\langle X,zY\rangle_s.
\]
Thus $z$ is the adjoint of $z^\dagger$. Perfectness makes adjoints
unique, so $(z^\dagger)^\dagger=z$.

(b) The transpose identity $(zs)^t=z^\dagger s$ gives the first assertion;
invertibility of $s$ gives the second.
Finally, $s g^\vee=g^\dagger s$ converts the action of
Proposition~\ref{prop:local-dieudonne-orbits}(a) to $z\mapsto gzg^\dagger$,
which is (c).
\end{proof}

Reduction and lifting of hermitian forms through radicals are classical
\cite[Theorem~2.2 and Corollary~2.3]{quebbemann1979quadratic}.
We include the argument needed here.

\begin{lemma}[Lifting of congruence orbits]\label{lem:general-lifting}
Let $E$ be a ring with $\mathfrak m:=\rad(E)$ nilpotent, $2\in E^\times$, and
$\dagger$ an anti-automorphism of $E$ with $\dagger^2=\mathrm{id}$.
Set $K:=E/\mathfrak m$, and recall that $\dagger$ preserves the Jacobson
radical, so that it descends to $K$. Write
\[
  E^\times_{\mathrm{sym}}:=\{z\in E^\times:z^\dagger=z\}
\]
for the set of self-adjoint units, on which $E^\times$ acts by
the congruence $z\mapsto gzg^\dagger$. Then:
\begin{enumerate}[(a)]
\item reduction modulo $\mathfrak m$ induces a bijection of orbit sets
\[
  E^\times\backslash E^\times_{\mathrm{sym}}
  \ \xrightarrow{\ \sim\ }\
  K^\times\backslash K^\times_{\mathrm{sym}};
\]
\item for each $z\in E^\times_{\mathrm{sym}}$ the reduction map on unitary
groups
\[
  U(E,z):=\{g\in E^\times:gzg^\dagger=z\}
  \ \relbar\joinrel\twoheadrightarrow\
  U(K,\bar z)
\]
is surjective, with kernel $U(E,z)\cap(1+\mathfrak m)$.
\end{enumerate}
\end{lemma}

\begin{proof}
We first recall that a lift of a unit modulo $\mathfrak m$ is a unit:
if $uv=1-r$ and $vu=1-r'$ with $r,r'\in\mathfrak m$, finite geometric
series invert $1-r$ and $1-r'$, giving both inverses of $u$.

\emph{Lifting self-adjoint units.} Given $\bar z\in K^\times_{\mathrm{sym}}$,
lift it arbitrarily to $z_1\in E$ and set
$w:=\tfrac12(z_1+z_1^\dagger)$.
Then $w^\dagger=w$ (using $\dagger^2=\mathrm{id}$) and
$\bar w=\tfrac12(\bar z+\bar z^\dagger)=\bar z$, so by the unit
criterion $w\in E^\times$.

\emph{Lifting congruences.} Suppose $z,z'\in E^\times_{\mathrm{sym}}$ satisfy
$\bar z=\bar z'$, and put $a=z'z^{-1}\in1+\mathfrak m$.
The identities $z^\dagger=z$ and $(z')^\dagger=z'$ give
\[
 a^\dagger=z^{-1}z',\qquad az=za^\dagger=z'.
\]
Since $\mathfrak m$ is nilpotent, the binomial series
\[
 h=\sum_{j\ge0}\binom{1/2}{j}(a-1)^j\in1+\mathfrak m
\]
is finite and satisfies $h^2=a$. Its coefficients lie in
$\mathbb Z[1/2]$, so they are defined in $E$, central and fixed by
$\dagger$. Applying the same polynomial to $az=za^\dagger$ gives
$hz=zh^\dagger$. Hence
\[
 hzh^\dagger=h^2z=az=z'.
\]

For general $\bar g\in K^\times$ with
$\bar z'=\bar g\bar z\bar g^\dagger$, lift $\bar g$ to $g\in E^\times$
and apply this argument to $z'$ and $gzg^\dagger$, which have the same
image in $K$. Together with the lifting of self-adjoint units, this proves (a).

\emph{Lifting stabilizers.} Let $\bar g\in U(K,\bar z)$ and lift it to
$g_0\in E^\times$. Then $z_0:=g_0zg_0^\dagger$ lies in $E^\times_{\mathrm{sym}}$ and
$\bar z_0=\bar g\bar z\bar g^\dagger=\bar z$, so the congruence argument supplies
$h\in1+\mathfrak m$ with $z=hz_0h^\dagger$. Then $g:=hg_0$ satisfies
$gzg^\dagger=hz_0h^\dagger=z$ and $\bar g=\bar g_0$, proving surjectivity;
the kernel is $U(E,z)\cap(1+\mathfrak m)$ by definition.
\end{proof}

By Lemma~\ref{lem:general-lifting}, it remains to compute congruence
orbits over the semisimple ring $K$.

For the division rings and involutions in the next proposition, we use
the following convention. A $\delta_\ell$-hermitian form on a right
$D_\ell$-module is a sesquilinear form satisfying
$h(xa,yb)=\theta_\ell(a)h(x,y)b$ and
$h(y,x)=\delta_\ell\theta_\ell(h(x,y))$, where $\delta_\ell\in\{\pm1\}$.

\begin{proposition}[Orbits over a semisimple ring with involution]\label{prop:semisimple-transitivity}
Let $K$ be semisimple artinian with $2\in K^\times$, and let $\dagger$
be an involutive anti-automorphism. Write
$K=\prod_{\ell\in L}K_\ell$, $K_\ell\cong\Mat_{n_\ell}(D_\ell)$;
then $\dagger$ permutes $L$. For each stable factor choose compatible data
$K_\ell=\End_{D_\ell}(V_\ell)$, an involution $\theta_\ell$ on $D_\ell$,
and a nonsingular $\delta_\ell$-hermitian reference form $h_{\ell,0}$,
$\delta_\ell\in\{\pm1\}$, whose adjoint involution is
$\dagger|_{K_\ell}$. These choices give
\[
 K^\times\backslash K^\times_{\mathrm{sym}}
 \cong\prod_{\ell=\ell^\dagger}
 \Bigl\{\begin{minipage}{0.47\textwidth}\centering
 nondegenerate $\delta_\ell$-hermitian forms of rank $n_\ell$
 over $(D_\ell,\theta_\ell)$, up to isometry
 \end{minipage}\Bigr\}.
\]
A two-element orbit of factors contributes a singleton. The form
description depends on the compatible choices; the orbit set does not.
\end{proposition}
\begin{proof}
The compatible data on each stable factor exist by Jacobson's theorem
\cite[Chapter~0, \S1, statement~IV]{jacobson1969lectures}:
an involution on $\End_D(V)$, for $V$ finite-dimensional over a division
ring $D$, is adjoint to a nonsingular hermitian or skew-hermitian form
for an involution on $D$. No finiteness over the center is required.

The equation $z^\dagger=z$ couples only factors in a single
$\dagger$-orbit, so the orbit set is the product of their contributions.
For an exchanged pair, $z_{\ell'}=z_\ell^\dagger$;
taking $g_\ell=z_\ell^{-1}$, $g_{\ell'}=1$ sends the pair to $(1,1)$.
For a stable factor, put $h_{\ell,z}(x,y)=h_{\ell,0}(zx,y)$.
The adjoint identity shows that $z^\dagger=z$ is equivalent to
$h_{\ell,z}$ having type $\delta_\ell$, and that
$z\mapsto gzg^\dagger$ corresponds to isometry of these forms.
This is the correspondence defined by the adjoint involution.
\end{proof}

\begin{corollary}[Single-orbit criterion]\label{cor:matrix-single-orbit}
In the setting of Lemma~\ref{lem:general-lifting}, use the compatible data
of Proposition~\ref{prop:semisimple-transitivity}. Suppose that for every stable factor either
\begin{enumerate}[(i)]
\item the nonempty set $\{a\in D_\ell^\times:\theta_\ell(a)=\delta_\ell a\}$
is a single $D_\ell^\times$-congruence orbit; or
\item $\theta_\ell=\id$, $\delta_\ell=-1$, and $n_\ell$ is even.
\end{enumerate}
Then $E^\times_{\mathrm{sym}}$ is a single $E^\times$-orbit. Condition (i)
holds for a field $D_\ell$ if either
\begin{enumerate}[(a)]
\item $\theta_\ell=\id$, $\delta_\ell=1$, and
$D_\ell^\times=(D_\ell^\times)^2$; or
\item $\theta_\ell\ne\id$ and the norm
$a\mapsto a\theta_\ell(a)$ is onto the fixed-field units.
\end{enumerate}
In particular, (a) applies to quadratically closed fields and (b) to
finite fields with nontrivial involution.
\end{corollary}
\begin{proof}
For a stable factor, the nonempty scalar set in (i) excludes the
alternating case $\theta_\ell=\id$, $\delta_\ell=-1$.
Outside this case, a nonzero form has a vector with nonzero diagonal
value: otherwise, expanding $h(x+y,x+y)=0$ gives
$\theta_\ell(a)=-\delta_\ell a$ for every value $a$ of the form.
Sesquilinearity makes these values range over $D_\ell$, forcing
$\delta_\ell=-1$ and $\theta_\ell=\id$.
Successively splitting off nonsingular lines therefore diagonalizes the
form. Rescaling the diagonal entries into the fixed scalar orbit gives
one isometry class. In (ii), the symplectic basis algorithm gives
one class of nondegenerate alternating forms. Now apply
Proposition~\ref{prop:semisimple-transitivity} and
Lemma~\ref{lem:general-lifting}(a).
For (a), scalar congruence is multiplication by squares.
For (b), fix a nonzero $\delta_\ell$-self-adjoint scalar; every other such
scalar differs from it by a fixed-field unit, and norm-surjectivity gives
transitivity.
\end{proof}

\subsection{Witt-coordinate and endomorphism calculations}

\begin{proof}[Proof of Proposition~\ref{prop:witt-artin-hasse-coordinate}]
Write $\tau_m:W_m\to W$ for the set-theoretic section adjoining zero
coordinates, $w_r(Z)=\sum_{i\le r}p^iz_i^{p^{r-i}}$ for the $r$th ghost map,
which is multiplicative, and
\[
  \mathrm{AH}(Z,t)=\exp\!\left(-\sum_{r\geq0}\frac{w_r(Z)}{p^r}\,t^{p^r}\right)
\]
for the Artin--Hasse exponential on nilpotent finite-support Witt
vectors. For $x\in W_m^n$ and $y\in W_n^m$ set
\[
  \langle x,y\rangle_{\mathrm{AH}}
  :=\mathrm{AH}\bigl(\tau_m(x)\tau_n(y),1\bigr).
\]
The cited theorem gives bilinearity and identifies $W_m^n$ with the
Cartier dual of $W_n^m$
\cite[Chapter~III, \S4, Theorem]{demazure1972pdivisible}.
For $m=n$, symmetry follows from commutativity of Witt multiplication.
Thus only the coordinate formula requires verification.

The defining identity
$\mathrm{AH}(Z,t)=\prod_i\mathcal A_p(z_it^{p^i})$
\cite[Chapter~III, \S1, formula~(7)]{demazure1972pdivisible}
shows that $\mathrm{AH}$ is integral in Witt coordinates. Work in the $p$-torsion-free lift
\[
  \mathbb Z_{(p)}[x_0,\ldots,x_{m-1},y_0,\ldots,y_{n-1}]
  /\bigl(x_i^{p^n},y_j^{p^m}\mid 0\leq i<m,\ 0\le j<n\bigr)
\]
and compare logarithms after tensoring with $\mathbb Q$. Since $x_i=0$
for $i\ge m$ and $y_j=0$ for $j\ge n$ in the ghost components, we have
\[
\begin{aligned}
 \log P_{m,n}(X,Y)
 &=-\sum_{r\geq0}\frac{w_r(X)w_r(Y)}{p^r} =-\sum_{i<m,\,j<n}\sum_{r\geq\max\{i,j\}}
 p^{i+j-r}x_i^{p^{r-i}}y_j^{p^{r-j}},\\
 \log\!\prod_{i<m,\,j<n}\mathcal A_p(x_i^{p^j}y_j^{p^i})
 &=-\sum_{i<m,\,j<n}\sum_{r\geq i+j}
 p^{i+j-r}x_i^{p^{r-i}}y_j^{p^{r-j}}.
\end{aligned}
\]
The difference of the two logarithms is divisible by $p$ in the displayed
lift, since $\max\{i,j\}\le i+j$ and the surviving terms have
$i+j-r\ge1$. Write \[\log P_{m,n}(X,Y)-\log\!\prod_{i<m,\,j<n}\mathcal A_p(x_i^{p^j}y_j^{p^i})~=~pu,\] with $u$ nilpotent. For every $\ell\geq1$, the
$p$-adic valuation satisfies
\[
  v_p\!\left(\frac{p^\ell}{\ell!}\right)
  =\ell-v_p(\ell!)=\ell-\sum_{r\ge 1}\left\lfloor \frac{\ell}{p^r}\right\rfloor\geq1
\]
by Legendre's formula, so $\exp(pu)\equiv1\pmod p$. By commutativity,
\[
  P_{m,n}(X,Y)=\exp(pu)\prod_{i<m,\,j<n}\mathcal A_p(x_i^{p^j}y_j^{p^i}),
\]
so the two exponentials are congruent modulo $p$. This proves the coordinate formula after reduction to $\kk$.
\end{proof}

We now compute the endomorphism ring of ${M_n^{\mathrm W}}$ and the
adjoint involution defined by the reference $s_0=f_{P_n}$ of
Subsection~\ref{subsec:witt-hopf-algebras}. For a cyclic module we use
\[
  \Hom_{\dD}(\dD/I,M)
  \cong
  \{m\in M\mid Im=0\}.
\]
Thus a map is determined by the image of the generator, which must be
annihilated by $I$. As in Subsection~\ref{subsec:witt-hopf-algebras}, put
\[
  E_n:=\End_{\dD}({M_n^{\mathrm W}}).
\]
In the opposite quotient below, write $r_a$ for right multiplication
by $a$ on ${M_n^{\mathrm W}}$; multiplication in $E_n$ is composition.
The maps $r_F,r_V$ are $\dD$-linear, whereas the left actions of $F,V$
are semilinear.

\begin{lemma}\label{lem:witt-endomorphism-ring}
Let $I_n=\dD F^n+\dD V^n$, so that ${M_n^{\mathrm W}}\cong\dD/I_n$.
\begin{enumerate}[(a)]
\item $I_n$ is two-sided, $E_n\cong(\dD/I_n)^{\mathrm{op}}$ is local
with nilpotent maximal ideal $\mathfrak m_n=(r_F,r_V)$ and residue field
$E_n/\mathfrak m_n\cong\kk$, and every element of $E_n$ has a unique
expression
\[
  r_{w_0}+\sum_{i=1}^{n-1}r_{w_iF^i}+\sum_{i=1}^{n-1}r_{w_{-i}V^i},
  \qquad w_i\in W(\kk)/p^{n-|i|}W(\kk).
\]
\item The adjoint involution $\dagger$ of $E_n$ defined by $s_0$ satisfies
$r_F^\dagger=r_V$, $r_V^\dagger=r_F$ and $r_\xi^\dagger=r_\xi$ for
$\xi\in W(\kk)$. In particular $\dagger$ acts trivially on
$E_n/\mathfrak m_n\cong\kk$.
\end{enumerate}
\end{lemma}

\begin{proof}
(a) The Dieudonn\'e relations show that $I_n$ is
stable under right multiplication by $W(\kk)$, $F$, and $V$, hence is a
two-sided ideal; since ${M_n^{\mathrm W}}$ is cyclic, $E_n\cong(\dD/I_n)^{\mathrm{op}}$
and Lemma~\ref{lem:cyclic-residue-field} gives locality with residue field
$\kk$. Note $(p,F,V)=(F,V)$ because $p=FV$.
The asserted unique additive decomposition is given in
\cite[Chapter~III, \S6]{demazure1972pdivisible}, read in the opposite of
$\dD/I_n$, with multiplication given by composition; the relations
$F^n=V^n=p^n=0$ show $\mathfrak m_n$ is nilpotent.

(b) On $W_n^n$, the Artin--Hasse pairing satisfies
\[
  \langle Fx,y\rangle_{\mathrm{AH}}
  =\langle x,Vy\rangle_{\mathrm{AH}},
  \qquad
  \langle Vx,y\rangle_{\mathrm{AH}}
  =\langle x,Fy\rangle_{\mathrm{AH}},
  \qquad
  \langle \xi x,y\rangle_{\mathrm{AH}}
  =\langle x,\xi y\rangle_{\mathrm{AH}}
\]
for ordinary Witt scalars $\xi\in W(\kk)$
\cite[Chapter~III, \S4]{demazure1972pdivisible}.
The scalar identity follows from the Witt product defining the pairing.
Here $F,V$ are group endomorphisms, using the model over $\mathbb F_p$
to identify the Frobenius twists.

To pass to $E_n$, let $u$ be the class of the canonical inclusion
$W_n^n\hookrightarrow W_n$, which generates ${M_n^{\mathrm W}}$.
A group endomorphism acts on ${M_n^{\mathrm W}}$ by precomposition, whereas the module
operators $F,V$ act by postcomposition with the Witt operators
\cite[Chapter~III, \S5, and \S6]{demazure1972pdivisible}.
The inclusion commutes with these operators, so the induced endomorphisms
send $u$ to $Fu$ and $Vu$. They are therefore the right multipliers
$r_F,r_V$ in $E_n$, and the first two identities give
$r_F^\dagger=r_V$, $r_V^\dagger=r_F$.
For scalars, Demazure's module action of $\xi$ on $W_n$ is ordinary
Witt multiplication by $\sigma^{1-n}(\xi)$
\cite[Chapter~III, \S5]{demazure1972pdivisible}.
Thus the right multiplier $r_\xi$ corresponds to this group scalar.
The third identity makes every such scalar self-adjoint, so
$r_\xi^\dagger=r_\xi$. Triviality on the residue field also follows
from the characteristic-$p$ involution argument in
Corollary~\ref{cor:residue-field-orbits}.
\end{proof}

\subsection{Products of Frobenius kernels of Witt vectors}

\begin{corollary}[Cyclic self-dual summands]\label{cor:cyclic-single-orbit}
In the situation of Theorem~\ref{thm:general-local-single-orbit},
suppose that in the Krull--Schmidt decomposition of $M$ every self-dual
indecomposable summand is cyclic with two-sided annihilator ideal. Then
$\overline{H^3_{\mathrm{ab}}}(H)_{\mathrm{nd}}$ is a singleton.
\end{corollary}
\begin{proof}
By Lemma~\ref{lem:local-local-composition-factors}, $F$ and $V$ act
nilpotently on $M$, hence on each summand. So
Lemma~\ref{lem:cyclic-residue-field} gives $D_\ell\cong\kk$ for each
$\dagger$-stable $\ell$. Its field involution is trivial by the
argument in Corollary~\ref{cor:residue-field-orbits}; algebraic
closedness makes every nonzero scalar a square. Apply
Corollary~\ref{cor:matrix-single-orbit}(a) when $\delta_\ell=1$.
When $\delta_\ell=-1$, existence of the reference alternating form forces
$n_\ell$ even, so part~(ii) applies. The non-self-dual summands pair
off into two-element $\dagger$-orbits, which contribute nothing by
Proposition~\ref{prop:semisimple-transitivity}.
\end{proof}

\begin{corollary}\label{cor:witt-product-single-orbit}
For any $n_1,\dots,n_t\ge1$ (not necessarily distinct) and
$r_1,\dots,r_t\ge1$, the nondegenerate braided structures on the
representation category of
$\cO\bigl((W_{n_1}^{n_1})^{\times r_1}\times\cdots\times(W_{n_t}^{n_t})^{\times r_t}\bigr)$
form a single class up to $\kk$-linear braided tensor equivalence.
\end{corollary}

\begin{proof}
$\Xi\bigl((W_{n_1}^{n_1})^{\times r_1}\times\cdots\times(W_{n_t}^{n_t})^{\times r_t}\bigr)\cong
\bigoplus_{k}{M_{n_k}^{\mathrm W}}^{\oplus r_k}$. Each ${M_n^{\mathrm W}}$ is indecomposable,
self-dual and cyclic with two-sided annihilator, and $\dagger$ is trivial
on its residue field, by Lemma~\ref{lem:witt-endomorphism-ring}.
Grouping equal $n_k$'s gives the hypotheses of
Corollary~\ref{cor:cyclic-single-orbit}.
\end{proof}

\begin{example}
Let $\cG_0$ be a finite commutative group scheme such that both
$\cG_0$ and $\cG_0^D$ are connected. Equivalently, $F$ and $V$ are both
nilpotent on $\Xi(\cG_0)$. Assume that no indecomposable summand of
$\Xi(\cG_0)$ is isomorphic to one of $\Xi(\cG_0^D)$.
Then $\cO(\cG_0\times\cG_0^D)$ is local bicommutative, and its
nondegenerate braided structures form a single orbit. Indeed, put
$P=\Xi(\cG_0)$ and $M=P\oplus P^\vee$; the swap
$M^\vee=P^\vee\oplus P\to P\oplus P^\vee$ is a self-adjoint isomorphism.
By Lemma~\ref{lem:endo-semiprimary}(b), the simple factors of
$K=\End_\dD(M)/\rad$ are indexed by the isomorphism classes of
indecomposable summands of $P$ and of $P^\vee$, and these two families are
disjoint by assumption. Duality exchanges the factor of a summand of $P$ with the factor
of its dual, so $\dagger$ fixes no factor. Hence the self-adjoint units
of $K$ form a single congruence orbit
(Proposition~\ref{prop:semisimple-transitivity}), and
Lemma~\ref{lem:general-lifting}(a) transports this to
$\End_\dD(M)$. No cyclicity assumption or endomorphism-ring calculation is
needed.
Corollary~\ref{cor:mixed-witt} applies this to $\cG_0=W_m^n$.

Connectedness of $\cG_0$ alone does not suffice. For example,
$\cG_0=\mu_p$ has $\cG_0^D\cong(\mathbb{Z}/p)_\kk$ \'etale, so
$\cG_0\times\cG_0^D$ is not connected and its coordinate algebra is not local.
\end{example}

By Proposition~\ref{prop:witt-artin-hasse-coordinate} the Artin--Hasse
pairing identifies $W_m^n$ with the Cartier dual of $W_n^m$.
We use it to construct the mixed-kernel categories.

\begin{corollary}\label{cor:mixed-witt}
For $m\neq n$ the Hopf algebra $\cO(W_m^n\times W_n^m)$ is local
bicommutative of dimension $p^{2mn}$, and the nondegenerate braided
structures on its representation category form a single class up to
$\kk$-linear braided tensor equivalence.
Explicitly, put $A=\cO(W_m^n)$, $B=\cO(W_n^m)$ and $H=A\otimes B$.
Writing $P_{m,n}=\sum_i a_i\otimes b_i$, a quasitriangular Hopf
representative is $(H,1,R)$ with
\[
 R=(P_{m,n})_{14}:=\sum_i(a_i\otimes1)\otimes(1\otimes b_i)
 \in (A\otimes B)\otimes(A\otimes B).
\]
Its symmetric polar copairing is $R_{21}R$.
\end{corollary}

\begin{proof}
Both $W_m^n$ and its dual $W_n^m$ are connected, so the product is
local. The ideal $I=\dD F^n+\dD V^m$ is two-sided by the argument of
Lemma~\ref{lem:witt-endomorphism-ring}, which does not use $m=n$; hence
Lemma~\ref{lem:cyclic-residue-field} applies and $\End_\dD(\Xi(W_m^n))$ is
local, so $P:=\Xi(W_m^n)$ is indecomposable. Its dual $\Xi(W_n^m)$ is then
indecomposable too, and $P\not\cong P^\vee$ because $F$ and $V$ have
nilpotency orders $(n,m)$ on $P$ and $(m,n)$ on $P^\vee$. So the
argument of the example above gives a single orbit.
Bilinearity of $P_{m,n}$ makes $R$ a Hopf $R$-matrix, and the two
cross terms of $R_{21}R$ give the perfect hyperbolic pairing on
$P\oplus P^\vee$. Thus $(H,1,R)$ represents the unique nondegenerate class.
\end{proof}

\subsection{Supersingular Dieudonn\'e calculations}\label{app:supersingular-calculations}

Let $\mathcal E$ be a supersingular elliptic curve over $\kk$ and let $\widehat{\mathcal E}$ be
its formal group. Waterhouse's formal-group discussion
\cite[Chapter~11, \S11.8]{waterhouse1979affine} and description
of iterated relative Frobenius kernels
\cite[Chapter~11, Exercise~12(a)--(c)]
{waterhouse1979affine} give
\[
  \cG_L:=\ker\bigl(F^L:\widehat{\mathcal E}\longrightarrow\widehat{\mathcal E}^{(p^L)}\bigr),
  \qquad |\cG_L|=p^L.
\]
Indeed, a parameter $x$ identifies $\widehat{\mathcal E}$ with $\operatorname{Spf}\kk[[x]]$,
and the $L$-fold relative Frobenius pulls back the corresponding parameter
to $x^{p^L}$. Hence $\cO(\cG_L)\cong\kk[x]/(x^{p^L})$.

Demazure constructs the slope-$\tfrac12$ group over $\mathbb F_p$ with
lattice $\mathbb Z_p[F]/(F^2-p)$
\cite[Chapter~IV, \S3]{demazure1972pdivisible}.
Base change gives the lattice
$W(\kk)\otimes_{\mathbb Z_p}\mathbb Z_p[F]/(F^2-p)$, with $F$ acting
$\sigma$-semilinearly
\cite[Chapter~IV, \S1]{demazure1972pdivisible}.
His remark on abelian varieties of dimension one identifies the supersingular $p$-divisible
group over $\kk$ with this group, up to isomorphism
\cite[Chapter~V, \S3]{demazure1972pdivisible}.
We extend $\Xi$ to $\widehat{\mathcal E}$ by taking the inverse limit of the modules
of its finite $p$-power kernels
\cite[Chapter~III, \S8]{demazure1972pdivisible}, and write
\[
  M_\infty:=\Xi(\widehat{\mathcal E})\cong\dD/\dD(F-V),
  \qquad e:=1+\dD(F-V),\qquad m_i:=F^ie.
\]
Sending $e$ to $1$ identifies the two models: $V(1)=F$, $V(F)=p$,
and the inverse sends $a+bF$ to $ae+bFe$.
The pair $(m_0,m_1)$ is a $W(\kk)$-basis of $M_\infty$, and the
remaining $m_i$ are its successive $F$-iterates. For $i\ge0$ and
$c\in W(\kk)$,
\[
 Fm_i=Vm_i=m_{i+1},\qquad m_{i+2}=pm_i,\qquad
 F(cm_i)=\sigma(c)m_{i+1},\quad V(cm_i)=\sigma^{-1}(c)m_{i+1}.
\]

\begin{lemma}\label{lem:supersingular-presentation}
For $L\ge1$, put $M_L=\Xi(\cG_L)$. Then
\[
  M_L\cong
  \dD/\bigl(\dD(F-V)+\dD F^L\bigr)
  \cong
  \bigl(W(\kk)/p^{\lceil L/2\rceil}W(\kk)\bigr)m_0
  \oplus
  \bigl(W(\kk)/p^{\lfloor L/2\rfloor}W(\kk)\bigr)m_1 .
\]
\end{lemma}

\begin{proof}
Relative Frobenius corresponds to the semilinear $F$ on the twisted
Dieudonn\'e module
\cite[Chapter~III, \S5]{demazure1972pdivisible}.
The antiequivalence for connected formal groups sends its finite kernel
to the cokernel \cite[Chapter~III, \S9]{demazure1972pdivisible}, so
\[
  M_L\cong M_\infty/F^LM_\infty.
\]
In $\dD$ one has
\[
  F^Lc=\sigma^L(c)F^L,\qquad F^LF=FF^L,\qquad F^LV=VF^L.
\]
Since $\sigma^L$ is onto $W(\kk)$, these relations imply
$F^L\dD=\dD F^L$. Hence
\[
  M_L\cong
  \dD/\bigl(\dD(F-V)+F^L\dD\bigr)
  =
  \dD/\bigl(\dD(F-V)+\dD F^L\bigr).
\]
The module $M_\infty$ is free over $W(\kk)$ on $m_0,m_1$, and
$F^LM_\infty$ is spanned by $m_L,m_{L+1}$, since $\sigma^L$ is onto.
Using $m_{i+2}=p\,m_i$ now gives the displayed $W(\kk)$-decomposition.
In particular, $M_1=\kk$ with
$F=V=0$, so $\cG_1=\alpha_p$.
The same recurrence gives
$F^{2n}M_\infty=p^nM_\infty$. Since multiplication by $p^n$ corresponds
to scalar multiplication on the Dieudonn\'e module, $\cG_{2n}$ and
$\ker[p^n]$ correspond to the same quotient map from $M_\infty$. Since $\mathcal E$ is supersingular, $\mathcal E[p^n]$
is connected and lies in $\widehat{\mathcal E}$. Thus the two kernels agree as subgroup
schemes of $\widehat{\mathcal E}$: $\cG_{2n}=\mathcal E[p^n]$.
\end{proof}

\begin{lemma}\label{lem:supersingular-reference}
For every $L\ge1$, $M_L$ has a symmetric perfect self-duality.
To define it, let $c_j\in W_\infty$ be as follows.
If $L=2k+1$, set
\[
  c_0=p^{-(k+1)}+W(\kk),\qquad c_1=0,\qquad c_{j+2}=p\,c_j.
\]
If $L=2k$, set
\[
  c_0=0,\qquad c_1=p^{-k}+W(\kk),\qquad c_{j+2}=p\,c_j.
\]
Every $c_j$ is fixed by $\sigma$. The formula
\[
  \beta_L(m_i,m_j):=c_{i+j}
\]
defines a symmetric perfect $W(\kk)$-pairing $M_L\times M_L\to W_\infty$.
\end{lemma}

\begin{proof}
The recurrence gives $c_{L+j}=0$ for all $j\ge0$, so the pairing
respects the truncation relations. Its Gram entries are killed by the
orders of $m_0,m_1$, hence it is well defined on $M_L$.
Since $Fm_j=Vm_j=m_{j+1}$ and each $c_j$ is fixed by $\sigma$, the
recurrence gives the following identities on the elements $m_j$; by
semilinearity they hold for all $m,m'\in M_L$:
\[
  \beta_L(Fm,m')=\sigma\bigl(\beta_L(m,Vm')\bigr),\qquad
  \beta_L(Vm,m')=\sigma^{-1}\bigl(\beta_L(m,Fm')\bigr).
\]
Thus $\beta_L$ is a Dieudonn\'e pairing. It is symmetric because
$\beta_L(m_i,m_j)=c_{i+j}=\beta_L(m_j,m_i)$. Relative to the two
truncated Witt summands, its Gram matrix is
\[
  \begin{pmatrix}p^{-(k+1)}&0\\0&p^{-k}\end{pmatrix}
  \quad(L=2k+1),\qquad
  \begin{pmatrix}0&p^{-k}\\p^{-k}&0\end{pmatrix}
  \quad(L=2k).
\]
These matrices induce isomorphisms to the corresponding
$W(\kk)$-linear duals. Hence $\beta_L$ is perfect. The inverse of $y\mapsto\beta_L(-,y)$
is the required symmetric self-duality $s_L:M_L^\vee\xrightarrow{\sim}M_L$,
with $\beta_L(X,Y)=(s_L^{-1}Y)(X)$.
\end{proof}

\begin{lemma}\label{lem:supersingular-residue}
For $L\ge2$, the ring $E_L=\operatorname{End}_{\dD}(M_L)$ is local with
\[
  E_L/\operatorname{rad}(E_L)\cong\mathbb F_{p^2}.
\]
In particular, $M_L$ is indecomposable.
\end{lemma}

\begin{proof}
Put $r_0=\lceil L/2\rceil$ and $r_1=\lfloor L/2\rfloor$. Every
$f\in E_L$ is determined by a unique expression
\[
  f(e)=a_f m_0+b_f m_1,\qquad
  a_f\in W(\kk)/p^{r_0}W(\kk),\quad
  b_f\in W(\kk)/p^{r_1}W(\kk),
\]
and then
\[
  f(m_i)=\sigma^i(a_f)m_i+\sigma^i(b_f)m_{i+1}.
\]
The relation $(F-V)e=0$ gives
\[
  \bigl(\sigma(a_f)-\sigma^{-1}(a_f)\bigr)m_1+
  p\bigl(\sigma(b_f)-\sigma^{-1}(b_f)\bigr)m_0=0.
\]
Since $r_1\ge1$, the $m_1$-coefficient gives
$\bar a_f^{\,p^2}=\bar a_f$. Thus
$\rho(f):=\bar a_f$ takes values in $\mathbb F_{p^2}$. For
$f,g\in E_L$, the $m_0$-coefficient of $g\circ f$ is
$a_fa_g+p\,b_f\sigma(b_g)$, so $\rho$ is a unital ring map.
For $u\in\mathbb F_{p^2}$, the assignment $e\mapsto[u]m_0$ defines an
endomorphism: it preserves $(F-V)e=0$ because
$\sigma([u])=\sigma^{-1}([u])$, and preserves $F^Le=0$ because $m_L=0$.
Thus $\rho$ is onto.

Let $N=\ker\rho$. Modulo $pM_L$, every element of $N$ sends
$\bar m_0$ to a multiple of $\bar m_1$ and sends $\bar m_1$ to zero.
Therefore $N^2(M_L)\subseteq pM_L$, and
$N^{2r_0}(M_L)\subseteq p^{r_0}M_L=0$. Hence $N$ is nilpotent.
Since $E_L/N\cong\mathbb F_{p^2}$, $N=\operatorname{rad}(E_L)$ and
$E_L$ is local. A local endomorphism ring has no nontrivial idempotent,
so $M_L$ is indecomposable.
\end{proof}

\begin{lemma}\label{lem:supersingular-adjoint}
Let $L\ge2$, and let $\dagger$ be the adjoint involution of $E_L$ defined
by the reference $s_L$ of Lemma~\ref{lem:supersingular-reference}. The
involution that $\dagger$ induces on $D_L=E_L/\operatorname{rad}(E_L)\cong\mathbb F_{p^2}$
is the identity if $L$ is odd and the Frobenius $u\mapsto u^p$ if $L$ is
even.
\end{lemma}

\begin{proof}
We use the pairing $\beta_L$ of Lemma~\ref{lem:supersingular-reference}.
For $f\in E_L$, write
\[
  f(e)=a m_0+b m_1,\qquad
  f^\dagger(e)=a'm_0+b'm_1.
\]
Evaluating the adjoint identity on $(m_0,m_0)$ and $(m_0,m_1)$,
and using that $c_0,c_1$ are fixed by $\sigma$, gives
\[
  a c_0+b\,c_1=a'c_0+b'c_1,
  \qquad
  a c_1+b\,p\,c_0
  =\sigma(a')c_1+\sigma(b')\,p\,c_0.
\]
If $L=2k+1$, then $c_1=0$ and $c_0$ generates the dual of
$W(\kk)/p^{k+1}W(\kk)$, so $a'=a$ modulo $p^{k+1}$. The induced
involution on $D_L=\mathbb F_{p^2}$ is therefore the identity. If
$L=2k$, then $c_0=0$ and $c_1$ generates the dual of
$W(\kk)/p^kW(\kk)$, so $\sigma(a')=a$ modulo $p^k$. The induced
involution is Frobenius on $\mathbb F_{p^2}$.
\end{proof}

\subsubsection{Symmetric modules of length three}

The following calculation completes the short-module classification in
Section~\ref{sec:prime-small-classification}.

\begin{lemma}\label{lem:mixed-length-three-module}
Let $W=W(\kk)$ and let $M$ be a Dieudonn\'e module with underlying
$W$-module $(W/p^2W)\oplus\kk$. Suppose $F,V$ are nilpotent and $M$
has a symmetric perfect Dieudonn\'e pairing $B$. Then $M\cong M_3$.
\end{lemma}
\begin{proof}
Write $M=(W/p^2W)e\oplus\kk f$.
We first normalize the pairing,
then determine the operators compatible with it. Perfection forces
$B(e,e)=d/p^2$ with $d$ a unit; otherwise $pe$ would lie in the
radical of the pairing. Write $B(e,f)=h/p$ and replace $f$ by
$f-phd^{-1}e$ to eliminate the mixed term. Perfection makes the
remaining diagonal coefficient a unit times $p^{-1}$. Since $2$ is
invertible and every unit of $W$ has a square root, taking square
roots of the two diagonal units then gives
\[
 B(e,e)=p^{-2},\qquad B(f,f)=p^{-1},\qquad B(e,f)=0
 \quad\text{in }\operatorname{Frac}(W)/W.
\]
Residue coefficients in the following matrices are interpreted using
arbitrary lifts to $W$. The $e$-coordinate is read modulo $p^2$ and
the $f$-coordinate modulo $p$.
The operator $F$ preserves $M[p]=pM+\kk f$ and is nilpotent on
$M/pM$. These facts and the orders of $e,f$ give
\[
 F=A\sigma,\qquad
 A=\begin{pmatrix}pa&pc\\b&0\end{pmatrix},\qquad a,b,c\in\kk.
\]
The $W$-linear adjoint is
$A^\dagger=\left(\begin{smallmatrix}pa&pb\\c&0\end{smallmatrix}\right)$,
and compatibility of the pairing gives
$V=\sigma^{-1}(A^\dagger)\sigma^{-1}$. Here $\sigma^{-1}(A^\dagger)$ is
the matrix obtained by applying $\sigma^{-1}$ to each entry, while the
trailing $\sigma^{-1}$ is the inverse Frobenius acting on coordinates.
On the first generator these formulas give
\[
 FVe=pc^2e,\qquad VFe=p\sigma^{-1}(b^2)e.
\]
Comparing the $e$-coordinates modulo $p^2$, the equations $FV=VF=p$
imply $b^2=c^2=1$.
The sign change $f\mapsto cf$ is an isometry since $c^2=1$. It replaces $c$ by $1$ and $b$ by
$\eta:=bc\in\{1,-1\}$. Thus
\[
 Fe=pae+\eta f,\qquad Ff=pe,\qquad
 Ve=p\sigma^{-1}(a)e+f,\qquad Vf=p\eta e.
\]
We now identify the underlying module by finding a generator $u$ with
$Fu=Vu$. Choose $\lambda\in\kk^\times$ and $s\in\kk$ satisfying
\begin{equation}\label{eq:short-module-generator}
 \lambda^{p^2-1}=\eta,\qquad
 s^{p^2}-\eta s=\lambda(a-\eta a^p).
\end{equation}
Both equations have solutions because $\kk$ is algebraically closed.
For arbitrary Witt lifts, put $u=\widetilde\lambda e+\widetilde s f$.
Equality of the $f$-coordinates of $Fu$ and $Vu$ is
$\eta \lambda^p=\lambda^{1/p}$, which is the first equation in
\eqref{eq:short-module-generator}. Equality of the $e$-coordinates,
after applying Frobenius to their residue coefficients, is the second
equation. Hence $u_1:=Fu=Vu$.

The elements $u,u_1$ have orders $p^2,p$, respectively. Their images
form a basis of $M/pM$, since $\lambda\ne0$ and the $f$-coordinate of $u_1$
is $\eta \lambda^p\ne0$. They therefore generate $M$. The identities
$FV=VF=p$ give
\[
 Fu=Vu=u_1,\qquad Fu_1=Vu_1=pu.
\]
Also $F^3u=pu_1=0$. Hence $u$ defines a surjection
$\dD/(\dD(F-V)+\dD F^3)\twoheadrightarrow M$.
By Lemma~\ref{lem:supersingular-presentation}, its source is $M_3$.
Both modules have length three, so the map is an isomorphism.
\end{proof}

\end{document}